\documentclass[12pt,reqno]{amsart}

\usepackage[left=1.2in,right=1.2in,top=1.4in,bottom=1.4in]{geometry}
\usepackage{amsmath,amssymb,amsfonts,amsthm,amscd,mathrsfs,mathtools}
\usepackage{lmodern}
\usepackage{graphicx,adjustbox,tikz-cd}
\usepackage{enumitem}
\setlist[enumerate]{itemsep=0.5ex}
\usepackage[nocompress]{cite}
\usepackage[bookmarks=false,colorlinks=true,linkcolor=blue,citecolor=blue,urlcolor=blue]{hyperref}

\theoremstyle{plain}
\newtheorem{theorem}{Theorem}[section]
\newtheorem{proposition}[theorem]{Proposition}
\newtheorem{lemma}[theorem]{Lemma}
\newtheorem{corollary}[theorem]{Corollary}
\newtheorem{question}[theorem]{Question}
\newtheorem{conjecture}[theorem]{Conjecture}

\theoremstyle{definition}
\newtheorem{definition}[theorem]{Definition}
\newtheorem{example}[theorem]{Example}
\newtheorem*{claim*}{Claim}

\theoremstyle{remark}
\newtheorem{remark}[theorem]{Remark}

\numberwithin{equation}{section}

\newcommand{\rtimesr}{\rtimes_{\mathrm r}}

\newcommand{\step}[2]{\par\medskip\noindent\textbf{Step #1. #2.}\enspace\ignorespaces}

\newcommand{\ilim}{\varinjlim}
\newcommand{\id}{\mathrm{id}}
\newcommand{\K}{\mathcal{K}}
\newcommand{\E}{\mathcal{E}}
\newcommand{\F}{\mathcal{F}}
\newcommand{\HH}{\mathcal{H}}
\newcommand{\Q}{\mathbb{Q}}

\newcommand{\II}{\mathrm{II}}
\newcommand{\R}{\mathbb{R}}
\newcommand{\KK}{\mathrm{KK}}

\newcommand{\C}{\mathbb{C}}

\newcommand{\supp}{\mathrm{supp}}

\newcommand{\Z}{\mathbb{Z}}
\newcommand{\T}{\mathbb{T}}
\newcommand{\N}{\mathbb{N}}
\newcommand{\NN}{\mathcal{N}}

\newcommand{\BC}{\mathcal{BC}}
\newcommand{\ch}{\operatorname{ch}}
\newcommand{\mutilde}{\widetilde\mu}

\DeclareMathOperator{\im}{Im}
\DeclareMathOperator{\Res}{Res}
\DeclareMathOperator{\Ind}{Ind}

\newcommand{\interior}[1]{%
	{\kern0pt#1}^{\mathrm{\,o}}%
}

\makeatletter
\let\save@mathaccent\mathaccent
\newcommand*\if@single[3]{%
	\setbox0\hbox{${\mathaccent"0362{#1}}^H$}%
	\setbox2\hbox{${\mathaccent"0362{\kern0pt#1}}^H$}%
	\ifdim\ht0=\ht2 #3\else #2\fi
}
\newcommand*\rel@kern[1]{\kern#1\dimexpr\macc@kerna}
\newcommand*\wideaccent[2]{\@ifnextchar^{{\wide@accent{#1}{#2}{0}}}{\wide@accent{#1}{#2}{1}}}
\newcommand*\wide@accent[3]{\if@single{#2}{\wide@accent@{#1}{#2}{#3}{1}}{\wide@accent@{#1}{#2}{#3}{2}}}
\newcommand*\wide@accent@[4]{%
	\begingroup
	\def\mathaccent##1##2{%
		\let\mathaccent\save@mathaccent
		\if#42 \let\macc@nucleus\first@char \fi
		\setbox\z@\hbox{$\macc@style{\macc@nucleus}_{}$}%
		\setbox\tw@\hbox{$\macc@style{\macc@nucleus}{}_{}$}%
		\dimen@\wd\tw@
		\advance\dimen@-\wd\z@
		\divide\dimen@ 3
		\@tempdima\wd\tw@
		\advance\@tempdima-\scriptspace
		\divide\@tempdima 10
		\advance\dimen@-\@tempdima
		\ifdim\dimen@>\z@ \dimen@0pt\fi
		\rel@kern{0.6}\kern-\dimen@
		\if#41
		#1{\rel@kern{-0.6}\kern\dimen@\macc@nucleus\rel@kern{0.4}\kern\dimen@}%
		\advance\dimen@0.4\dimexpr\macc@kerna
		\let\final@kern#3%
		\ifdim\dimen@<\z@ \let\final@kern1\fi
		\if\final@kern1 \kern-\dimen@\fi
		\else
		#1{\rel@kern{-0.6}\kern\dimen@#2}%
		\fi
	}%
	\macc@depth\@ne
	\let\math@bgroup\@empty \let\math@egroup\macc@set@skewchar
	\mathsurround\z@ \frozen@everymath{\mathgroup\macc@group\relax}%
	\macc@set@skewchar\relax
	\let\mathaccentV\macc@nested@a
	\if#41
	\macc@nested@a\relax111{#2}%
	\else
	\def\gobble@till@marker##1\endmarker{}%
	\futurelet\first@char\gobble@till@marker#2\endmarker
	\ifcat\noexpand\first@char A\else
	\def\first@char{}%
	\fi
	\macc@nested@a\relax111{\first@char}%
	\fi
	\endgroup
}
\makeatother

\makeatletter
\newcommand*{\transpose}{%
	{\mathpalette\@transpose{}}%
}
\newcommand*{\@transpose}[2]{%
	\raisebox{\depth}{$\m@th#1\intercal$}%
}
\makeatother

\begin{document}
\title{The $\tau$-Baum--Connes conjecture for group extensions}

\newcommand{\affmark}[1]{\textsuperscript{\normalfont\lowercase{#1}}}

\author[Hang Wang]{Hang Wang\affmark{a}}
\author[Yanru Wang]{Yanru Wang\affmark{b,*}}
\author[Jianguo Zhang]{Jianguo Zhang\affmark{c}}
\author[Dapeng Zhou]{Dapeng Zhou\affmark{d}}

\thanks{\affmark{a}Research Center for Operator Algebras, School of Mathematical Sciences, East China Normal University, 3663 North Zhongshan Road, Shanghai 200062, China.
\newline Email: \texttt{wanghang@math.ecnu.edu.cn}}

\thanks{\affmark{b}Tianyuan Mathematical Center in Southwest China, School of Mathematics, Sichuan University, 24 South Section~1, First Loop Road, Chengdu 610065, China.
\newline Email: \texttt{yanruwang@scu.edu.cn}}

\thanks{\affmark{c}School of Mathematics and Statistics, Shaanxi Normal University, 620 West Chang'an Avenue, Chang'an District, Xi'an 710119, China.
\newline Email: \texttt{jgzhang@snnu.edu.cn}}

\thanks{\affmark{d}School of Statistics and Data Science, Shanghai University of International Business and Economics, 1900 Wenxiang Road, Songjiang District, Shanghai 201620, China.
\newline Email: \texttt{dpzhou@suibe.edu.cn}}

\thanks{\affmark{*}Corresponding author: Yanru Wang.}

\renewcommand{\keywordsname}{Keywords}

\begin{abstract}
We prove that the $\tau$-Baum--Connes conjecture with coefficients is preserved under extensions of countable discrete groups. The proof relies on two key technical ingredients: an orbit decomposition of the $\tau$-Baum--Connes assembly map and an isomorphism criterion for the partial $\tau$-assembly map for direct products. We also establish further permanence properties for subgroups, wreath products, finite direct products, increasing unions, and free products. Using our extension theorem and Meyer's construction, we provide four families of examples in which the $\tau$-Baum--Connes conjecture holds for a fixed coefficient algebra while the Baum--Connes conjecture fails for the same coefficient algebra. Moreover, using a torsion-free group constructed by OpenAI, we obtain counterexamples to the $\tau$-Baum--Connes conjecture with trivial coefficients. As applications, we show that certain relatively hyperbolic groups satisfy the $\tau$-Baum--Connes conjecture with coefficients and hence the Novikov conjecture. Under weaker extension hypotheses, we also generalize the higher index nonvanishing theorem of Antonini, Buss, Engel, and Siebenand to $K$-homology classes detected by arbitrary rational cohomology classes.
\end{abstract}
\maketitle

\section{Introduction}
The celebrated Baum--Connes conjecture, first proposed by Baum and Connes in 1982 (see \cite{BC00}) and later reformulated in \cite{BCH94}, asserts that the assembly map from the equivariant $K$-homology of the classifying space for proper actions of a group to the $K$-theory of its reduced group $C^{*}$-algebra is an isomorphism. The $\tau$-Baum--Connes conjecture, introduced by Antonini, Azzali, and Skandalis (see \cite{AAS20}), is a variant of the Baum--Connes conjecture based on the canonical group trace $\tau$ of a countable discrete group $\Gamma$. In their earlier work \cite{AAS16}, they showed that $\tau$ determines an idempotent $[\tau]\in KK_{\R}^{\Gamma}(\C,\C)$. Using this idempotent, they defined the $\tau$-Baum--Connes assembly map as the restriction of the Baum--Connes assembly map with real coefficients to the $\tau$-parts of its domain and codomain (see \cite[Definition~3.8]{AAS20}). The $\tau$-Baum--Connes conjecture with coefficients asserts that this map is an isomorphism for every $\Gamma$-$C^{*}$-algebra $A$. This conjecture provides a particularly interesting link between the Baum--Connes conjecture with coefficients and the Novikov conjecture. More precisely, Antonini, Azzali, and Skandalis proved that the Baum--Connes conjecture with coefficients implies the $\tau$-Baum--Connes conjecture with coefficients. They also showed that injectivity of the $\tau$-Baum--Connes assembly map with trivial coefficients implies rational injectivity of the reduced Mishchenko--Kasparov assembly map and hence the Novikov conjecture (see \cite{AAS20}). One ingredient in their proof is the fact that the natural map $E\Gamma\to\underline{E}\Gamma$ induces an injective map on equivariant $K$-homology with real coefficients. Later, Gong, Wu, and Yu also used the injectivity of this induced map to prove the Novikov conjecture for discrete groups admitting a metrically proper isometric action on an admissible Hilbert--Hadamard space (see \cite{GWY21}).

There are several important classes of groups for which the Baum--Connes conjecture with coefficients holds. In 2001, Higson and Kasparov achieved a remarkable breakthrough by establishing the Baum--Connes conjecture with coefficients for second countable locally compact groups with the Haagerup property, including amenable groups, free groups, and Coxeter groups (see \cite{HK01}). In his 2002 paper, Lafforgue developed Banach $KK$-theory and used it to prove the Baum--Connes conjecture with trivial coefficients for real reductive Lie groups, hyperbolic groups, and many groups with property~$(T)$, including cocompact lattices in $\mathrm{SL}_3(\mathbb{R})$ and $\mathrm{SL}_3(\mathbb{C})$ (see \cite{Laf02}). In the same year, Mineyev and Yu obtained the Baum--Connes conjecture with trivial coefficients for hyperbolic groups and their subgroups by combining their geometric construction with a theorem of Lafforgue based on Banach $KK$-theory (see \cite{MY02}). Ten years later, Lafforgue proved the Baum--Connes conjecture with coefficients for all hyperbolic groups (see \cite{Laf12}). More recently, Ma, Tiwari, and Yu verified the Baum--Connes conjecture with trivial coefficients for cocompact lattices in Lie groups with finitely many connected components and a reductive identity component, as well as for finite extensions of these lattices (see \cite{MTY26}). In particular, for cocompact lattices in $\mathrm{SL}_n(\mathbb{R})$ and $\mathrm{SL}_n(\mathbb{C})$, their main theorem extends  Lafforgue's result in \cite{Laf02} from $n=3$ to all $n\geq 3$.

Group extensions offer a path to constructing further examples of groups satisfying the Baum--Connes conjecture with coefficients. In his 2000 paper, Chabert constructed a partial assembly map to study the Baum--Connes conjecture with coefficients for semidirect products (see \cite{Cha00}). In 2001, Oyono-Oyono showed that, for an extension $1\to N\to G\xrightarrow{q}G/N\to 1$ of countable discrete groups, the Baum--Connes conjecture with coefficients holds for $G$ if it holds for $G/N$ and for the preimages of all finite subgroups of $G/N$ (see \cite{Oyo01a}). In the same year, Chabert and Echterhoff obtained an analogous criterion for extensions of second countable locally compact Hausdorff groups. For any separable $G$-$C^{*}$-algebra $B$, they showed that $G$ satisfies the Baum--Connes conjecture with coefficients in $B$ if and only if $G/N$ satisfies the conjecture with coefficients in $B\rtimesr N$, equipped with the decomposition twisted action of $(G,N)$. Their assumptions were that $G/N$ has a compact open subgroup and that $q^{-1}(K)$ satisfies the conjecture with coefficients in $B$ for every compact open subgroup $K\leq G/N$ (see \cite{CE01}). In 2004, Chabert, Echterhoff, and Oyono-Oyono used going-down functors to obtain the same result provided that $q^{-1}(K)$ satisfies the conjecture with coefficients in $B$ for every compact subgroup $K\leq G/N$ (see \cite{CEO04}). In 2007, Schick proved the Baum--Connes conjecture with coefficients for all torsion-free finite extensions of pure braid groups, in particular for Artin's full braid groups (see \cite{Sch07}). In 2025, Nishikawa and Petrosyan demonstrated that if $N\wr F$ and $(G/N)\wr F$ satisfy the Baum--Connes conjecture with coefficients for every finite group $F$, then $G\wr F$ also satisfies the conjecture for every finite group $F$ (see \cite{NP25}).

However, for a fixed coefficient algebra, knowing that the kernel satisfies the Baum--Connes conjecture does not guarantee that the extension group does, even when the quotient is finite. In 2025, building on a counterexample of Higson, Lafforgue, and Skandalis \cite{HLS02}, Meyer constructed a group $G=M\times F$, with $F=\Z/p\Z$ for a prime $p$, and a $G$-$C^{*}$-algebra $D$ such that $M$ satisfies the Baum--Connes conjecture with coefficients in $D$ under the restricted action, while $G$ fails the conjecture with the same coefficients (see \cite{Me25}). Motivated by Meyer's counterexample, we seek conditions on the kernel and the quotient under which the $\tau$-Baum--Connes conjecture with coefficients holds for the extension group.
\begin{question}\label{q1}
Is the $\tau$-Baum--Connes conjecture with coefficients preserved under extensions of countable discrete groups?
\end{question}

Our main theorem gives an affirmative answer to Question~\ref{q1}.
\begin{theorem}[see Theorem~\ref{th 3.1}]\label{th 1.2}
Let
\begin{equation}
1\rightarrow\Gamma_{0}\rightarrow\Gamma_{1}\rightarrow\Gamma_{2}\rightarrow 1
\end{equation}
be an exact sequence of countable discrete groups. Suppose that $\Gamma_{0}$ and $\Gamma_2$ satisfy the $\tau$-Baum--Connes conjecture with coefficients. Then $\Gamma_{1}$ satisfies the $\tau$-Baum--Connes conjecture with coefficients.
\end{theorem}

Theorem~\ref{th 1.2} provides a method for constructing further examples of groups satisfying the $\tau$-Baum--Connes conjecture with coefficients by forming extensions of groups already known to satisfy it. Each such extension group also satisfies the Novikov conjecture by \cite[Theorem~6.2]{AAS20}. 
Building on our extension theorem, we establish further permanence properties of the $\tau$-Baum--Connes conjecture with coefficients under passage to subgroups, finite direct products, countable increasing unions, restricted wreath products, and countable free products (see Theorem~\ref{th:inherit}).

By \cite[Theorem~3.10]{AAS20}, the Baum--Connes conjecture with coefficients implies the $\tau$-Baum--Connes conjecture with coefficients. Moreover, for a Gromov monster group $\Gamma$, Higson, Lafforgue, and Skandalis used expanders to construct a counterexample to the Baum--Connes conjecture with coefficients in $A=\ell^\infty(\N;c_0(\Gamma))$ (see \cite{HLS02}). Using the same construction, Antonini, Azzali, and Skandalis obtained a counterexample to the $\tau$-Baum--Connes conjecture with commutative coefficients (see \cite{AAS20}). These results, however, do not distinguish the two conjectures for a fixed coefficient algebra. This leads us to pose the following question:
\begin{question}\label{q2}
Is there a countable discrete group $\Gamma$ for which the $\tau$-Baum--Connes conjecture holds with coefficients in some $\Gamma$-$C^{*}$-algebra $A$ while the Baum--Connes conjecture
fails with the same coefficients?
\end{question}

Combining the fixed-coefficient version of Theorem~\ref{th 1.2} with Meyer's construction~\cite{Me25}, we give an affirmative answer to Question~\ref{q2} as follows.
\begin{example}[see Example~\ref{ex: meyer}]\label{ex:1.4}
There exist a countable discrete group $G$, a separable $G$-$C^{*}$-algebra $A$, a prime $p$, and an action of $F=\mathbb Z/p\mathbb Z$ on $B=\mathcal O_2\otimes\mathcal K$ such that, for the product action on $A\otimes B$, the Baum--Connes assembly map $\mu_{G\times F, A\otimes B}$ is not an isomorphism, whereas the $\tau$-Baum--Connes assembly map $\mu_{\tau_{G\times F}, A\otimes B}^{G\times F}$ is an isomorphism. Both the domain and codomain of $\mu_{\tau_{G\times F}, A\otimes B}^{G\times F}$ are zero.
\end{example}

Applying the induction isomorphism to Example~\ref{ex:1.4}, we obtain additional examples arising from direct products, group extensions, free products, and finite wreath products. In each case, the $\tau$-Baum--Connes conjecture holds for a fixed coefficient algebra, while the Baum--Connes conjecture fails for the same coefficient algebra (see Corollary~\ref{cor: families}). We also construct a pointwise outer action on a stable Kirchberg algebra for which the same distinction holds and the $\tau$-Baum--Connes assembly map has nonzero codomain.

As for counterexamples, we combine the noninjectivity result in \cite[Theorem~1.1]{OA26b} with the fixed-coefficient version of our extension theorem to obtain countable discrete groups for which the $\tau$-Baum--Connes conjecture fails with trivial coefficients (see Subsection~\ref{s5.2}).

Finally, we give two applications. The first concerns relatively hyperbolic groups. Combining Theorem~\ref{th 1.2} with the approach developed by Nishikawa and Petrosyan in the proof of \cite[Theorem~6.2]{NP25}, we obtain the following theorem.

\begin{theorem}[see Theorem~\ref{th 6.1}]\label{th:hyperbolic}
Let $G$ be a countable discrete group hyperbolic relative to a finite family of subgroups $\{H_i\}_{i=1}^{m}$. Suppose that each $H_i$ is residually finite and satisfies the $\tau$-Baum--Connes conjecture
with coefficients. Then $G$ satisfies the $\tau$-Baum--Connes conjecture with coefficients and hence the Novikov conjecture.
\end{theorem}

Theorem~\ref{th:hyperbolic} differs from earlier results in its hypotheses on the peripheral subgroups. Nishikawa and Petrosyan proved that if each peripheral subgroup $H_i$ is residually finite and $H_i\wr F$ satisfies the Baum--Connes conjecture with coefficients for every finite group $F$, then $G\wr F$ satisfies the same conjecture for every finite group $F$ (see \cite[Theorem~6.2]{NP25}). In Theorem~\ref{th:hyperbolic}, we retain residual finiteness but weaken the assembly hypothesis by requiring only that each $H_i$ satisfy the $\tau$-Baum--Connes conjecture with coefficients. Although our conclusion is weaker, it still implies the Novikov conjecture for $G$. 

In their approach to the Novikov conjecture via the coarse Baum--Connes conjecture, Fukaya and Oguni require each peripheral subgroup $H_i$ to admit a finite model for $\underline{E}H_i$ (see \cite{FO12}). Our theorem does not require such finite models. For example, let $H=\Z\wr\Z$. Theorem~\ref{th:hyperbolic} establishes the Novikov conjecture for $G=H*\Z$, whereas the criterion of Fukaya and Oguni does not apply to the peripheral structure $\{H,\Z\}$, since $H$ admits no finite-dimensional model for $\underline{E}H$ (see Example~\ref{ex:6.4}).

Our second application is inspired by the higher-index nonvanishing theorem of Antonini, Buss, Engel, and Siebenand (see \cite[Theorem~B]{ABES21}). Under the assumptions on the kernel and the quotient stated below, we remove their requirement that the detecting class lie in the subring of rational cohomology generated by classes of degree at most two.

\begin{theorem}[see Theorem~\ref{th:index}]
Let $1\to\Gamma_0\to\Gamma_1\to\Gamma_2\to 1$ be a short exact sequence of countable discrete groups. Assume that $\Gamma_0$ satisfies the $\tau$-Baum--Connes conjecture with trivial
coefficients and that the $\tau$-Baum--Connes assembly map for $\Gamma_2$ is injective for all coefficients. Let $C_\nu^*(\Gamma_1)$ be any $C^*$-completion of $\C[\Gamma_1]$ with $\|\cdot\|_r\leq\|\cdot\|_\nu\leq\|\cdot\|_{\max}$. Then the Mishchenko--Kasparov assembly map
\begin{equation*}
\mutilde_{\Gamma_1,\nu}\colon K_{*}(B\Gamma_{1})\rightarrow K_{*}(C_{\nu}^{*}(\Gamma_{1}))
\end{equation*}
is rationally injective. In particular, if $x\in K_*(B\Gamma_1)$ satisfies $\langle c,\ch(x)\rangle\neq 0$ for some $c\in H^*(B\Gamma_1;\Q)$, then $\mutilde_{\Gamma_1,\nu}(x)$ has infinite order in $K_*(C_\nu^*(\Gamma_1))$.
\end{theorem}
As a corollary, we obtain a nonvanishing criterion for higher indices of elliptic operators on closed manifolds (see Corollary~\ref{cor:geometric-index}).

The paper is organized as follows. In Section~\ref{s2}, we review the $\tau$-Baum--Connes conjecture with coefficients and its relations to the Baum--Connes conjecture with coefficients and the Novikov conjecture. In Section~\ref{s3}, we prove our extension theorem and derive a version for a fixed coefficient algebra. In Section~\ref{s4}, we establish further permanence properties of the $\tau$-Baum--Connes conjecture with coefficients under passage to subgroups, finite direct products, countable increasing unions, restricted wreath products, and countable free products. In Section~\ref{s5}, we construct four families of examples in which the $\tau$-Baum--Connes conjecture holds for a fixed coefficient algebra while the Baum--Connes conjecture fails for the same coefficient algebra. Moreover, we derive counterexamples to the $\tau$-Baum--Connes conjecture with trivial coefficients from the noninjectivity result in \cite{OA26b}. In Section~\ref{s6}, we show that the $\tau$-Baum--Connes conjecture with coefficients holds for countable discrete groups hyperbolic relative to a finite family of residually finite subgroups satisfying the same conjecture. In Section~\ref{s7},  we adapt the proof of our extension theorem to generalize the higher-index nonvanishing result of Antonini, Buss, Engel, and Siebenand~\cite{ABES21} to $K$-homology classes detected by arbitrary rational cohomology classes.

\section{The $\tau$-Baum--Connes conjecture with coefficients}\label{s2}
In this section, we review the $\tau$-Baum--Connes conjecture with coefficients introduced by Antonini, Azzali, and Skandalis \cite{AAS20} for a countable discrete group $\Gamma$ with canonical group trace $\tau$. In Subsection~\ref{s2.1}, we describe the $\tau$-element of $\Gamma$ and the $\tau$-parts of equivariant $KK$-theory and of the $K$-theory of reduced crossed products, both with real coefficients. In Subsection~\ref{s2.2}, we introduce the classifying spaces $E\Gamma$ and $\underline{E}\Gamma$ and define their equivariant $K$-homology with real coefficients. In Subsection~\ref{s2.3}, we define the $\tau$-Baum--Connes assembly map, formulate the $\tau$-Baum--Connes conjecture with coefficients, and recall its relations to the Baum--Connes conjecture with coefficients and the Novikov conjecture.

Throughout the paper, we use $\otimes$ to denote the minimal tensor product of $C^{*}$-algebras and $\boxtimes$ to denote the exterior Kasparov product.

\subsection{$KK$-theory with real coefficients and the $\tau$-element}\label{s2.1}
In this subsection, we first recall the notion of equivariant $KK$-theory with real coefficients. We then review the $\tau$-element associated with the canonical group trace and its basic properties. Finally, we define the $\tau$-parts of equivariant $KK$-theory with real coefficients and of the $K$-theory with real coefficients of reduced crossed products.

We recall the definition of equivariant $KK$-theory with real coefficients from \cite[Definition~1.12]{AAS16}. 
\begin{definition}[\cite{AAS16}]
Let $\Gamma$ be a countable discrete group, and let $A$ and $B$ be $\Gamma$-$C^{*}$-algebras. We define
\begin{equation*}
KK_{\R}^{\Gamma}(A, B)=\ilim_{M} KK^{\Gamma}(A, B\otimes M),
\end{equation*}
where $M$ runs over all $\II_{1}$-factors acting on a fixed separable Hilbert space and equipped with the trivial $\Gamma$-action. The connecting maps are induced by unital trace-preserving embeddings
of the $\II_{1}$-factors.
\end{definition}

\begin{remark}
When we need to extend a result from separable $A$ to arbitrary $A$,  we adopt the projective limit convention of \cite[Section~2.1 and Remark~2.4(4)]{AAS20} and write
\begin{equation*}
\begin{aligned}
KK^\Gamma(A,B)
  &:= \varprojlim_{A'\subseteq A} KK^\Gamma(A',B),\\
KK^\Gamma_{\R}(A,B)
  &:= \varprojlim_{A'\subseteq A} KK^\Gamma_{\R}(A',B),
\end{aligned}
\end{equation*}
where $A'$ ranges over the separable $\Gamma$-$C^{*}$-subalgebras of $A$, and the connecting maps are restriction maps induced by inclusions.
\end{remark}

We next turn to the $\tau$-element of a discrete group $\Gamma$, which arises from the canonical trace on $C^*\Gamma$; see \cite[Definition~1.7]{AAS16} and \cite[Section~3]{AAS20}.
\begin{definition}[\cite{AAS16}]
Let $\Gamma$ be a discrete group, and let $\tau\colon C^{*}\Gamma\to\C$ be its canonical group trace. We say that the $\tau$-element of $\Gamma$ is the class $[\tau]\in KK_{\R}^{\Gamma}(\C, \C)$ corresponding to the class induced by the trace $\tau$ under the canonical isomorphism
\begin{equation*}
KK_{\R}(C^{*}\Gamma,\C)\cong KK_{\R}^{\Gamma}(\C,\C).
\end{equation*}
\end{definition}

\begin{remark}
The following statements hold:
\begin{enumerate}
\item $[\tau]$ is an idempotent, that is, $[\tau]\boxtimes[\tau]=[\tau]$ (see \cite{AAS16}).
\item $[\tau]$ is central in $KK_{\R}^{\Gamma}$, that is, for any $\Gamma$-$C^{*}$-algebras $A$ and $B$ and any $[x]\in KK^{\Gamma}_{\R}(A, B)$, we have $[x]\boxtimes [\tau]=[\tau]\boxtimes [x]$ (see \cite[Lemma~2.2]{AAS20}).
\item For any subgroup $H\leq\Gamma$, the $\tau$-element $[\tau]$ of $\Gamma$ restricts to the $\tau$-element $[\tau_H]$ of $H$, that is, $\operatorname{Res}^{\Gamma}_{H}[\tau]=[\tau_H]$.
\end{enumerate}
\end{remark}

We next use the idempotent $[\tau]$ to define the $\tau$-part of equivariant $KK$-theory, as in \cite[Definition~3.1]{AAS20}. This definition will be used to describe the domain of the $\tau$-Baum--Connes assembly map.
\begin{definition}[\cite{AAS20}]
Let $\Gamma$ be a countable discrete group, and let $A$ and $B$ be two $\Gamma$-$C^{*}$-algebras. Let $[\tau]\in KK^{\Gamma}_{\R}(\C, \C)$ be the $\tau$-element of $\Gamma$. We define the $\tau$-part of $KK_{\R}^{\Gamma}(A, B)$ as the image of the map given by right multiplication by $[\tau]$:
\begin{equation*}
KK_{\R}^{\Gamma}(A,B)_{\tau}:=\{x\boxtimes[\tau]\mid x\in KK_{\R}^{\Gamma}(A,B)\}.
\end{equation*}
\end{definition}

On the analytic side, we use $[\tau]$ and the reduced descent map to define the $\tau$-part of the $K$-theory of reduced crossed products, as in \cite[Definition~3.2]{AAS20}. This $\tau$-part is the codomain of the $\tau$-Baum--Connes assembly map. Here we write $K_{*,\R}(D):=KK_{*,\R}(\C,D)$.
\begin{definition}[\cite{AAS20}]
Let $\Gamma$ be a countable discrete group, let $A$ be a $\Gamma$-$C^{*}$-algebra, and let $J^{\Gamma}_{r}\colon KK_{\R}^{\Gamma}(A,A)\longrightarrow KK_{\R}(A\rtimesr\Gamma,A\rtimesr\Gamma)$ be the reduced descent map with real coefficients. Let $1_{A}$ denote the unit of $KK^{\Gamma}(A, A)$, and let $[\tau]_{r}:=J^{\Gamma}_{r}(1_{A}\boxtimes [\tau])$. We define the $\tau$-part of $K_{*, \R}(A\rtimesr\Gamma)$ as the image of the map given by right multiplication by the idempotent $[\tau]_{r}$:
\begin{equation*}
K_{*,\R}(A\rtimesr\Gamma)_{\tau}:=\{\xi\otimes_{A\rtimesr\Gamma}[\tau]_r\mid \xi\in K_{*,\R}(A\rtimesr\Gamma)\}.
\end{equation*}
\end{definition}

\subsection{Classifying spaces and equivariant $K$-homology}\label{s2.2}
In this subsection, we first review the classifying space $B\Gamma$ of a countable discrete group $\Gamma$ and its universal cover $E\Gamma$, as well as the classifying space $\underline{E}\Gamma$
for proper $\Gamma$-actions. We then introduce equivariant $K$-homology with real coefficients for $\underline{E}\Gamma$ and $E\Gamma$ and recall that the natural map $E\Gamma\to\underline{E}\Gamma$ identifies the equivariant $K$-homology of $E\Gamma$ with the $\tau$-part of the equivariant $K$-homology of $\underline{E}\Gamma$.

We begin with the definition of the classifying space for a countable discrete group.
\begin{definition}[\cite{WY20}]
Let $\Gamma$ be a countable discrete group. We say that a classifying space for $\Gamma$ is a connected CW complex $B\Gamma$ with fundamental group $\Gamma$ and a contractible universal cover $E\Gamma$.
\end{definition}

Equipped with its natural $\Gamma$-action, $E\Gamma$ is a classifying space for free and proper $\Gamma$-actions.

\begin{example}
The following are three basic examples of classifying spaces $B\Gamma$ and their universal covers $E\Gamma$.
\begin{enumerate}
\item If $\Gamma=\Z^{2}$, then $B\Gamma=\T^{2}$ with universal cover $E\Gamma=\R^{2}$.
\item If $\Gamma=F_{2}$ is the free group on two generators, then $B\Gamma=S^{1}\vee S^{1}$ with universal cover $E\Gamma=T$, where $T$ is a four-regular Cayley tree of $F_{2}$.
\item If $\Gamma=\Z/2\Z$, then $B\Gamma=\R P^{\infty}$ with universal cover $E\Gamma=S^{\infty}$.
\end{enumerate}
\end{example}

The action of $\Gamma$ on $E\Gamma$ is free. To allow nontrivial finite stabilizers, we turn to the classifying space for proper $\Gamma$-actions introduced by Baum and Connes \cite{BC88}. We follow the formulation in \cite{WY20}.
\begin{definition}[\cite{BC88, WY20}]
Let $\Gamma$ be a countable discrete group.  A classifying space for proper $\Gamma$-actions is a topological space $\underline{E}\Gamma$ equipped with a proper $\Gamma$-action and satisfying the following universal property: for every proper $\Gamma$ simplicial complex $X$, there exists a continuous $\Gamma$-equivariant map $f: X\to\underline{E}\Gamma$ that is unique up to $\Gamma$-homotopy.
\end{definition}

\begin{example}
The following are two basic examples of classifying spaces for proper actions.
\begin{enumerate}
\item If $\Gamma=\Z/2\Z$, then $\underline{E}\Gamma=\{*\}$ for the trivial action (see \cite[Section~2]{BCH94}).
\item If $\Gamma=D_{\infty}$ is the infinite dihedral group acting on $\R$ by integer translations and reflection about the origin, then $\underline{E}\Gamma=\R$ for this action (see \cite[Example~7.4.9(i)]{WY20}).
\end{enumerate}
\end{example}

\begin{remark}
The following statements hold:
\begin{enumerate}
\item $B\Gamma=E\Gamma/\Gamma$, and $B\Gamma$ is a $K(\Gamma, 1)$-space (see \cite[Section~1.B]{Hat02}).
\item Analogously to $\underline{E}\Gamma$, the space $E\Gamma$ has the following universal property: every free and proper $\Gamma$-space $Z$ admits a $\Gamma$-equivariant map to $E\Gamma$ that is unique up to $\Gamma$-homotopy.
\item If $\Gamma$ is torsion-free, then we may take $\underline{E}\Gamma=E\Gamma=\widetilde{B\Gamma}$, the universal cover of $B\Gamma$.
\item We may take $\underline{E}\Gamma$ to be a $\Gamma$-CW-complex such that the fixed point set $(\underline{E}\Gamma)^{H}$ is empty whenever $H$ is an infinite subgroup of $\Gamma$, and is contractible whenever $H$ is a finite subgroup (see \cite[Section~4.2]{GJV19}).
\end{enumerate}
\end{remark}

Following \cite{AAS20}, we define equivariant $K$-homology with real coefficients for $\underline{E}\Gamma$ and $E\Gamma$.
\begin{definition}[\cite{AAS20}]\label{def:proper}
Let $\Gamma$ be a countable discrete group, let $A$ be a $\Gamma$-$C^{*}$-algebra, and let $\underline{E}\Gamma$ be a classifying space for proper $\Gamma$-actions. We define the equivariant $K$-homology with real coefficients by
\begin{equation*}
KK_{*,\R}^{\Gamma}(\underline{E}\Gamma; A)=\ilim_{\substack{Y\subseteq\underline{E}\Gamma\\
Y\ \Gamma\text{-compact}}} KK_{*,\R}^{\Gamma}(C_{0}(Y), A),
\end{equation*}
where $Y$ runs over all the proper, cocompact, $\Gamma$-invariant subspaces of $\underline{E}\Gamma$.
\end{definition}

\begin{definition}[\cite{AAS20}]
Let $\Gamma$ be a countable discrete group, let $A$ be a $\Gamma$-$C^{*}$-algebra, and let $E\Gamma$ be a classifying space for free and proper $\Gamma$-actions. We define the equivariant $K$-homology with real coefficients by
\begin{equation*}
KK_{*,\R}^{\Gamma}(E\Gamma; A)=\varinjlim_{\substack{Y\subseteq E\Gamma\\
Y\ \Gamma\text{-compact}}} KK_{*, \R}^{\Gamma}(C_{0}(Y), A),
\end{equation*}
where $Y$ runs over all the free, proper, cocompact $\Gamma$-subspaces of $E\Gamma$.
\end{definition}

\begin{remark}
The following statements hold:
\begin{enumerate}
\item By compatibility of the $[\tau]$-action with the connecting maps, we define
\begin{equation*}
KK_{*,\R}^{\Gamma}(\underline{E}\Gamma; A)_\tau:=\{x\boxtimes[\tau]\mid x\in KK_{*,\R}^{\Gamma}(\underline{E}\Gamma;A)\}.
\end{equation*}
\item By \cite[Theorem~5.4]{AAS20}, the natural map $\sigma\colon E\Gamma\to\underline{E}\Gamma$ induces an isomorphism
\begin{equation*}
\sigma_{*}\colon KK_{*,\R}^{\Gamma}(E\Gamma; A)\xrightarrow{\cong} KK_{*,\R}^{\Gamma}(\underline{E}\Gamma; A)_{\tau}.
\end{equation*}
\item For trivial coefficients, \cite[Remark~6.1]{AAS20} gives
\begin{equation*}
KK_{*, \R}^{\Gamma}(E\Gamma)\cong K_{*,\R}(B\Gamma)\cong K_{*}(B\Gamma)\otimes\R,
\end{equation*}
where $K_{*}(B\Gamma)$ denotes the $K$-homology of $B\Gamma$ and $K_{*,\R}(B\Gamma)$ denotes its version with real coefficients.
\end{enumerate}
\end{remark}

\subsection{The $\tau$-Baum--Connes assembly map}\label{s2.3}
In this subsection, we review the Baum--Connes assembly map with coefficients and the reduced Mishchenko--Kasparov assembly map. We then define the $\tau$-Baum--Connes assembly map by restricting the Baum--Connes assembly map with real coefficients to the $\tau$-parts of its domain and codomain. Furthermore, we formulate the $\tau$-Baum--Connes conjecture for a fixed coefficient algebra and for all coefficients. Finally, we recall that the Baum--Connes conjecture with coefficients implies its $\tau$-version and that injectivity of the $\tau$-Baum--Connes assembly map with trivial coefficients implies the Novikov conjecture.

We recall the Kasparov projector associated with a cut-off function, following the formulation in
\cite[Section~6.2]{Val02}.
\begin{definition}\label{def:projector}
Let $\Gamma$ and $\underline{E}\Gamma$ be as in Definition~\ref{def:proper}, and let $Y\subseteq\underline{E}\Gamma$ be a proper $\Gamma$-compact, $\Gamma$-invariant subspace. We say that a nonnegative function $\psi\in C_c(Y)$ is a cut-off function if $\sum_{\gamma\in\Gamma}\gamma(\psi)=1$. We associate with $\psi$ the projection
\begin{equation*}
\pi_{\psi}=\sum_{\gamma\in\Gamma}\psi^{1/2}\gamma(\psi)^{1/2}\delta_{\gamma}\in C_{0}(Y)\rtimesr\Gamma.
\end{equation*}
We say that the class $P_{Y}:=[\pi_\psi]\in KK(\C, C_{0}(Y)\rtimesr\Gamma)$ is the Kasparov projector associated with $Y$. This class is independent of the choice of $\psi$.
\end{definition}

For each such $Y$, we first apply the reduced descent map and then take the Kasparov product on the left with $P_Y$. Passing to the direct limit over $Y$ gives the Baum--Connes assembly map with coefficients.
\begin{definition}[\cite{BCH94}]
Let $\Gamma$ be a countable discrete group, and let $A$ be a $\Gamma$-$C^{*}$-algebra. The Baum--Connes assembly map with coefficients in $A$ is the homomorphism
\begin{equation*}
\mu_{\Gamma, A}\colon KK_{*}^{\Gamma}(\underline{E}\Gamma; A)\to K_{*}(A\rtimesr\Gamma), \quad [Y, x]\mapsto P_{Y}\otimes_{C_{0}(Y)\rtimesr\Gamma}J_{r}^{\Gamma}(x),
\end{equation*}
where $[Y,x]$ denotes the image of $x\in KK_*^\Gamma(C_0(Y),A)$ in the inductive limit.
\end{definition}
When $A=\C$ with the trivial $\Gamma$-action, we write $\mu$ for $\mu_{\Gamma,\C}$.

We now formulate the Baum--Connes conjecture for a fixed coefficient algebra and for all coefficients (see \cite{BCH94}).
\begin{conjecture}[Baum--Connes conjecture with coefficients]
Let $\Gamma$ be a countable discrete group. We say that $\Gamma$ satisfies the Baum--Connes conjecture with coefficients in a $\Gamma$-$C^{*}$-algebra $A$ if $\mu_{\Gamma, A}$ is an isomorphism. We say that $\Gamma$ satisfies the Baum--Connes conjecture with coefficients if $\mu_{\Gamma, A}$ is an isomorphism for every $\Gamma$-$C^{*}$-algebra $A$.
\end{conjecture}

For trivial coefficients, precomposing $\mu$ with the map induced by $\sigma\colon E\Gamma\to\underline{E}\Gamma$ gives the reduced Mishchenko--Kasparov assembly map.
\begin{definition}[\cite{BCH94, AAS20}]
Let $\Gamma$ be a countable discrete group, and let $B\Gamma$ be a classifying space for $\Gamma$. The reduced Mishchenko--Kasparov assembly map is defined by
\begin{equation*}
\mutilde=\mu\circ\sigma_{*}\colon K_{*}(B\Gamma)\rightarrow K_{*}(C_{r}^{*}(\Gamma)),
\end{equation*}
where $\sigma_*$ is induced by $\sigma\colon E\Gamma\to\underline{E}\Gamma$ under the identification $K_*(B\Gamma)\cong KK_*^\Gamma(E\Gamma)$.
\end{definition}

To obtain the Baum--Connes assembly map with real coefficients, we take the direct limit of the maps $\mu_{\Gamma, A\otimes M}$ as $M$ ranges over the $\II_{1}$-factors with trivial $\Gamma$-action (see \cite[Lemma~3.7]{AAS20}).
\begin{definition}[\cite{AAS20}]
Let $\Gamma$ be a countable discrete group, let $A$ be a $\Gamma$-$C^{*}$-algebra, and let $J_{r}^{\Gamma}$ denote the reduced descent map with real coefficients. The Baum--Connes assembly map with real coefficients is the homomorphism
\begin{equation*}
\begin{aligned}
\mu_{\R,A}^{\Gamma}\colon KK_{*,\R}^{\Gamma}(\underline{E}\Gamma;A)
&\longrightarrow K_{*,\R}(A\rtimesr\Gamma), \\
[Y,x] &\longmapsto P_Y\otimes_{C_0(Y)\rtimesr\Gamma} J_r^\Gamma(x),
\end{aligned}
\end{equation*}
where $Y$ runs over all proper, cocompact, $\Gamma$-invariant subspaces of $\underline{E}\Gamma$ and $[Y,x]$ denotes the image of $x\in KK_{*,\R}^{\Gamma}(C_0(Y),A)$ in the direct limit.
\end{definition}

By \cite[Section~3.3.3]{AAS20}, the Baum--Connes assembly map with real coefficients is compatible with the actions of $[\tau]$ on its domain and $[\tau]_r$ on its codomain. Thus, $\mu_{\R,A}^{\Gamma}$ maps the $\tau$-part of its domain into the $\tau$-part of its codomain.
\begin{definition}[\cite{AAS20}]
Let $\Gamma$ be a countable discrete group, and let $A$ be a $\Gamma$-$C^{*}$-algebra. The $\tau$-Baum--Connes assembly map with coefficients in $A$ is the restriction of $\mu_{\R,A}^{\Gamma}$:
\begin{equation*}
\begin{aligned}
\mu_{\tau,A}^{\Gamma}\colon
KK_{*,\R}^{\Gamma}(\underline{E}\Gamma;A)_\tau
&\longrightarrow K_{*,\R}(A\rtimesr\Gamma)_\tau, \\
x\boxtimes[\tau]
&\longmapsto \mu_{\R,A}^{\Gamma}(x)
   \otimes_{A\rtimesr\Gamma}[\tau]_r,
\end{aligned}
\end{equation*}
where $x\in KK_{*,\R}^{\Gamma}(\underline{E}\Gamma;A)$.
\end{definition}

\begin{remark}
Via the isomorphism $\sigma_*$ of \cite[Theorem~5.4(2)]{AAS20}, the $\tau$-Baum--Connes assembly map on the free model is given by
\begin{equation*}
\mu_{\tau,A}^{\Gamma}\circ\sigma_{*} \colon KK_{*,\R}^{\Gamma}(E\Gamma;A) \longrightarrow K_{*,\R}(A\rtimesr\Gamma)_\tau.
\end{equation*}
When $\Gamma$ and $A$ are clear from the context, we write $\mu_{\R}$ and $\mu_{\tau}$ for $\mu_{\R,A}^{\Gamma}$ and $\mu_{\tau,A}^{\Gamma}$, respectively.
\end{remark}

We formulate the $\tau$-Baum--Connes conjecture for a fixed coefficient algebra and for all coefficients (see \cite[Conjecture~3.9]{AAS20}).
\begin{conjecture}[$\tau$-Baum--Connes conjecture with coefficients]
Let $\Gamma$ be a countable discrete group. We say that $\Gamma$ satisfies the $\tau$-Baum--Connes conjecture with coefficients in a $\Gamma$-$C^{*}$-algebra $A$ if $\mu_{\tau, A}^{\Gamma}$ is an isomorphism. We say that $\Gamma$ satisfies the $\tau$-Baum--Connes conjecture with coefficients if $\mu_{\tau, A}^{\Gamma}$ is an isomorphism for every $\Gamma$-$C^{*}$-algebra $A$.
\end{conjecture}

The following theorem yields the implication from the Baum--Connes conjecture with coefficients to the $\tau$-Baum--Connes conjecture with coefficients.
\begin{theorem}[{\cite[Theorem~3.10]{AAS20}}]\label{th:bc-to-tau}
Let $\Gamma$ be a countable discrete group, and let $A$ be a $\Gamma$-$C^{*}$-algebra. Suppose that for every $\II_1$-factor $N$ equipped with the trivial $\Gamma$-action, the Baum--Connes
assembly map
\begin{equation*}
\mu_{\Gamma,A\otimes N}\colon KK_*^\Gamma(\underline{E}\Gamma;A\otimes N)\longrightarrow K_*((A\otimes N)\rtimesr\Gamma)
\end{equation*}
is injective (respectively, surjective). Then both $\mu_{\R,A}^{\Gamma}$ and $\mu_{\tau,A}^{\Gamma}$ are injective (respectively, surjective).
\end{theorem}

The following theorem shows that injectivity of the $\tau$-Baum--Connes assembly map with trivial coefficients implies the Novikov conjecture.
\begin{theorem}[{\cite[Theorem~6.2]{AAS20}}]\label{th:Mishchenko}
Let $\Gamma$ be a countable discrete group. If the $\tau$-Baum--Connes assembly map with trivial coefficients is injective, then the reduced Mishchenko--Kasparov assembly map
\begin{equation*}
\mutilde\colon K_*(B\Gamma)\longrightarrow K_*(C_r^*(\Gamma))
\end{equation*}
is rationally injective. Consequently, $\Gamma$ satisfies the Novikov conjecture.
\end{theorem}

\begin{remark}
The third author obtained another sufficient condition for rational injectivity of $\mutilde$: if $\Gamma$ has a normal subgroup $N$ of finite index and $N$ satisfies the rational Baum--Connes conjecture
with trivial coefficients, then $\mutilde$ is rationally injective (see \cite[Corollary~1.10]{Zha26}).
\end{remark}

Throughout the paper, we use the following reduction: to prove the Baum--Connes conjecture with coefficients or its $\tau$-version for a countable discrete group $\Gamma$, it suffices to consider
separable $\Gamma$-$C^{*}$-algebras.

To see this, let $A$ be a $\Gamma$-$C^{*}$-algebra, and let $A_1$ range over the separable $\Gamma$-$C^{*}$-subalgebras of $A$. By \cite[Lemma~2.1 and Remark~2.4(4)]{AAS20} and naturality in the coefficient algebra, the Baum--Connes assembly map $\mu_{\Gamma,A}$ and its version $\mu_{\R,A}^{\Gamma}$ with real coefficients are the direct limits of $\mu_{\Gamma, A_1}$ and $\mu_{\R, A_1}^{\Gamma}$, respectively. Since the connecting maps commute with the respective projections onto the $\tau$-parts of the domain and codomain, the same holds for $\mu_{\tau,A}^{\Gamma}$.

\section{The $\tau$-Baum--Connes conjecture for group extensions}\label{s3}
In this section, we prove that the $\tau$-Baum--Connes conjecture with coefficients is preserved under extensions of countable discrete groups. In Subsection~\ref{ss:orbit}, we establish an orbit decomposition of the $\tau$-Baum--Connes assembly map for actions on discrete spaces. In Subsection~\ref{ss:partial}, we factor the $\tau$-Baum--Connes assembly map for a direct product through the partial $\tau$-assembly map and give a sufficient condition for the latter to be an isomorphism. In Subsection~\ref{ss:proof}, we combine this factorization with orbit decomposition for two transitive actions to prove the extension theorem. Finally, we derive a fixed-coefficient version of the extension
theorem by the same argument and use it to construct examples and counterexamples in Section~\ref{s5}.

The main theorem of this paper is as follows:
\begin{theorem}[Extension permanence]\label{th 3.1}
Let
\begin{equation}\label{exact}
1\rightarrow\Gamma_{0}\rightarrow\Gamma_{1}\rightarrow\Gamma_{2}\rightarrow 1
\end{equation}
be an exact sequence of countable discrete groups.  For $i=0,1,2$, let $[\tau_i]$ denote the $\tau$-element of $\Gamma_i$. Suppose that $\Gamma_0$ and $\Gamma_2$ satisfy the $\tau$-Baum--Connes
conjecture with coefficients. Then $\Gamma_1$ satisfies the $\tau$-Baum--Connes conjecture with coefficients.
\end{theorem}

\subsection{Orbit decomposition of the $\tau$-Baum--Connes assembly map}\label{ss:orbit} 
In this subsection, we establish a $\tau$-version of Oyono-Oyono's orbit decomposition theorem
\cite[Theorem~3.2]{Oyo01b}. For a countable discrete group $\Gamma$ acting on a discrete
space $Z$ and a $\Gamma$-$C^{*}$-algebra $A$, we decompose the $\tau$-Baum--Connes assembly map for $\Gamma$ with coefficients in $A\otimes C_{0}(Z)$ into the direct sum of the $\tau$-Baum--Connes assembly maps for the stabilizers $\Gamma_{s}$ with coefficients in $A$, where $s$ ranges over a set of $\Gamma$-orbit representatives in $Z$. In the proof of Theorem~\ref{th 3.1}, we use this decomposition twice.

\begin{theorem}\label{th 3.2}
Let $\Gamma$ be a countable discrete group acting on a discrete space $Z$, let $A$ be a $\Gamma$-$C^{*}$-algebra,  and let $S\subseteq Z$ be a set of $\Gamma$-orbit representatives. For each $s\in S$, let $\Gamma_{s}=\operatorname{Stab}_{\Gamma}(s)$ be the stabilizer of $s$ in $\Gamma$, and let $Z_s=\Gamma s$ be its orbit. Let $[\tau]\in KK_{\R}^{\Gamma}(\C, \C)$ be the $\tau$-element of $\Gamma$, and let $[\tau_s]:=\operatorname{Res}^{\Gamma}_{\Gamma_s}[\tau]\in KK^{\Gamma_s}_{\R}(\C,\C)$. Equip $B=A\otimes C_{0}(Z)$ with the diagonal $\Gamma$-action. Then there is a commutative diagram
\begin{equation}\label{eq:tau-diagram}
\begin{CD}
\displaystyle
\bigoplus_{s\in S}KK_{*,\R}^{\Gamma_{s}}(\underline{E}\Gamma; A)_{\tau_s}@>{\lambda_{Z, A}^{\tau}}>>KK_{*, \R}^{\Gamma}(\underline{E}\Gamma; B)_{\tau}\\
@V{\bigoplus\limits_{s\in S}\mu_{\tau_{s}, A}^{\Gamma_{s}}}VV@VV{\mu_{\tau, B}^{\Gamma}}V\\
\displaystyle
\bigoplus_{s\in S}K_{*,\R}(A\rtimesr\Gamma_{s})_{\tau_{s}}@>{(V_{Z, A})_{*}^{\tau}}>> K_{*, \R}(B\rtimesr\Gamma)_{\tau}
\end{CD}
\end{equation}
in which both horizontal maps are isomorphisms. Here $V_{Z,A}\colon\bigoplus_{s\in S}\bigl((A\rtimesr\Gamma_{s})\otimes\K(\ell^{2}(Z_{s}))\bigr)\xrightarrow{\cong}B\rtimesr\Gamma$ is the inverse of Green's isomorphism (see \cite{Gre80}).
\end{theorem}

\begin{proof}
For each $s\in S$, put $B_{s}=A\otimes C_{0}(Z_{s})$ with the diagonal $\Gamma$-action. Since $Z=\bigsqcup_{s\in S}Z_{s}$, we have $B=\bigoplus_{s\in S}B_{s}$. We use $\underline{E}\Gamma$, with the restricted $\Gamma_{s}$-action, as a model for $\underline{E}\Gamma_{s}$ for each $s\in S$
by \cite[Lemma~2.4]{CE01}.

\step{1}{Orbit decomposition with real coefficients}
The first step is to establish the commutative diagram~\eqref{eq:real-diagram} with real coefficients. Fix $s\in S$ and let
\begin{equation*}
  A_{Z_{s}}:=\Ind_{\Gamma_{s}}^{\Gamma}\bigl(\Res_{\Gamma_{s}}^{\Gamma}A\bigr).
\end{equation*}
For each $z\in Z_{s}$, choose $\gamma_{z}\in\Gamma$ such that $\gamma_{z} z=s$, with $\gamma_{s}=e$. Let $\alpha$ denote the action of $\Gamma$ on $A$.  By \cite[Section~6, p.~131]{Oyo01b}, there is a $\Gamma$-equivariant isomorphism $B_{s}\xrightarrow{\cong} A_{Z_{s}}$. Its inverse is given by
\begin{equation}\label{eq:Phi}
\Phi_{s}\colon A_{Z_{s}}\xrightarrow{\cong}B_{s},\qquad\Phi_{s}(a\delta_{z})=\alpha_{\gamma_{z}^{-1}}(a)\otimes\delta_{z}\quad (a\in A,\ z\in Z_{s}).
\end{equation}
We first consider the top horizontal map in \eqref{eq:real-diagram}. For each $\II_1$-factor $M$ with trivial $\Gamma$-action, we apply \cite[Theorem~3.2]{Oyo01b} with coefficients in $A\otimes M$, using the separable reduction from Section~\ref{s2}. On each orbit $Z_{s}$, the coefficient isomorphism is $\Phi_{s}\otimes\mathrm{id}_{M}$. The resulting orbit decomposition isomorphisms are compatible with
the coefficient connecting maps. Passing to the direct limit over $M$, we obtain
\begin{equation}\label{eq:full-lambda}
  \lambda_{Z,A}\colon\bigoplus_{s\in S}KK_{*,\R}^{\Gamma_{s}}(\underline{E}\Gamma;A)
  \xrightarrow{\cong}KK_{*,\R}^{\Gamma}(\underline{E}\Gamma;B).
\end{equation}

We next consider the bottom horizontal map in \eqref{eq:real-diagram}. By stability and additivity of $K$-theory with real coefficients, $V_{Z,A}$ induces the isomorphism
\begin{equation*}
(V_{Z,A})_{*}\colon\bigoplus_{s\in S}K_{*,\R}(A\rtimesr\Gamma_{s})\xrightarrow{\cong}K_{*,\R}(B\rtimesr\Gamma).
\end{equation*}
Taking the direct limit over the $\II_{1}$-factors $M$ in these diagrams with coefficients in $A\otimes M$, we obtain the following commutative diagram with real coefficients:
\begin{equation}\label{eq:real-diagram}
\begin{CD}
\displaystyle
\bigoplus_{s\in S}KK_{*,\R}^{\Gamma_{s}}(\underline{E}\Gamma;A)@>{\lambda_{Z,A}}>>KK_{*,\R}^{\Gamma}(\underline{E}\Gamma;B)\\
@V{\bigoplus\limits_{s\in S}\mu_{\R,A}^{\Gamma_{s}}}VV@VV{\mu_{\R,B}^{\Gamma}}V\\
  \displaystyle
\bigoplus_{s\in S}K_{*,\R}(A\rtimesr\Gamma_{s})@>{(V_{Z,A})_{*}}>>K_{*,\R}(B\rtimesr\Gamma).
\end{CD}
\end{equation}

\step{2}{Restriction of $\lambda_{Z,A}$ to the $\tau$-parts}
The second step is to show that the top horizontal isomorphism $\lambda_{Z,A}$ in \eqref{eq:real-diagram} restricts to the isomorphism $\lambda_{Z,A}^{\tau}$ in \eqref{eq:tau-diagram}. Fix $s\in S$, let $Y\subseteq\underline{E}\Gamma$ be a $\Gamma_{s}$-invariant, $\Gamma_{s}$-compact subspace, and let $x\in KK_{*,\R}^{\Gamma_{s}}(C_{0}(Y),A)$. Since $[\tau_{s}]=\Res_{\Gamma_{s}}^{\Gamma}[\tau]$, we have
\begin{equation}\label{eq:ind-tau}
\begin{aligned}
 \Ind_{\Gamma_{s}}^{\Gamma}(x\boxtimes[\tau_{s}])&=\Ind_{\Gamma_{s}}^{\Gamma}\bigl(x\boxtimes\Res_{\Gamma_{s}}^{\Gamma}[\tau]\bigr)\\
&=\Ind_{\Gamma_{s}}^{\Gamma}(x)\boxtimes[\tau].
\end{aligned}
\end{equation}
Here the second equality follows by applying the $KK$-naturality \cite[p.~229]{MN06} of the isomorphism in \cite[p.~230, (16)]{MN06} and then passing to the direct limit over the $\II_{1}$-factors.

In the construction of $\lambda_{Z,A}$ \cite[pp.~125--126, 131--132]{Oyo01b}, the pushforward along
$\Gamma\times_{\Gamma_{s}}Y\to\Gamma Y$, $[g,y]\mapsto gy$, and the maps induced by
$A_{Z_{s}}\xrightarrow{\Phi_{s}}B_{s}\hookrightarrow B$ commute with exterior Kasparov products. Thus, by \eqref{eq:ind-tau}, passing to the direct limit over $Y$ and summing over $s\in S$ gives
\begin{equation}\label{eq:lambda-tau}
\lambda_{Z,A}\bigl((x_{s}\boxtimes[\tau_{s}])_{s\in S}\bigr)=\lambda_{Z,A}\bigl((x_{s})_{s\in S}\bigr)\boxtimes[\tau]
\end{equation}
for every $(x_{s})_{s\in S}$ in the domain of $\lambda_{Z,A}$. Since $\lambda_{Z,A}$ is an isomorphism by \eqref{eq:full-lambda}, it restricts to an isomorphism from the direct sum of the $\tau_{s}$-parts onto the $\tau$-part.

\step{3}{Restriction of $(V_{Z,A})_{*}$ to the $\tau$-parts}
The final step is to show that the bottom horizontal isomorphism $(V_{Z,A})_{*}$  in \eqref{eq:real-diagram} restricts to the isomorphism $(V_{Z,A})_{*}^{\tau}$ in \eqref{eq:tau-diagram}. For each $s\in S$, let $e_{s,s}\in\K(\ell^{2}(Z_{s}))$ be the rank-one projection onto $\C\delta_{s}$. Define $j_{s}$ as the composition
\begin{equation*}
\begin{aligned}
A\rtimesr\Gamma_{s}&\xrightarrow{\ t\mapsto t\otimes e_{s,s}\ }(A\rtimesr\Gamma_{s})\otimes\K(\ell^{2}(Z_{s}))\\
&\hookrightarrow\bigoplus_{s'\in S}\bigl((A\rtimesr\Gamma_{s'})\otimes\K(\ell^{2}(Z_{s'}))\bigr)
\xrightarrow{\ V_{Z,A}\ } B\rtimesr\Gamma,
\end{aligned}
\end{equation*}
where the middle arrow is the inclusion of the $s$-summand. By stability and additivity of $K$-theory with real coefficients,
\begin{equation*}
(V_{Z,A})_{*}\bigl((x_{s})_{s\in S}\bigr)=\sum_{s\in S}(j_{s})_{*}(x_{s}).
\end{equation*}
For $h\in\Gamma_{s}$ and $g\in\Gamma$, let $v_{h}$ and $u_{g}$ denote the canonical unitaries in the multiplier algebras of $A\rtimesr\Gamma_{s}$ and $B\rtimesr\Gamma$, respectively. Applying the formulas in  \cite[Lemma~5.1(1)--(2)]{Oyo01b} to $(av_{h})\otimes e_{s,s}$ and using $\gamma_{s}=e$, we obtain
\begin{equation}\label{eq:corner-generators}
j_{s}(av_{h})=V_{Z,A}\bigl((av_{h})\otimes e_{s,s}\bigr)=(a\otimes\delta_{s})u_{h}\qquad (a\in A,\ h\in\Gamma_{s}).
\end{equation}

It remains to verify that each $(j_{s})_{*}$ is compatible with the $\tau_{s}$-projection and the $\tau$-projection. Choose a unital trace-preserving embedding $\varphi\colon C_{r}^{*}(\Gamma)\hookrightarrow N$ into a $\II_{1}$-factor $N$. For each $g\in\Gamma$, put $U_{g}=\varphi(w_{g})$, where $w_{g}$ is the canonical unitary in $C_{r}^{*}(\Gamma)$ associated to $g$. By the proof of \cite[Proposition~3.3]{AAS20}, we have
\begin{equation*}
\begin{aligned}
J_{r}^{\Gamma}(1_{B}\boxtimes[\tau])&=[\rho]_{\R},&\qquad \rho(bu_{g})&=bu_{g}\otimes U_{g},\\
J_{r}^{\Gamma_{s}}(1_{A}\boxtimes[\tau_{s}])&=[\rho_{s}]_{\R},&\qquad \rho_{s}(av_{h})&=av_{h}\otimes U_{h}.
\end{aligned}
\end{equation*}
By \eqref{eq:corner-generators}, we have
\begin{equation*}
\rho\bigl(j_{s}(av_{h})\bigr)=j_{s}(av_{h})\otimes U_{h}=(j_{s}\otimes\mathrm{id}_{N})\bigl(\rho_{s}(av_{h})\bigr).
\end{equation*}
By density, $\rho\circ j_{s}=(j_{s}\otimes\mathrm{id}_{N})\circ\rho_{s}$. Taking classes in $KK_{\R}$, we obtain
\begin{equation}\label{eq:identity}
  [j_{s}]\otimes_{B\rtimesr\Gamma}[\rho]_{\R}
  =[\rho_{s}]_{\R}\otimes_{A\rtimesr\Gamma_{s}}[j_{s}].
\end{equation}
For $x_{s}\in K_{*,\R}(A\rtimesr\Gamma_{s})$, we have $(j_{s})_{*}(x_{s})=x_{s}\otimes[j_{s}]$. Using \eqref{eq:identity} and associativity of the Kasparov product, we obtain
\begin{equation}\label{eq:corner-tau}
\begin{aligned}
  (j_{s})_{*}\bigl(x_{s}\otimes[\rho_{s}]_{\R}\bigr)
  &=x_{s}\otimes\bigl([\rho_{s}]_{\R}\otimes[j_{s}]\bigr)\\
  &=x_{s}\otimes\bigl([j_{s}]\otimes[\rho]_{\R}\bigr)\\
  &=(j_{s})_{*}(x_{s})\otimes[\rho]_{\R}.
\end{aligned}
\end{equation}
Summing \eqref{eq:corner-tau} over the finite support of $(x_s)_{s\in S}$ and using $(V_{Z,A})_{*}((x_{s})_{s\in S})=\sum_{s\in S}(j_{s})_{*}(x_{s})$, we obtain
\begin{equation*}
(V_{Z,A})_{*}\Bigl(\bigl(x_{s}\otimes_{A\rtimesr\Gamma_{s}}[\rho_{s}]_{\R}\bigr)_{s\in S}\Bigr)
 =(V_{Z,A})_{*}\bigl((x_{s})_{s\in S}\bigr)\otimes_{B\rtimesr\Gamma}[\rho]_{\R}.
\end{equation*}
Hence $(V_{Z,A})_{*}$ restricts to the isomorphism $(V_{Z,A})_{*}^{\tau}$ in \eqref{eq:tau-diagram}. Finally, restricting the commutative diagram~\eqref{eq:real-diagram} to the $\tau$-parts gives \eqref{eq:tau-diagram}.
\end{proof}

\subsection{The partial $\tau$-assembly map for direct products}\label{ss:partial}
In this subsection, we define the partial $\tau$-assembly map for the direct product $\Gamma_{1}\times\Gamma_{2}$ using reduced Kasparov descent for $\Gamma_{1}$ while retaining $\Gamma_{2}$-equivariance. We show that the $\tau$-Baum--Connes assembly map for $\Gamma_{1}\times\Gamma_{2}$ factors through this map. We also prove that the partial $\tau$-assembly map for a given coefficient algebra is an isomorphism whenever $\Gamma_{1}$ satisfies the $\tau$-Baum--Connes conjecture for the same coefficient algebra. Both results will be used in the proof of Theorem~\ref{th 3.1}.

To define the partial $\tau$-assembly map, we first introduce the partial Kasparov descent map with real coefficients by using a construction similar to that of the reduced descent map with real coefficients in \cite[Section~2.5]{AAS20}.
\begin{definition} \label{def:partial-descent-real}
Let $\Gamma_{1}$ and $\Gamma_{2}$ be countable discrete groups, and let $A$ and $B$ be $\Gamma_{1}\times\Gamma_{2}$-$C^{*}$-algebras. We denote by
\begin{equation*}
J_{\Gamma_{1}\times\Gamma_{2}}^{\Gamma_{1}}\colon KK_{*,\R}^{\Gamma_{1}\times\Gamma_{2}}(A,B)
\longrightarrow KK_{*,\R}^{\Gamma_{2}}(A\rtimesr\Gamma_{1},B\rtimesr\Gamma_{1})
\end{equation*}
the partial Kasparov descent map with real coefficients. We obtain this map by applying the reduced descent homomorphisms for $\Gamma_1$ with coefficients in $B\otimes M$ as in \cite[Theorem~3.11]{Kas88}, using the canonical $\Gamma_2$-equivariant identification $(B\otimes M)\rtimesr\Gamma_1\cong(B\rtimesr\Gamma_1)\otimes M$, and then taking the direct limit over $\II_1$-factors $M$ with trivial $\Gamma_1\times\Gamma_2$-action.
\end{definition}

We next use Definition~\ref{def:partial-descent-real} to obtain two descent classes from the canonical traces of $\Gamma_{1}$ and $\Gamma_{1}\times\Gamma_{2}$.
\begin{definition}\label{def:descent-classes}
Let $\Gamma_{1}$, $\Gamma_{2}$, and $B$ be as in Definition~\ref{def:partial-descent-real}. For $i=1,2$, let $[\tau_{i}]$ denote the $\tau$-element of $\Gamma_{i}$, and let $[\tau]$ denote the $\tau$-element of $\Gamma_{1}\times\Gamma_{2}$. We set
\begin{equation*}
\begin{aligned}
{}[\widetilde{\tau_{1}}]&:=J_{\Gamma_{1}\times\Gamma_{2}}^{\Gamma_{1}}(1_{B}\boxtimes[\tau_{1}])\in KK_{\R}^{\Gamma_{2}}(B\rtimesr\Gamma_{1},B\rtimesr\Gamma_{1}),\\
{}[\tau^{*}]&:=J_{\Gamma_{1}\times\Gamma_{2}}^{\Gamma_{1}}(1_{B}\boxtimes[\tau])\in KK_{\R}^{\Gamma_{2}}(B\rtimesr\Gamma_{1},B\rtimesr\Gamma_{1}).
\end{aligned}
\end{equation*}
In exterior products with $1_B$, we regard $[\tau_i]$ as a $\Gamma_1\times\Gamma_2$-equivariant class via the projection $(g_1,g_2)\mapsto g_i$.
\end{definition}

The following lemma shows that the identity classes of $B$ and $B\rtimesr\Gamma_{1}$ commute with the corresponding trace classes under the exterior Kasparov product.
\begin{lemma}\label{lem:exterior}
Let $\Gamma_{1}$, $\Gamma_{2}$, $B$, $[\tau_{1}]$, $[\tau_{2}]$, and $[\tau]$ be as in
Definition~\ref{def:descent-classes}, and put $\Gamma=\Gamma_1\times\Gamma_2$. Let $1_{B}$ denote the unit of $KK^{\Gamma}(B, B)$, and let  $1_{B\rtimesr\Gamma_{1}}$ denote the unit of $KK^{\Gamma_{2}}(B\rtimesr\Gamma_{1}, B\rtimesr\Gamma_{1})$. Then
\begin{align*}
1_{B}\boxtimes[\tau]&=[\tau]\boxtimes 1_{B},\\
1_{B}\boxtimes[\tau_{i}]&=[\tau_{i}]\boxtimes 1_{B}, \qquad i=1,2,\\
1_{B\rtimesr\Gamma_{1}}\boxtimes[\tau_{2}]&=[\tau_{2}]\boxtimes 1_{B\rtimesr\Gamma_{1}}.
\end{align*}
\end{lemma}

\begin{proof}
For separable $B$, we first prove the identity $1_{B}\boxtimes[\tau]=[\tau]\boxtimes 1_{B}$. Since $KK_{\R}^{\Gamma}(\C, \C)=\varinjlim_{N} KK^{\Gamma}(\C, N)$, there exist a $\II_{1}$-factor $M$ with trivial $\Gamma$-action and a class $y\in KK^{\Gamma}(\C,M)$ whose image in the direct limit is $[\tau]$. By \cite[Theorem~2.14(8)]{Kas88}, the exterior Kasparov products coincide:
\begin{equation*}
1_{B}\boxtimes y=y\boxtimes 1_{B}\quad\text{in } KK^{\Gamma}(B, B\otimes M).
\end{equation*}
Let $\im(z)$ denote the image of a class $z$ in the corresponding direct limit. Therefore,
\begin{equation*}
\im(1_{B}\boxtimes y)=\im(y\boxtimes 1_{B}),
\end{equation*}
and thus $1_{B}\boxtimes [\tau]=[\tau]\boxtimes 1_{B}$.

Similarly, we have $1_{B}\boxtimes [\tau_{1}]=[\tau_{1}]\boxtimes 1_{B}$, $1_{B}\boxtimes [\tau_{2}]=[\tau_{2}]\boxtimes 1_{B}$, and $1_{B\rtimesr\Gamma_{1}}\boxtimes [\tau_{2}]=[\tau_{2}]\boxtimes 1_{B\rtimesr\Gamma_{1}}$.
For general $B$, the identities follow from the separable case by naturality of the exterior product and passage to the inverse limit over the separable $\Gamma$-$C^*$-subalgebras of $B$.
\end{proof}

To obtain the product decomposition of $[\tau^{*}]$ in Lemma~\ref{lem:decomposition}, we first compute the partial descent of $1_{B}\boxtimes[\tau_{2}]$.
\begin{proposition}\label{prop:tau2}
Let $\Gamma_{1}$, $\Gamma_{2}$, and $B$ be as in Definition~\ref{def:descent-classes}. Then
\begin{equation}\label{eq:tau2}
J_{\Gamma_{1}\times\Gamma_{2}}^{\Gamma_{1}}(1_{B}\boxtimes[\tau_{2}])=1_{B\rtimesr\Gamma_{1}}\boxtimes[\tau_{2}]\quad\text{in }KK_{\R}^{\Gamma_{2}}(B\rtimesr\Gamma_{1},B\rtimesr\Gamma_{1}).
\end{equation}
\end{proposition}

\begin{proof}
We equip $B\rtimesr\Gamma_1$ with the residual $\Gamma_2$-action. It suffices to consider separable $B$. Indeed, for an arbitrary coefficient algebra $B'$, each separable $\Gamma_2$-$C^{*}$-subalgebra
of $B'\rtimesr\Gamma_1$ is contained in $B\rtimesr\Gamma_1$ for some separable $\Gamma_1\times\Gamma_2$-$C^{*}$-subalgebra $B$ of $B'$. For each such $B$, set $D=B\rtimesr\Gamma_1$ and $D'=B'\rtimesr\Gamma_1$, and let $i_r\colon D\hookrightarrow D'$ be the inclusion. Let $\ell_B$ and $r_B$ denote the left-hand side and the right-hand side of \eqref{eq:tau2} for $B$, respectively, and define $\ell_{B'}$ and $r_{B'}$ analogously. If $\ell_B=r_B$, naturality of partial descent and the exterior
product gives the following diagram:
\begin{equation*}
\begin{tikzcd}[column sep=large, row sep=small]
KK_{\R}^{\Gamma_2}(D,D)
\arrow[r,"(i_r)_*"]
& KK_{\R}^{\Gamma_2}(D,D')
& KK_{\R}^{\Gamma_2}(D',D')
\arrow[l,"i_r^*"']
\\
\ell_B
\arrow[r,mapsto]
\arrow[d,equal]
& (i_r)_*(\ell_B)=i_r^*(\ell_{B'})
\arrow[d,equal]
& \ell_{B'}
\arrow[l,mapsto]
\\
r_B
\arrow[r,mapsto]
& (i_r)_*(r_B)=i_r^*(r_{B'})
& r_{B'}.
\arrow[l,mapsto]
\end{tikzcd}
\end{equation*}
Thus $i_r^*(\ell_{B'})=i_r^*(r_{B'})$. Taking the inverse limit in the first variable gives $\ell_{B'}=r_{B'}$.

\step{1}{The two Kasparov cycles}
The first step is to represent both sides of \eqref{eq:tau2} by explicit Kasparov cycles before passing to real coefficients. Choose a $\II_{1}$-factor $M$ with trivial $\Gamma_{1}\times\Gamma_{2}$-action and a class $y\in KK^{\Gamma_{2}}(\C,M)$ whose image in the direct limit is $[\tau_{2}]$. The class $y$ is represented by a $\Gamma_{2}$-equivariant Kasparov cycle $(\E_{2},\pi_{2},F_{2})$, where $\pi_{2}$ denotes the left action of $\C$ on $\E_{2}$ given by $\pi_{2}(\lambda)\xi=\lambda\xi$ for $\lambda\in\C$ and $\xi\in\E_{2}$. Let $\Gamma_{1}$ act trivially on $\E_{2}$. The identity class $1_{B}\in KK^{\Gamma_{1}\times\Gamma_{2}}(B, B)$ is represented by the cycle $(B, L_{B}, 0)$, where $L_{B}$ denotes the left multiplication representation given by $L_{B}(b_{0})b=b_{0}b$ for $b, b_{0}\in B$.

By the definition of the exterior Kasparov product \cite[Definition~2.12]{Kas88}, the class $1_{B}\boxtimes y$ is represented by the cycle
\begin{equation}\label{eq:initial-cycle}
\bigl(B\widehat\otimes\E_{2},\, L_{B}\widehat\otimes 1_{\E_{2}},\,1\widehat\otimes F_{2}\bigr),
\end{equation}
where the left action of $B$ is given by
\begin{equation*}
(L_{B}(b_{0})\widehat\otimes 1_{\E_{2}})(b\otimes\xi)=b_{0}b\otimes\xi, \qquad b_{0},b\in B,\ \xi\in\E_{2}.
\end{equation*}
Let $\alpha^{i}$ denote the action of $\Gamma_{i}$ on $B$ for $i=1,2$, and let $V$ denote the action of $\Gamma_{2}$ on $\E_{2}$. The $\Gamma_{1}\times\Gamma_{2}$-action on $B\widehat\otimes\E_{2}$ is given by
\begin{equation}\label{eq:product-action}
 (g,s)\cdot(b\otimes\xi)=\alpha^{1}_{g}\bigl(\alpha^{2}_{s}(b)\bigr)\otimes V_{s}\xi, \qquad g\in\Gamma_{1},\ s\in\Gamma_{2}.
\end{equation}
In particular, $\Gamma_{1}$ acts only on the $B$-factor.

By the construction in the proof of \cite[Theorem~3.11]{Kas88}, the class $J_{\Gamma_{1}\times\Gamma_{2}}^{\Gamma_{1}}(1_{B}\boxtimes y)$ is represented by the following $\Gamma_{2}$-equivariant cycle:
\begin{equation}\label{eq:descent-cycle}
\bigl((B\widehat\otimes\E_{2})\rtimesr\Gamma_{1}, (L_{B}\widehat\otimes 1_{\E_{2}})\rtimesr\Gamma_{1},\,(1\widehat\otimes F_{2})\rtimesr\Gamma_{1}\bigr).
\end{equation}
Its coefficient algebra is $(B\otimes M)\rtimesr\Gamma_{1}$.  Since $\Gamma_{1}$ acts trivially on $M$, there is a canonical isomorphism
\begin{equation}\label{eq:coefficients}
(B\otimes M)\rtimesr\Gamma_{1}\cong(B\rtimesr\Gamma_{1})\otimes M,
\qquad (b\otimes m)\delta_{g}\longmapsto (bu_{g})\otimes m,
\end{equation}
where $u_{g}$ is the canonical unitary associated to $g$ in the multiplier algebra of $B\rtimesr\Gamma_{1}$.

Applying the same exterior product formula as in \eqref{eq:initial-cycle} with $B\rtimesr\Gamma_{1}$ in place of $B$, we see that $1_{B\rtimesr\Gamma_{1}}\boxtimes y$ is represented by the
$\Gamma_{2}$-equivariant cycle
\begin{equation}\label{eq:exterior-product-cycle}
\bigl((B\rtimesr\Gamma_{1})\widehat\otimes\E_{2},\, L_{B\rtimesr\Gamma_{1}}\widehat\otimes 1_{\E_{2}},\,\mathrm{id}_{B\rtimesr\Gamma_{1}}\widehat\otimes F_{2}\bigr).
\end{equation}

\step{2}{A unitary between the Hilbert modules}
The second step is to construct a $\Gamma_{2}$-equivariant unitary $U$ between the Hilbert modules in \eqref{eq:descent-cycle} and \eqref{eq:exterior-product-cycle}. We first define $U$ on finitely supported functions with coefficients in $B\odot\E_2$ by linear extension of
\begin{equation*}
\begin{aligned}
U\colon C_{c}(\Gamma_{1},B\odot\E_{2})&\longrightarrow (B\rtimesr\Gamma_{1})\widehat\otimes\E_{2},\\(b\otimes\xi)\delta_{g}&\longmapsto (bu_{g})\otimes\xi,
\end{aligned}
\end{equation*}
where $b\in B$, $\xi\in\E_{2}$, $g\in\Gamma_{1}$. For $f=(b\otimes\xi)\delta_{g}$ and $f'=(c\otimes\eta)\delta_{h}$, the isomorphism in \eqref{eq:coefficients} sends $\langle f,f'\rangle$ to
\begin{equation*}
(bu_{g})^{*}(cu_{h})\otimes\langle\xi,\eta\rangle_{M}=\langle Uf,Uf'\rangle.
\end{equation*}
Thus $U$ preserves inner products on a dense subspace. Its range is dense because it contains every elementary tensor $(bu_g)\otimes\xi$. Moreover, $U$ is $\Gamma_2$-equivariant since the residual $\Gamma_2$-action fixes each $u_g$ and acts on $b$ and $\xi$ by $\alpha^2$ and $V$, respectively. Therefore, $U$ extends to a $\Gamma_2$-equivariant unitary
\begin{equation*}
U\colon (B\widehat\otimes\E_{2})\rtimesr\Gamma_{1}\xrightarrow{\cong}(B\rtimesr\Gamma_{1})\widehat\otimes\E_{2}.
\end{equation*}

\step{3}{Unitary equivalence of the cycles}
The final step is to show that $U$ identifies the left action and the operator in \eqref{eq:descent-cycle} with those in \eqref{eq:exterior-product-cycle}. For $b_{0},b\in B$, $k,g\in\Gamma_{1}$, and $\xi\in\E_{2}$, we have
\begin{align*}
U\Bigl(\bigl((L_{B}\widehat\otimes 1_{\E_{2}})\rtimesr\Gamma_{1}\bigr)(b_{0}u_{k})\bigl((b\otimes\xi)\delta_{g}\bigr)\Bigr)&=U\bigl((b_{0}\alpha^{1}_{k}(b)\otimes\xi)\delta_{kg}\bigr)\\
&=(b_{0}u_{k})(bu_{g})\otimes\xi.
\end{align*}
Hence, by density,
\begin{equation}\label{eq:left-action}
U\bigl((L_{B}\widehat\otimes 1_{\E_{2}})\rtimesr\Gamma_{1}\bigr)(a)U^{*}=L_{B\rtimesr\Gamma_{1}}(a)\widehat\otimes 1_{\E_{2}}, \qquad a\in B\rtimesr\Gamma_{1},
\end{equation}
where $L_{B\rtimesr\Gamma_{1}}(a)$ denotes left multiplication by $a$.

The operator $1\widehat\otimes F_{2}$ is $\Gamma_{1}$-invariant, since $\Gamma_{1}$ acts trivially on $\E_{2}$. The operator $(1\widehat\otimes F_{2})\rtimesr\Gamma_{1}$ acts pointwise, so for $f=(b\otimes\xi)\delta_{g}$, we have
\begin{align*}
 U\Bigl(\bigl((1\widehat\otimes F_{2})\rtimesr\Gamma_{1}\bigr)f\Bigr)
 &=U\bigl((b\otimes F_{2}\xi)\delta_{g}\bigr)\\
 &=(bu_{g})\otimes F_{2}\xi\\
 &=\bigl(\mathrm{id}_{B\rtimesr\Gamma_{1}}\widehat\otimes F_{2}\bigr)Uf.
\end{align*}
Hence, by density,
\begin{equation}\label{eq:descended-operator}
U\bigl((1\widehat\otimes F_{2})\rtimesr\Gamma_{1}\bigr)U^{*}=\mathrm{id}_{B\rtimesr\Gamma_{1}}\widehat\otimes F_{2}.
\end{equation}

By \eqref{eq:left-action} and \eqref{eq:descended-operator}, $U$ implements a unitary equivalence between the cycles \eqref{eq:descent-cycle} and \eqref{eq:exterior-product-cycle}. Hence, at the factor $M$,
\begin{equation*}
J^{\Gamma_{1}}_{\Gamma_{1}\times\Gamma_{2}}(1_{B}\boxtimes y)=1_{B\rtimesr\Gamma_{1}}\boxtimes y.
\end{equation*}
Passing to real coefficients gives \eqref{eq:tau2}.
\end{proof}

We now give a product decomposition of $[\tau^{*}]$.
\begin{lemma}\label{lem:decomposition}
Let $\Gamma_{1}$, $\Gamma_{2}$, and $B$ be as in Definition~\ref{def:descent-classes}. Then $[\widetilde{\tau_{1}}]$ and $[\tau^{*}]$ are idempotents in $KK_{\R}^{\Gamma_{2}}(B\rtimesr\Gamma_{1},B\rtimesr\Gamma_{1})$. Moreover,
\begin{equation}\label{eq:decomposition}
\begin{aligned}
[\tau^{*}]&=[\tau_{2}]\boxtimes[\widetilde{\tau_{1}}]\\
&=\bigl(1_{B\rtimesr\Gamma_{1}}\boxtimes[\tau_{2}]\bigr)\otimes_{B\rtimesr\Gamma_{1}}[\widetilde{\tau_{1}}]\\
&=[\widetilde{\tau_{1}}]\otimes_{B\rtimesr\Gamma_{1}}\bigl(1_{B\rtimesr\Gamma_{1}}\boxtimes[\tau_{2}]\bigr).
\end{aligned}
\end{equation}
\end{lemma}

\begin{proof}
For $i=1,2$, we regard $[\tau_{i}]$ as a $\Gamma_{1}\times\Gamma_{2}$-equivariant class via the projection onto $\Gamma_{i}$. The canonical trace on $\Gamma_1\times\Gamma_2$ is the product of
$\tau_1$ and $\tau_2$. Under the canonical flip identifications, we have
$\tau=\tau_1\otimes\tau_2=\tau_2\otimes\tau_1$ and hence
\begin{equation*}
[\tau]=[\tau_{1}]\boxtimes[\tau_{2}]=[\tau_{2}]\boxtimes[\tau_{1}].
\end{equation*}
Applying the real-coefficient version of \cite[Theorem~2.14(7)]{Kas88} to $[\tau_{2}]$ and $[\tau_{1}]$ and using Lemma~\ref{lem:exterior} to place $1_{B}$ on the left, we obtain
\begin{equation}\label{eq:product}
1_{B}\boxtimes[\tau]=(1_{B}\boxtimes[\tau_{2}])\otimes_{B}(1_{B}\boxtimes[\tau_{1}]).
\end{equation}
Combining \eqref{eq:product} with Definition~\ref{def:descent-classes} and using the fact that the partial descent map preserves Kasparov products, we obtain
\begin{equation}\label{eq:taustar}
\begin{aligned}
[\tau^{*}]&=J_{\Gamma_{1}\times\Gamma_{2}}^{\Gamma_{1}}(1_{B}\boxtimes[\tau_{2}])\otimes_{B\rtimesr\Gamma_{1}}J_{\Gamma_{1}\times\Gamma_{2}}^{\Gamma_{1}}(1_{B}\boxtimes[\tau_{1}])\\
&=(1_{B\rtimesr\Gamma_{1}}\boxtimes[\tau_{2}]) \otimes_{B\rtimesr\Gamma_{1}}[\widetilde{\tau_{1}}]\\
&=[\tau_{2}]\boxtimes[\widetilde{\tau_{1}}].
\end{aligned}
\end{equation}
Here the second equality follows from Proposition~\ref{prop:tau2} and Definition~\ref{def:descent-classes}. The final equality follows from Lemma~\ref{lem:exterior} and the product formula in \cite[Theorem~2.14(6)]{Kas88}. The same computation, with $[\tau_{1}]$ and $[\tau_{2}]$ interchanged
in the first line of \eqref{eq:taustar}, gives the last equality in \eqref{eq:decomposition}.

Finally, $[\tau_{1}]$ and $[\tau]$ are idempotents. As in \eqref{eq:product}, exterior multiplication by $1_{B}$ preserves Kasparov products, so $1_{B}\boxtimes[\tau_{1}]$ and $1_{B}\boxtimes[\tau]$ are idempotents. From a combination of this observation, Definition~\ref{def:descent-classes}, and the fact that the partial descent map preserves Kasparov products, we conclude that $[\widetilde{\tau_{1}}]$ and $[\tau^{*}]$ are idempotents.
\end{proof}

We next use the idempotent $[\tau^{*}]$ to define the $\tau^{*}$-part of the $\Gamma_{2}$-equivariant $K$-homology of $\underline{E}\Gamma_{2}$ with coefficients in $B\rtimesr\Gamma_{1}$.
\begin{definition}\label{def:taustar}
Let $Y\subseteq\underline{E}\Gamma_{2}$ be a proper cocompact $\Gamma_{2}$-invariant subspace. We define the $\tau^{*}$-part of $KK_{*, \R}^{\Gamma_{2}}(C_{0}(Y), B\rtimesr\Gamma_{1})$ to be the image of right multiplication by the idempotent $[\tau^{*}]$:
\begin{equation*}
KK_{*, \R}^{\Gamma_{2}}(C_{0}(Y), B\rtimesr\Gamma_{1})_{\tau^*}:=\{x\otimes_{B\rtimesr\Gamma_{1}} [\tau^{*}]\mid x\in KK_{*, \R}^{\Gamma_{2}}(C_{0}(Y), B\rtimesr\Gamma_{1})\}.
\end{equation*}
Taking the inductive limit over all such $Y$, we define
\begin{equation*}
KK_{*, \R}^{\Gamma_{2}}(\underline{E}\Gamma_{2}; B\rtimesr\Gamma_{1})_{\tau^{*}}:=\{x\otimes_{B\rtimesr\Gamma_{1}} [\tau^{*}]\mid x\in KK_{*, \R}^{\Gamma_{2}}(\underline{E}\Gamma_{2}; B\rtimesr\Gamma_{1})\}.
\end{equation*}
\end{definition}

Similarly, we use the idempotent $[\widetilde{\tau_{1}}]$ to define the $\tau_{1}$-part of the $\Gamma_{2}$-equivariant $K$-homology of $E\Gamma_{2}$ with coefficients in $B\rtimesr\Gamma_{1}$.
\begin{definition}\label{def:tauone}
Let $D$ be a $\Gamma_2$-$C^{*}$-algebra. We define the $\tau_{1}$-part of $KK_{*,\R}^{\Gamma_{2}}(D,\allowbreak B\rtimesr\Gamma_{1})$ to be the image of right multiplication by $[\widetilde{\tau_{1}}]$,
\begin{equation*}
KK_{*,\R}^{\Gamma_{2}}(D,B\rtimesr\Gamma_{1})_{\tau_{1}}:=\bigl\{x\otimes_{B\rtimesr\Gamma_{1}}[\widetilde{\tau_{1}}]\mid x\in KK_{*,\R}^{\Gamma_{2}}(D,B\rtimesr\Gamma_{1})\bigr\}.
\end{equation*}
Taking $D=C_{0}(Y)$ for each free, proper and cocompact $\Gamma_{2}$-space $Y\subseteq E\Gamma_{2}$ and passing to the inductive limit over all such $Y$, we define
\begin{equation*}
KK_{*,\R}^{\Gamma_{2}}(E\Gamma_{2}; B\rtimesr\Gamma_{1})_{\tau_{1}}:=\{x\otimes_{B\rtimesr\Gamma_{1}} [\widetilde{\tau_{1}}]\mid x\in KK_{*, \R}^{\Gamma_2}(E\Gamma_{2}; B\rtimesr\Gamma_{1})\}.
\end{equation*}
\end{definition}

To define the partial $\tau$-assembly map, we first introduce the partial assembly map with real coefficients.
\begin{definition}\label{def:partial}
Let $\Gamma_{1}$ and $\Gamma_{2}$ be countable discrete groups, and let $B$ be a $\Gamma_{1}\times\Gamma_{2}$-$C^{*}$-algebra. Let
\begin{equation*}
  \mu_{\R,B}^{\Gamma_{1},\Gamma_{2}}\colon
  KK_{*,\R}^{\Gamma_{1}\times\Gamma_{2}}
    (\underline{E}\Gamma_{1}\times\underline{E}\Gamma_{2};B)
  \longrightarrow
  KK_{*,\R}^{\Gamma_{2}}
    (\underline{E}\Gamma_{2};B\rtimesr\Gamma_{1})
\end{equation*}
denote the partial assembly map with real coefficients, obtained by taking the direct limit of the partial assembly maps of \cite[Proposition~3.3]{Oyo01a} for $\Gamma_{1}$ with coefficients in $B\otimes M$, where $M$ ranges over the $\II_{1}$-factors with trivial $\Gamma_{1}\times\Gamma_{2}$-action.
\end{definition}

We now use Definitions~\ref{def:taustar} and~\ref{def:partial} to define the partial $\tau$-assembly map.
\begin{definition}[Partial $\tau$-assembly map]
Let $\Gamma_{1}$, $\Gamma_{2}$, $B$, $[\tau]$, and $[\tau^{*}]$ be as in Definition~\ref{def:descent-classes}. Let $\mu_{\R,B}^{\Gamma_{1},\Gamma_{2}}$ denote the partial assembly map with real coefficients. We define the partial $\tau$-assembly map to be its restriction to the $\tau$-part, with values in the $\tau^{*}$-part:
\begin{equation*}
\mu_{\tau, B}^{\Gamma_{1}, \Gamma_{2}}: KK^{\Gamma_{1}\times\Gamma_{2}}_{*,\R}(\underline{E}\Gamma_{1}\times\underline{E}\Gamma_{2}; B)_{\tau}\longrightarrow KK_{*, \R}^{\Gamma_{2}}(\underline{E}\Gamma_{2}; B\rtimesr\Gamma_{1})_{\tau^{*}}.
\end{equation*}
Equivalently, it is the unique homomorphism making the following diagram commute:
\begin{equation}\label{eq:partial}
\begin{CD}
KK_{*,\R}^{\Gamma_{1}\times\Gamma_{2}}(\underline{E}\Gamma_{1}\times\underline{E}\Gamma_{2}; B)@>{\boxtimes[\tau]}>> KK_{*, \R}^{\Gamma_{1}\times\Gamma_{2}}(\underline{E}\Gamma_{1}\times\underline{E}\Gamma_{2}; B)_{\tau}\\
@V\mu_{\R, B}^{\Gamma_{1}, \Gamma_{2}}VV@VV\mu_{\tau, B}^{\Gamma_{1}, \Gamma_{2}}V\\
KK_{*,\R}^{\Gamma_{2}}(\underline{E}\Gamma_{2}; B\rtimesr\Gamma_{1})@>>{\otimes_{B\rtimesr \Gamma_{1}} [\tau^{*}]}>KK_{*, \R}^{\Gamma_{2}}(\underline{E}\Gamma_{2}; B\rtimesr\Gamma_{1})_{\tau^{*}}.
\end{CD}
\end{equation}
\end{definition}

The partial $\tau$-assembly map is well-defined. Indeed, by the definition of $[\tau^*]$ and the compatibility of partial descent with Kasparov products, we have
\begin{equation*}
\mu_{\R,B}^{\Gamma_1,\Gamma_2}(x\boxtimes[\tau])=\mu_{\R,B}^{\Gamma_1,\Gamma_2}(x)\otimes_{B\rtimesr\Gamma_1}[\tau^*].
\end{equation*}
Thus the right-hand side lies in the $\tau^*$-part and depends only on $x\boxtimes[\tau]$.

Since the partial $\tau$-assembly map takes values in the $\tau^{*}$-part, we next define the $\tau^{*}$-part of the Baum--Connes assembly map for $\Gamma_2$.
\begin{definition}\label{def:restriction}
Let $\Gamma_{1}$, $\Gamma_{2}$, $B$, and $[\tau^{*}]$ be as in Definition~\ref{def:descent-classes}. For $y\in KK_{*,\R}^{\Gamma_{2}}(\underline{E}\Gamma_{2};B\rtimesr\Gamma_{1})$, we define
\begin{equation}\label{eq:restriction}
\mu_{\tau^{*},B\rtimesr\Gamma_{1}}^{\Gamma_{2}}\bigl(y\otimes_{B\rtimesr\Gamma_{1}}[\tau^{*}]\bigr):=\mu_{\R,B\rtimesr\Gamma_{1}}^{\Gamma_{2}}(y)\otimes_{(B\rtimesr\Gamma_{1})\rtimesr\Gamma_{2}}J_{r}^{\Gamma_{2}}([\tau^{*}]).
\end{equation}
\end{definition}
The map is well-defined. Indeed, if we set $z:=y\otimes_{B\rtimesr\Gamma_1}[\tau^*]$, then the descent formula and associativity of the Kasparov product show that the right-hand side of \eqref{eq:restriction} equals $\mu_{\R,B\rtimesr\Gamma_1}^{\Gamma_2}(z)$ and hence depends only on $z$.

The following proposition establishes that the $\tau$-Baum--Connes assembly map for $\Gamma_{1}\times\Gamma_{2}$ factors through the partial $\tau$-assembly map for $\Gamma_{1}$.
\begin{proposition}\label{prop 3.3}
Let $\Gamma_{1}$, $\Gamma_{2}$, $B$, $[\tau]$, and $[\tau^{*}]$ be as in Definition~\ref{def:descent-classes}. Let $\mu_{\tau, B}^{\Gamma_{1}, \Gamma_{2}}$ be the partial $\tau$-assembly map. Then the following diagram commutes:
\begin{equation}\label{eq:factorization}
\begin{CD}
KK_{*,\R}^{\Gamma_{1}\times\Gamma_{2}}(\underline{E}\Gamma_{1}\times\underline{E}\Gamma_{2};B)_{\tau}@>{\mu_{\tau,B}^{\Gamma_{1}\times\Gamma_{2}}}>>K_{*,\R}\bigl(B\rtimesr(\Gamma_{1}\times\Gamma_{2})\bigr)_{\tau}\\
@V{\mu_{\tau,B}^{\Gamma_{1},\Gamma_{2}}}VV@VV{\cong}V\\
KK_{*,\R}^{\Gamma_{2}}(\underline{E}\Gamma_{2};B\rtimesr\Gamma_{1})_{\tau^{*}}@>{\mu_{\tau^{*},B\rtimesr\Gamma_{1}}^{\Gamma_{2}}}>>K_{*,\R}\bigl((B\rtimesr\Gamma_{1})\rtimesr\Gamma_{2}\bigr)_{\tau},
\end{CD}
\end{equation}
where the right vertical map is induced by the canonical isomorphism
\begin{equation}\label{eq:crossed}
B\rtimesr(\Gamma_{1}\times\Gamma_{2})\cong (B\rtimesr\Gamma_{1})\rtimesr\Gamma_{2}.
\end{equation}
\end{proposition}

\begin{proof}
Consider the following diagram:
\begin{equation}\label{eq:projections}
\begin{CD}
KK_{*,\R}^{\Gamma_{1}\times\Gamma_{2}}(\underline{E}\Gamma_{1}\times\underline{E}\Gamma_{2};B)
@>{\cdot\,\boxtimes[\tau]}>>KK_{*,\R}^{\Gamma_{1}\times\Gamma_{2}}(\underline{E}\Gamma_{1}\times\underline{E}\Gamma_{2};B)_{\tau}
\\
@V{\mu_{\R,B}^{\Gamma_{1},\Gamma_{2}}}VV
@VV{\mu_{\tau,B}^{\Gamma_{1},\Gamma_{2}}}V
\\
KK_{*,\R}^{\Gamma_{2}}
  (\underline{E}\Gamma_{2};B\rtimesr\Gamma_{1})
@>{\cdot\,\otimes_{B\rtimesr\Gamma_{1}}[\tau^{*}]}>>
KK_{*,\R}^{\Gamma_{2}}
  (\underline{E}\Gamma_{2};B\rtimesr\Gamma_{1})_{\tau^{*}}
\\
@V{\mu_{\R,B\rtimesr\Gamma_{1}}^{\Gamma_{2}}}VV
@VV{\mu_{\tau^{*},B\rtimesr\Gamma_{1}}^{\Gamma_{2}}}V
\\
K_{*,\R}\bigl((B\rtimesr\Gamma_{1})\rtimesr\Gamma_{2}\bigr)
@>{\cdot\,\otimes J_{r}^{\Gamma_{2}}([\tau^{*}])}>>
K_{*,\R}\bigl((B\rtimesr\Gamma_{1})\rtimesr\Gamma_{2}\bigr)_{\tau}.
\end{CD}
\end{equation}
The upper and lower squares in \eqref{eq:projections} commute by \eqref{eq:partial} and \eqref{eq:restriction}, respectively. Under the identification \eqref{eq:crossed}, we have
\begin{equation} \label{eq:stages}
 J_{r}^{\Gamma_{2}}([\tau^{*}])=J_{r}^{\Gamma_{2}}\bigl(J_{\Gamma_{1}\times\Gamma_{2}}^{\Gamma_{1}}(1_{B}\boxtimes[\tau])\bigr)=J_{r}^{\Gamma_{1}\times\Gamma_{2}}(1_{B}\boxtimes[\tau]).
\end{equation}
Thus the image of the bottom horizontal map in \eqref{eq:projections} is the $\tau$-part of $K_{*,\R}\bigl((B\rtimesr\Gamma_{1})\rtimesr\Gamma_{2}\bigr)$.

Finally, applying \cite[Proposition~3.3]{Oyo01a} with coefficients in $B\otimes M$ and passing to the direct limit over the $\II_{1}$-factors $M$, we obtain
\begin{equation}\label{eq:unrestricted}
 \mu_{\R,B\rtimesr\Gamma_{1}}^{\Gamma_{2}} \circ\mu_{\R,B}^{\Gamma_{1},\Gamma_{2}}=\mu_{\R,B}^{\Gamma_{1}\times\Gamma_{2}}.
\end{equation}
For $x\in KK_{*,\R}^{\Gamma_{1}\times\Gamma_{2}}(\underline{E}\Gamma_{1}\times\underline{E}\Gamma_{2};B)$, we have
\begin{align*}
\mu_{\tau^{*},B\rtimesr\Gamma_{1}}^{\Gamma_{2}}
  \bigl(\mu_{\tau,B}^{\Gamma_{1},\Gamma_{2}}
  (x\boxtimes[\tau])\bigr)
&=
  \mu_{\R,B\rtimesr\Gamma_{1}}^{\Gamma_{2}}
  \bigl(\mu_{\R,B}^{\Gamma_{1},\Gamma_{2}}(x)\bigr)
  \otimes J_{r}^{\Gamma_{2}}([\tau^{*}])\\
&=
  \mu_{\R,B}^{\Gamma_{1}\times\Gamma_{2}}(x)
  \otimes J_{r}^{\Gamma_{1}\times\Gamma_{2}}(1_{B}\boxtimes[\tau])\\
&=
  \mu_{\tau,B}^{\Gamma_{1}\times\Gamma_{2}}(x\boxtimes[\tau]).
\end{align*}
The first equality follows from the commutativity of the outer rectangle
in \eqref{eq:projections}.
The second equality is derived from \eqref{eq:unrestricted} and
\eqref{eq:stages}.
The third equality comes from the definition of
$\mu_{\tau,B}^{\Gamma_{1}\times\Gamma_{2}}$. Since every element of $KK_{*,\R}^{\Gamma_{1}\times\Gamma_{2}}(\underline{E}\Gamma_{1}\times\underline{E}\Gamma_{2};B)_{\tau}$ is of the form $x\boxtimes[\tau]$, diagram~\eqref{eq:factorization} commutes.
\end{proof}

We compare the bottom horizontal map in \eqref{eq:factorization} with the $\tau$-Baum--Connes assembly map for $\Gamma_{2}$ with coefficients in $B\rtimesr\Gamma_{1}$.
\begin{lemma}\label{lem:comparison}
Let $\Gamma_{1}$, $\Gamma_{2}$, $B$, $[\tau_{2}]$, $[\tau]$, and $[\tau^{*}]$ be as in Definition~\ref{def:descent-classes}. If the $\tau$-Baum--Connes assembly map
\begin{equation*}
\mu_{\tau_{2},B\rtimesr\Gamma_{1}}^{\Gamma_{2}}\colon KK_{*,\R}^{\Gamma_{2}}(\underline{E}\Gamma_{2};B\rtimesr\Gamma_{1})_{\tau_{2}}\longrightarrow K_{*,\R}\bigl((B\rtimesr\Gamma_{1})\rtimesr\Gamma_{2}\bigr)_{\tau_{2}}
\end{equation*}
is an isomorphism, then so is the map
\begin{equation*}
\mu_{\tau^{*},B\rtimesr\Gamma_{1}}^{\Gamma_{2}}\colon KK_{*,\R}^{\Gamma_{2}}(\underline{E}\Gamma_{2};B\rtimesr\Gamma_{1})_{\tau^{*}}\longrightarrow K_{*,\R}\bigl((B\rtimesr\Gamma_{1})\rtimesr\Gamma_{2}\bigr)_{\tau}.
\end{equation*}
\end{lemma}

\begin{proof}
We first establish surjectivity. For every element $y\in K_{*,\R}\bigl((B\rtimesr\Gamma_{1})\rtimesr\Gamma_{2}\bigr)_{\tau}$, \eqref{eq:stages} and the definition of the $\tau$-part give
\begin{equation*}
y\otimes_{(B\rtimesr\Gamma_{1})\rtimesr\Gamma_{2}}J_{r}^{\Gamma_{2}}([\tau^{*}])=y.
\end{equation*}
By Lemma~\ref{lem:decomposition} and the idempotence of $[\tau_{2}]$,
\begin{equation*}
[\tau^{*}]\otimes_{B\rtimesr\Gamma_{1}}\bigl(1_{B\rtimesr\Gamma_{1}}\boxtimes[\tau_{2}]\bigr)
=[\tau^{*}].
\end{equation*}
Since the reduced descent morphism preserves Kasparov products, these two identities give
\begin{equation*}
y\otimes_{(B\rtimesr\Gamma_{1})\rtimesr\Gamma_{2}}J_{r}^{\Gamma_{2}}\bigl(1_{B\rtimesr\Gamma_{1}}\boxtimes[\tau_{2}]\bigr)=y.
\end{equation*}
Thus $y$ belongs to the $\tau_{2}$-part of $K_{*,\R}\bigl((B\rtimesr\Gamma_{1})\rtimesr\Gamma_{2}\bigr)$. By the surjectivity of $\mu_{\tau_{2},B\rtimesr\Gamma_{1}}^{\Gamma_{2}}$, there exists $x\in KK_{*,\R}^{\Gamma_{2}} (\underline{E}\Gamma_{2};B\rtimesr\Gamma_{1})_{\tau_{2}}$ such that
\begin{equation*}
\mu_{\R,B\rtimesr\Gamma_{1}}^{\Gamma_{2}}(x)=\mu_{\tau_{2},B\rtimesr\Gamma_{1}}^{\Gamma_{2}}(x)=y.
\end{equation*}
Applying \eqref{eq:restriction}, we obtain
\begin{align*}
  \mu_{\tau^{*},B\rtimesr\Gamma_{1}}^{\Gamma_{2}}
  \bigl(x\otimes_{B\rtimesr\Gamma_{1}}[\tau^{*}]\bigr)
  &=y\otimes_{(B\rtimesr\Gamma_{1})\rtimesr\Gamma_{2}}
    J_{r}^{\Gamma_{2}}([\tau^{*}])\\
  &=y.
\end{align*}
Observe that $x\otimes_{B\rtimesr\Gamma_{1}}[\tau^{*}]\in KK_{*, \R}^{\Gamma_{2}}(\underline{E}\Gamma_{2}; B\rtimesr\Gamma_{1})_{\tau^{*}}$, and thus $\mu_{\tau^{*},B\rtimesr\Gamma_{1}}^{\Gamma_{2}}$ is surjective.

We next establish injectivity. Let $x\otimes_{B\rtimesr\Gamma_{1}}[\tau^{*}]\in KK_{*,\R}^{\Gamma_{2}}(\underline{E}\Gamma_{2};B\rtimesr\Gamma_{1})_{\tau^{*}}$ be such that
\begin{equation*}
\mu_{\tau^{*},B\rtimesr\Gamma_{1}}^{\Gamma_{2}}\bigl(x\otimes_{B\rtimesr\Gamma_{1}}[\tau^{*}]\bigr)=0.
\end{equation*}
By Lemma~\ref{lem:decomposition}, associativity of the Kasparov product, and compatibility between the interior and exterior Kasparov products, we have
\begin{equation*}
x\otimes_{B\rtimesr\Gamma_{1}}[\tau^{*}]=\bigl(x\otimes_{B\rtimesr\Gamma_{1}}[\widetilde{\tau_{1}}]\bigr)\boxtimes[\tau_{2}].
\end{equation*}
Thus $x\otimes_{B\rtimesr\Gamma_{1}}[\tau^{*}]$ belongs to the $\tau_{2}$-part. Since both $\mu_{\tau^{*},B\rtimesr\Gamma_{1}}^{\Gamma_{2}}$ and $\mu_{\tau_{2},B\rtimesr\Gamma_{1}}^{\Gamma_{2}}$ are restrictions of $\mu_{\R,B\rtimesr\Gamma_{1}}^{\Gamma_{2}}$, they agree on $x\otimes_{B\rtimesr\Gamma_{1}}[\tau^{*}]$. Therefore,
\begin{equation*}
  \mu_{\tau_{2},B\rtimesr\Gamma_{1}}^{\Gamma_{2}}
  \bigl(x\otimes_{B\rtimesr\Gamma_{1}}[\tau^{*}]\bigr)
  =\mu_{\tau^{*},B\rtimesr\Gamma_{1}}^{\Gamma_{2}}
  \bigl(x\otimes_{B\rtimesr\Gamma_{1}}[\tau^{*}]\bigr)
  =0.
\end{equation*}
The injectivity of $\mu_{\tau_{2},B\rtimesr\Gamma_{1}}^{\Gamma_{2}}$ therefore gives $x\otimes_{B\rtimesr\Gamma_{1}}[\tau^{*}]=0$. Hence $\mu_{\tau^{*},B\rtimesr\Gamma_{1}}^{\Gamma_{2}}$ is injective and thus an isomorphism.
\end{proof}

The following lemma identifies the codomain of $\mu_{\tau,B}^{\Gamma_{1},\Gamma_{2}}$ in \eqref{eq:factorization} with the $\tau_{1}$-part of the $\Gamma_{2}$-equivariant $K$-homology of $E\Gamma_{2}$ with coefficients in $B\rtimesr\Gamma_{1}$.
\begin{lemma}\label{lem:free}
Let $\Gamma_{1}$, $\Gamma_{2}$, $B$, $[\tau_{1}]$, and $[\tau^{*}]$ be as in Definition~\ref{def:descent-classes}. Then there is an isomorphism
\begin{equation*}
KK_{*,\R}^{\Gamma_{2}}(\underline{E}\Gamma_{2};B\rtimesr\Gamma_{1})_{\tau^{*}}\cong
KK_{*,\R}^{\Gamma_{2}}(E\Gamma_{2};B\rtimesr\Gamma_{1})_{\tau_{1}}.
\end{equation*}
\end{lemma}

\begin{proof}
By \cite[Theorem~5.4(2)]{AAS20}, the natural map $\sigma\colon E\Gamma_{2}\to\underline{E}\Gamma_{2}$ induces an isomorphism
\begin{equation*}
\sigma_{*}\colon KK_{*,\R}^{\Gamma_{2}}(E\Gamma_{2};B\rtimesr\Gamma_{1})\xrightarrow{\cong} KK_{*,\R}^{\Gamma_{2}}(\underline{E}\Gamma_{2};B\rtimesr\Gamma_{1})_{\tau_{2}}.
\end{equation*}
By naturality of the Kasparov product, we have
\begin{equation*}
\sigma_{*}\bigl(x\otimes_{B\rtimesr\Gamma_{1}}[\widetilde{\tau_{1}}]\bigr)=\sigma_{*}(x)\otimes_{B\rtimesr\Gamma_{1}}[\widetilde{\tau_{1}}]
\end{equation*}
for every $x$ in the domain of $\sigma_{*}$. By Lemma~\ref{lem:decomposition}, right multiplication by
$[\widetilde{\tau_{1}}]$ maps the $\tau_{2}$-part onto the $\tau^{*}$-part. Thus $\sigma_{*}$ restricts to an isomorphism from the $\tau_{1}$-part on $E\Gamma_{2}$ onto the $\tau^{*}$-part on $\underline{E}\Gamma_{2}$. Its inverse gives the stated isomorphism.
\end{proof}

By \cite[Theorem~5.4(2)]{AAS20} and Lemma~\ref{lem:free}, the partial $\tau$-assembly map is identified on the free models with the map
\begin{equation*}
\mu_{\tau,B}^{\Gamma_{1},\Gamma_{2}}\colon KK_{*,\R}^{\Gamma_{1}\times\Gamma_{2}}(E\Gamma_{1}\times E\Gamma_{2};B)\longrightarrow KK_{*,\R}^{\Gamma_{2}}(E\Gamma_{2};B\rtimesr\Gamma_{1})_{\tau_{1}}.
\end{equation*}
The following proposition gives a sufficient condition for this map to be an isomorphism.
\begin{proposition}\label{prop:partial}
Let $\Gamma_{1}$, $\Gamma_{2}$, $B$, $[\tau_{1}]$, and $[\tau]$ be as in Definition~\ref{def:descent-classes}. If the $\tau$-Baum--Connes assembly map for $\Gamma_{1}$ with coefficients in $B$
\begin{equation*}
\mu_{\tau_{1},B}^{\Gamma_{1}}\colon KK_{*,\R}^{\Gamma_{1}}(E\Gamma_{1};B)\longrightarrow K_{*,\R}(B\rtimesr\Gamma_{1})_{\tau_{1}}
\end{equation*}
is an isomorphism, then so is the partial $\tau$-assembly map
\begin{equation*}
\mu_{\tau,B}^{\Gamma_{1},\Gamma_{2}}\colon KK_{*,\R}^{\Gamma_{1}\times\Gamma_{2}}(E\Gamma_{1}\times E\Gamma_{2};B)\longrightarrow KK_{*,\R}^{\Gamma_{2}}
(E\Gamma_{2};B\rtimesr\Gamma_{1})_{\tau_{1}}.
\end{equation*}
\end{proposition}

\begin{proof}
\step{1}{Construction of the maps $T_{X,Y}$}
The first step is to construct the maps $T_{X,Y}$ for partial assembly with respect to $\Gamma_{1}$ and to show that their images lie in the $\tau_{1}$-part. For $j=1,2$, choose a free $\Gamma_{j}$-CW model for $E\Gamma_{j}$. Let $X$ range over the $\Gamma_{1}$-invariant, $\Gamma_{1}$-compact subcomplexes of $E\Gamma_{1}$. For a second countable, locally compact free and proper $\Gamma_{2}$-space $Y$, set
\begin{equation*}
\begin{aligned}
\F_{i}(Y)&=\varinjlim_{X} KK_{i,\R}^{\Gamma_{1}\times\Gamma_{2}}(C_{0}(X\times Y),B),\\
\HH_{i}(Y)&=KK_{i,\R}^{\Gamma_{2}}(C_{0}(Y), B\rtimesr\Gamma_{1}).
\end{aligned}
\end{equation*}
We denote by $\HH_{i}(Y)_{\tau_{1}}$ the $\tau_{1}$-part of $\HH_{i}(Y)$ as in Definition~\ref{def:tauone}.

Let $P_{X}\in KK(\C,C_{0}(X)\rtimesr\Gamma_{1})$ be the Kasparov projector associated with $X$ as in Definition~\ref{def:projector}. Since $\Gamma_{1}$ acts on $X\times Y$ by $g\cdot(x,y)=(gx,y)$, we have a canonical isomorphism
\begin{equation*}
C_{0}(X\times Y)\rtimesr\Gamma_{1}\cong (C_{0}(X)\rtimesr\Gamma_{1})\otimes C_{0}(Y).
\end{equation*}
Following the construction of the partial assembly map in \cite[Remark~4.6 and p.~141]{Oyo01a}, we define
\begin{equation*}
T_{X,Y}\colon KK_{i,\R}^{\Gamma_{1}\times\Gamma_{2}}(C_{0}(X\times Y),B) \longrightarrow \HH_{i}(Y)
\end{equation*}
by
\begin{equation}\label{eq:cellmap}
T_{X,Y}(x)=(P_{X}\boxtimes 1_{C_{0}(Y)})\otimes_{C_{0}(X\times Y)\rtimesr\Gamma_{1}}J_{\Gamma_{1}\times\Gamma_{2}}^{\Gamma_{1}}(x).
\end{equation}

Let $x\in KK_{i,\R}^{\Gamma_{1}\times\Gamma_{2}}(C_{0}(X\times Y),B)$. We next show that $T_{X,Y}(x)\in\HH_i(Y)_{\tau_1}$. Since $X$ is free, proper and $\Gamma_1$-compact, $C_0(X)$ is a free and proper $\Gamma_1$-algebra and hence has the KFP property by \cite[Theorem~3.10]{AAS16}. Thus
\begin{equation}
1_{C_0(X)}\boxtimes [\tau_1]=1_{C_0(X),\R}.
\end{equation}
Inflating this identity along the projection $\Gamma_{1}\times\Gamma_{2}\to\Gamma_{1}$ and taking the exterior product with $1_{C_{0}(Y)}$, we obtain
\begin{equation}\label{eq:real}
1_{C_0(X\times Y)}\boxtimes [\tau_{1}]=1_{C_0(X\times Y),\R}.
\end{equation}
Combining the product formula and graded commutativity of the exterior Kasparov product \cite[Theorem~2.14(6) and (8)]{Kas88} with the identity \eqref{eq:real}, we obtain
\begin{equation*}
x\otimes_{B}(1_{B}\boxtimes[\tau_{1}])=(1_{C_{0}(X\times Y)}\boxtimes[\tau_{1}])\otimes_{C_{0}(X\times Y)}x=x.
\end{equation*}
Combining the identity $[\widetilde{\tau_{1}}]=J_{\Gamma_{1}\times\Gamma_{2}}^{\Gamma_{1}}(1_{B}\boxtimes[\tau_{1}])$ with the fact that the partial descent map preserves Kasparov products, we have
\begin{equation*}
T_{X,Y}(x)\otimes_{B\rtimesr\Gamma_{1}}[\widetilde{\tau_{1}}]=T_{X,Y}\bigl(x\otimes_{B}(1_{B}\boxtimes[\tau_{1}])\bigr)=T_{X,Y}(x).
\end{equation*}
Hence $T_{X, Y}$ takes values in $\HH_{i}(Y)_{\tau_{1}}$. By \cite[Lemma~1.5]{CE01}, the maps $T_{X,Y}$ are compatible with the connecting maps induced by inclusions $X\hookrightarrow X'$. Passing to the inductive limit over $X$, we obtain
\begin{equation*}
T_{Y,i}\colon\F_{i}(Y)\longrightarrow\HH_{i}(Y)_{\tau_{1}}.
\end{equation*}

\step{2}{The free orbit}
The second step is to prove that $T_{Y,i}$ is an isomorphism for the free orbit $Y=\Gamma_{2}$ by identifying $T_{\Gamma_{2},i}$ with the $\tau$-Baum--Connes assembly map $\mu_{\tau_{1},B}^{\Gamma_{1}}$ in the hypothesis. We equip $Y=\Gamma_{2}$ with the left translation action. For each $\Gamma_{1}$-invariant, $\Gamma_{1}$-compact subcomplex $X\subseteq E\Gamma_{1}$, the natural identification
\begin{equation*}
(\Gamma_{1}\times\Gamma_{2})\times_{\Gamma_{1}\times\{e\}}X\cong X\times\Gamma_{2}
\end{equation*}
and the description of induced algebras in \cite[Section~2, p.~136]{CE01} give equivariant isomorphisms
\begin{equation*}
\Ind_{\Gamma_{1}\times\{e\}}^{\Gamma_{1}\times\Gamma_{2}} C_{0}(X)
\cong C_{0}(X\times\Gamma_{2}),\qquad\Ind_{\{e\}}^{\Gamma_{2}}\C\cong C_{0}(\Gamma_{2}).
\end{equation*}
Since $\Gamma_{1}\times\{e\}$ and $\{e\}$ are open subgroups of $\Gamma_{1}\times\Gamma_{2}$ and $\Gamma_{2}$, respectively, the compression isomorphism of \cite[Proposition~5.14]{CE01}, with
$N=\{e\}$, gives
\begin{equation*}
\begin{aligned}
\KK_{i}^{\Gamma_{1}\times\Gamma_{2}}(C_{0}(X\times\Gamma_{2}),B)&\cong \KK_{i}^{\Gamma_{1}}(C_{0}(X),B),\\
\KK_{i}^{\Gamma_{2}}(C_{0}(\Gamma_{2}),B\rtimesr\Gamma_{1})&\cong \KK_{i}(\C,B\rtimesr\Gamma_{1}),
\end{aligned}
\end{equation*}
where $B$ carries the restricted $\Gamma_{1}$-action in the first line. By naturality of compression and \cite[Lemma~2.1]{AAS20}, these
isomorphisms also hold with $B$ replaced by $B\otimes M$. Taking the
direct limit over $M$ gives the corresponding isomorphisms with real
coefficients. Taking the inductive limit over $X$ in the first line, we obtain
\begin{equation}\label{eq:compression}
\begin{aligned}
c_{1}\colon \F_{i}(\Gamma_{2})&\xrightarrow{\cong}\KK_{i,\R}^{\Gamma_{1}}(E\Gamma_{1};B),\\
c_{2}\colon \HH_{i}(\Gamma_{2})&\xrightarrow{\cong}K_{i,\R}(B\rtimesr\Gamma_{1}).
\end{aligned}
\end{equation}

We next show that $c_{2}$ restricts to an isomorphism between the $\tau_{1}$-parts. By the definition of $[\widetilde{\tau_{1}}]$, forgetting the $\Gamma_{2}$-action gives
\begin{equation*}
\Res_{\{e\}}^{\Gamma_{2}}[\widetilde{\tau_{1}}]=J_{r}^{\Gamma_{1}}(1_{B}\boxtimes[\tau_{1}]).
\end{equation*}
As in the first diagram in the proof of \cite[Proposition~5.14]{CE01}, the compression map gives
\begin{align*}
c_2\bigl(y\otimes_{B\rtimesr\Gamma_1}[\widetilde{\tau_1}]\bigr)
&=c_2(y)\otimes_{B\rtimesr\Gamma_1}\Res^{\Gamma_2}_{\{e\}}[\widetilde{\tau_1}]\\
&=c_2(y)\otimes_{B\rtimesr\Gamma_1}J_r^{\Gamma_1}(1_B\boxtimes[\tau_1]),
\end{align*}
for every $y\in\HH_i(\Gamma_2)$. Thus $c_{2}$ restricts to an isomorphism, still denoted by $c_{2}$,
\begin{equation*}
c_{2}\colon \HH_{i}(\Gamma_{2})_{\tau_{1}}\xrightarrow{\cong}K_{i,\R}(B\rtimesr\Gamma_{1})_{\tau_{1}}.
\end{equation*}
For each $X$, let $c_{1,X}\colon\KK_{i,\R}^{\Gamma_{1}\times\Gamma_{2}}(C_{0}(X\times\Gamma_{2}),B)\xrightarrow{\cong}\KK_{i,\R}^{\Gamma_{1}}(C_{0}(X),B)$ denote the natural isomorphism above, so that $c_{1}=\ilim_{X}c_{1,X}$. Applying the calculation in the proof of \cite[Proposition~6.2]{Oyo01a} with $F_{2}=\{e\}$ and passing to real coefficients, we obtain, for every $x$ in the domain of $c_{1,X}$,
\begin{equation*}
c_{2}\bigl(T_{X,\Gamma_{2}}(x)\bigr)=P_{X}\otimes_{C_{0}(X)\rtimesr\Gamma_{1}}J_{r}^{\Gamma_{1}}\bigl(c_{1,X}(x)\bigr).
\end{equation*}
The right-hand side is the formula for the Baum--Connes assembly map with real coefficients for $\Gamma_{1}$ at $X$, applied to $c_{1,X}(x)$. Taking the inductive limit over $X$ gives the commutative diagram
\begin{equation}\label{eq:orbit}
\begin{tikzcd}[column sep=large,row sep=large]
\F_{i}(\Gamma_{2})
  \arrow[r,"T_{\Gamma_{2},i}"]
  \arrow[d,"c_{1}"',"\cong"]
&\HH_{i}(\Gamma_{2})_{\tau_{1}}
  \arrow[d,"c_{2}","\cong"']\\
\KK_{i,\R}^{\Gamma_{1}}(E\Gamma_{1};B)
  \arrow[r,"\mu_{\tau_{1},B}^{\Gamma_{1}}"']
& K_{i,\R}(B\rtimesr\Gamma_{1})_{\tau_{1}}.
\end{tikzcd}
\end{equation}
By hypothesis, $\mu_{\tau_{1},B}^{\Gamma_{1}}$ is an isomorphism. Since both vertical maps in \eqref{eq:orbit} are isomorphisms, $T_{\Gamma_{2},i}$ is an isomorphism for both parities.

\step{3}{Cellular induction and passage to the limit}
The final step is to pass from the free orbit to $E\Gamma_{2}$ by cellular induction. For $d\in KK_{j}^{\Gamma_{2}}(C_{0}(Y'),C_{0}(Y))$ and $x\in KK_{i,\R}^{\Gamma_{1}\times\Gamma_{2}}(C_{0}(X\times Y),B)$, we claim that
\begin{equation}\label{eq:cellularity}
T_{X,Y'}\bigl((1_{C_{0}(X)}\boxtimes d)\otimes_{C_{0}(X\times Y)}x\bigr)=d\otimes_{C_{0}(Y)}T_{X,Y}(x).
\end{equation}
Indeed, we compute
\begin{align*}
&T_{X,Y'}\bigl((1_{C_{0}(X)}\boxtimes d)
  \otimes_{C_{0}(X\times Y)}x\bigr)\\
&\quad=(P_{X}\boxtimes 1_{C_{0}(Y')})
  \otimes J_{\Gamma_{1}\times\Gamma_{2}}^{\Gamma_{1}}
    (1_{C_{0}(X)}\boxtimes d)
  \otimes J_{\Gamma_{1}\times\Gamma_{2}}^{\Gamma_{1}}(x)\\
&\quad=(P_{X}\boxtimes 1_{C_{0}(Y')})
  \otimes(1_{C_{0}(X)\rtimesr\Gamma_{1}}\boxtimes d)
  \otimes J_{\Gamma_{1}\times\Gamma_{2}}^{\Gamma_{1}}(x)\\
&\quad=d\otimes_{C_{0}(Y)}
  \Bigl((P_{X}\boxtimes 1_{C_{0}(Y)})
  \otimes J_{\Gamma_{1}\times\Gamma_{2}}^{\Gamma_{1}}(x)\Bigr)\\
&\quad=d\otimes_{C_{0}(Y)}T_{X,Y}(x).
\end{align*}
The first equality follows from \eqref{eq:cellmap} and the fact that the partial descent map preserves Kasparov products. The second equality follows by the same argument as in the proof of Proposition~\ref{prop:tau2}, since $\Gamma_{1}$ acts trivially on the cycle representing $d$. We regard $P_X$ as a $\Gamma_{2}$-equivariant class by equipping its representing cycle with the trivial $\Gamma_{2}$-action. The third equality follows from associativity of the Kasparov product, the product formula, and graded commutativity of the exterior product under the canonical flip \cite[Theorem~2.14(5), (6), and (8)]{Kas88}. The final equality follows from \eqref{eq:cellmap}. We will use \eqref{eq:cellularity} to show that $T$ commutes with the boundary maps and the suspension isomorphisms.

We next demonstrate that, for each skeletal extension, $T$ induces a morphism from the six-term exact sequence for $\mathcal F_{*}$ to the corresponding sequence for $\mathcal H_{*}(\,\cdot\,)_{\tau_{1}}$. Let $q_{2}\colon E\Gamma_{2}\to B\Gamma_{2}$ denote the quotient map. For a finite CW subcomplex $Z\subseteq B\Gamma_{2}$, put $Y=q_{2}^{-1}(Z)$ and denote its $n$-skeleton by $Y^{(n)}$. For $n\geq 1$, put $U_{n}=Y^{(n)}\setminus Y^{(n-1)}$. Since $Y^{(n-1)}$ is a closed $\Gamma_{2}$-invariant subcomplex of $Y^{(n)}$, we have a $\Gamma_{2}$-equivariant short exact sequence
\begin{equation}\label{eq:extension}
0\rightarrow C_{0}(U_{n})\xrightarrow{\iota} C_{0}(Y^{(n)})\xrightarrow{\rho} C_{0}(Y^{(n-1)})\rightarrow 0,
\end{equation}
where $\iota$ extends functions by zero outside $U_{n}$ and $\rho$ is restriction to $Y^{(n-1)}$. The map $\rho$ admits a $\Gamma_{2}$-equivariant completely positive contractive section $s$. To construct the section, we extend the boundary values radially over each attached $n$-disk using a single continuous cut-off function $\chi\colon[0,1]\to[0,1]$ with $\chi(1)=1$ and $\chi=0$ near $0$. The same cut-off is used on every translate, so $s$ is $\Gamma_2$-equivariant. For $f\in C_c(Y^{(n-1)})$, properness of the action and the fact that there are only finitely many cell orbits imply that only finitely many $n$-cells have attaching images that meet $\supp(f)$. Thus $s(f)$ is compactly supported. Hence \eqref{eq:extension} is $\Gamma_2$-equivariantly semisplit.

Tensoring \eqref{eq:extension} on the left with $C_{0}(X)$ gives the $\Gamma_{1}\times\Gamma_{2}$-equivariantly semisplit extension
\begin{equation}\label{eq:tensored}
0\rightarrow C_{0}(X\times U_{n})\xrightarrow{\mathrm{id}_{C_{0}(X)}\otimes\iota}C_{0}(X\times Y^{(n)})\xrightarrow{\mathrm{id}_{C_{0}(X)}\otimes\rho}C_{0}(X\times Y^{(n-1)})\rightarrow 0,
\end{equation}
with equivariant completely positive contractive section $\mathrm{id}_{C_{0}(X)}\otimes s$. Let $d\in KK_{1}^{\Gamma_{2}}(C_{0}(Y^{(n-1)}),C_{0}(U_{n}))$ denote the boundary class of \eqref{eq:extension}. Then the boundary class of \eqref{eq:tensored} is $1_{C_{0}(X)}\boxtimes d$. Applying \eqref{eq:cellularity} to $[\rho]$, $[\iota]$, and $d$ and passing to the inductive limit over $X$, we see that $T$ commutes
with $\rho^{*}$, $\iota^{*}$, and the boundary maps, respectively. On the $\F$-side, taking the inductive limit over $X$ preserves the exactness of the six-term sequences associated with \eqref{eq:tensored}. On the $\HH$-side, right multiplication by the idempotent $[\widetilde{\tau_{1}}]$ commutes with each arrow by associativity of the Kasparov product, so its images form an exact direct summand of the six-term sequence. Thus $T$ induces a morphism of six-term exact sequences, as shown in the following diagram for $i=0,1$:
\begin{equation}\label{eq:skeletal}
\begin{tikzcd}[column sep=2.8em,row sep=large]
\F_i(Y^{(n-1)})
  \arrow[r,"\rho^*"]
  \arrow[d,"{T_{Y^{(n-1)},i}}"']
& \F_i(Y^{(n)})
  \arrow[r,"\iota^*"]
  \arrow[d,"{T_{Y^{(n)},i}}"]
& \F_i(U_n)
  \arrow[r,"\partial"]
  \arrow[d,"{T_{U_n,i}}"]
& \F_{i+1}(Y^{(n-1)})
  \arrow[d,"{T_{Y^{(n-1)},i+1}}"] \\
\HH_i(Y^{(n-1)})_{\tau_1}
  \arrow[r,"\rho^*"']
& \HH_i(Y^{(n)})_{\tau_1}
  \arrow[r,"\iota^*"']
& \HH_i(U_n)_{\tau_1}
  \arrow[r,"\partial"']
& \HH_{i+1}(Y^{(n-1)})_{\tau_1},
\end{tikzcd}
\end{equation}
where the maps $\rho^{*}$ and $\iota^{*}$ in the top row are induced at each $X$ by $\mathrm{id}_{C_{0}(X)}\otimes\rho$ and $\mathrm{id}_{C_{0}(X)}\otimes\iota$, respectively.

We further claim that $T_{Y^{(n)},i}$ is an isomorphism for every $n\geq 0$ and $i=0,1$. We prove this by induction on $n$. Since the zero-skeleton $Y^{(0)}$ is a finite disjoint union of free $\Gamma_{2}$-orbits, the claim for $n=0$ follows from Step~2 and finite additivity. For $n\geq 1$, suppose inductively that the claim holds for $n-1$, and let $m_n$ be the number of $n$-cells in $Z$. Then we have a $\Gamma_{2}$-equivariant homeomorphism
\begin{equation*}
  U_{n}\cong\bigsqcup_{\alpha=1}^{m_{n}}\Gamma_{2}\times\R^{n}.
\end{equation*}
Let $\beta_n\in KK_n(\C,C_0(\R^n))$ be the Bott class.
Applying \eqref{eq:cellularity} to $1_{C_0(\Gamma_2)}\boxtimes\beta_n$
shows that, under the suspension isomorphisms,
$T_{\Gamma_2\times\R^n,i}$ corresponds to $T_{\Gamma_2,i-n}$.
By finite additivity, we therefore obtain
\begin{equation}\label{eq:suspension}
  T_{U_n,i}=\bigoplus_{\alpha=1}^{m_n}T_{\Gamma_2,i-n}
\end{equation}
under these identifications. Hence $T_{U_{n},i}$ is an isomorphism by Step~2. We now consider the following five consecutive terms of the exact sequences in \eqref{eq:skeletal}:
\begin{equation*}
\setlength{\minCDarrowwidth}{1.5em}
\begin{CD}
\F_{i+1}(U_{n}) @>>> \F_{i}(Y^{(n-1)}) @>>>
\F_{i}(Y^{(n)}) @>>> \F_{i}(U_{n}) @>>>
\F_{i+1}(Y^{(n-1)}) \\
@V{\cong}VV @V{\cong}VV @V{T_{Y^{(n)},i}}VV @V{\cong}VV @V{\cong}VV \\
\HH_{i+1}(U_{n})_{\tau_{1}} @>>> \HH_{i}(Y^{(n-1)})_{\tau_{1}} @>>>
\HH_{i}(Y^{(n)})_{\tau_{1}} @>>> \HH_{i}(U_{n})_{\tau_{1}} @>>>
\HH_{i+1}(Y^{(n-1)})_{\tau_{1}} .
\end{CD}
\end{equation*}
By the five lemma, $T_{Y^{(n)},i}$ is an isomorphism. This completes the induction. Since $Z$ is finite-dimensional and $Y=Y^{(\dim Z)}$, it follows that $T_{Y,i}$ is an isomorphism for $i=0,1$.

Finally, we show that the inductive limit of the maps $T_{Y,i}$ agrees with the partial $\tau$-assembly map in the statement.
Let $Y\subseteq Y'$, and let $r\colon C_0(Y')\to C_0(Y)$ be the
restriction homomorphism. Applying \eqref{eq:cellularity} with
$d=[r]\in KK_0^{\Gamma_2}(C_0(Y'),C_0(Y))$ shows that the maps
$T_{Y,i}$ commute with the connecting maps in $Y$. Let $W\subseteq E\Gamma_{1}\times E\Gamma_{2}$ be a free, proper
and cocompact $(\Gamma_{1}\times\Gamma_{2})$-subspace. For $j=1,2$, the $j$th coordinate projection induces a continuous map
\begin{equation*}
W/(\Gamma_{1}\times\Gamma_{2})\rightarrow B\Gamma_{j},\qquad [x_{1},x_{2}]\mapsto [x_{j}].
\end{equation*}
Since $W$ is cocompact, the orbit space $W/(\Gamma_{1}\times\Gamma_{2})$ is compact, so the image of this map in $B\Gamma_{j}$ is compact. By \cite[Proposition~A.1]{Hat02}, this image is contained in a finite subcomplex $Z_{j}\subseteq B\Gamma_{j}$. Let $X\subseteq E\Gamma_{1}$ and $Y\subseteq E\Gamma_{2}$ be the inverse images of $Z_{1}$ and $Z_{2}$ under the respective quotient maps. Then $W\subseteq X\times Y$. Thus the inductive limit can be taken over the products $X\times Y$,
and the definition of $\F_i(Y)$ gives
\begin{equation*}
  \varinjlim_{Y}\F_i(Y)\cong KK_{i,\R}^{\Gamma_{1}\times\Gamma_{2}}(E\Gamma_{1}\times E\Gamma_{2};B).
\end{equation*}
On the $\HH$-side, right multiplication by $[\widetilde{\tau_{1}}]$ commutes with the connecting maps. Hence, by Definition~\ref{def:tauone}, we have
\begin{equation*}
\varinjlim_{Y}\HH_i(Y)_{\tau_{1}}\cong KK_{i,\R}^{\Gamma_{2}}(E\Gamma_{2};B\rtimesr\Gamma_{1})_{\tau_{1}}.
\end{equation*}
Under the above identifications, the inductive limit $\ilim_Y T_{Y,i}$ agrees with the partial $\tau$-assembly map $\mu_{\tau,B}^{\Gamma_1,\Gamma_2}$. Since each $T_{Y,i}$ is an isomorphism, so is $\mu_{\tau,B}^{\Gamma_1,\Gamma_2}$.
\end{proof}

\subsection{Proof of the extension theorem}\label{ss:proof}
In this subsection, we prove the main theorem of this paper. The proof relies on Theorem~\ref{th 3.2}, Proposition~\ref{prop 3.3}, Lemma~\ref{lem:comparison}, and Proposition~\ref{prop:partial}. We also derive a version of the main theorem for a fixed coefficient algebra.

We now proceed to the proof of Theorem~\ref{th 3.1}.
\begin{proof}[Proof of Theorem~\ref{th 3.1}]
Let $A$ be a $\Gamma_1$-$C^{*}$-algebra. To prove that $\Gamma_{1}$ satisfies the $\tau$-Baum--Connes conjecture with coefficients, it suffices to show that
\begin{equation*}
\mu_{\tau_1, A}^{\Gamma_{1}}: KK_{*, \R}^{\Gamma_{1}}(\underline{E}\Gamma_{1}; A)_{\tau_1}\rightarrow K_{*, \R}(A\rtimesr\Gamma_{1})_{\tau_1}
\end{equation*}
is an isomorphism.
\step{1}{Reduction to the kernel}
The first step is to deduce from the hypothesis on $\Gamma_{0}$ that the $\tau$-Baum--Connes assembly map for $\Gamma_{1}$ with coefficients in $A\otimes C_{0}(\Gamma_{2})$ is an isomorphism. Let $q: \Gamma_{1}\rightarrow\Gamma_{2}$ be the quotient map in the exact sequence \eqref{exact}. Let $\Gamma_{1}$ act on $\Gamma_{2}$ by $\gamma_{1}\cdot\gamma_{2}=q(\gamma_{1})\gamma_{2}$ for $\gamma_{1}\in\Gamma_1, \gamma_2\in\Gamma_2$. Since $q$ is surjective, the action is transitive, with $\operatorname{Stab}_{\Gamma_{1}}(e_{\Gamma_{2}})=\ker q=\Gamma_{0}$. Equip $B:=A\otimes C_{0}(\Gamma_2)$ with the diagonal $\Gamma_{1}$-action. We use $\underline{E}\Gamma_1$ with the restricted $\Gamma_{0}$-action as a model for $\underline{E}\Gamma_{0}$. The trace classes satisfy
$[\tau_{0}]=\operatorname{Res}^{\Gamma_{1}}_{\Gamma_{0}}[\tau_{1}]$. Applying Theorem~\ref{th 3.2} with $\Gamma=\Gamma_{1}$, $Z=\Gamma_{2}$, and $S=\{e_{\Gamma_{2}}\}$ gives the following
commutative diagram:
\begin{equation}
\begin{CD}
KK_{*,\R}^{\Gamma_{0}}(\underline{E}\Gamma_{1}; A)_{\tau_{0}}@>{\lambda^{\tau_1}_{\Gamma_2, A}}>> KK_{*, \R}^{\Gamma_{1}}(\underline{E}\Gamma_{1}; B)_{\tau_{1}}\\
@V\mu_{\tau_{0}, A}^{\Gamma_{0}}VV@VV\mu_{\tau_{1}, B}^{\Gamma_{1}}V\\
K_{*,\R}(A\rtimesr\Gamma_{0})_{\tau_{0}}@>>{(V_{\Gamma_{2}, A})_{*}^{\tau_1}}> K_{*, \R}(B\rtimesr\Gamma_{1})_{\tau_{1}}.
\end{CD}
\end{equation}
Since $\Gamma_{0}$ satisfies the $\tau$-Baum--Connes conjecture with coefficients, $\mu_{\tau_{0},A}^{\Gamma_{0}}$ is an isomorphism for $A$ equipped with the restricted $\Gamma_{0}$-action.
Both horizontal maps are isomorphisms, so commutativity of the diagram gives
\begin{equation}\label{tau_1}
  \mu_{\tau_{1},B}^{\Gamma_{1}}\colon
  KK_{*,\R}^{\Gamma_{1}}(\underline{E}\Gamma_{1};B)_{\tau_{1}}
  \xrightarrow{\cong}
  K_{*,\R}(B\rtimesr\Gamma_{1})_{\tau_{1}}.
\end{equation}

\step{2}{Factorization through the partial $\tau$-assembly map}
The second step is to combine \eqref{tau_1} with the hypothesis on $\Gamma_{2}$ to show that the $\tau$-Baum--Connes assembly map for $\Gamma_{1}\times\Gamma_{2}$ with coefficients in $B$ is an isomorphism. We extend the $\Gamma_{1}$-action from Step~1 to an action of $\Gamma_{1}\times\Gamma_{2}$ on $\Gamma_{2}$ by
\begin{equation*}
(\gamma_{1},\gamma_{2})\cdot z=q(\gamma_{1})z\gamma_{2}^{-1},\qquad \gamma_{1}\in\Gamma_{1},\ \gamma_{2},z\in\Gamma_{2},
\end{equation*}
and let $\Gamma_{1}\times\Gamma_{2}$ act on $A$ through the first factor. The resulting diagonal $\Gamma_{1}\times\Gamma_{2}$-action on $B=A\otimes C_{0}(\Gamma_{2})$ extends the $\Gamma_{1}$-action from Step~1. By \eqref{tau_1} and \cite[Theorem~5.4(2)]{AAS20} applied to $\Gamma_{1}$, the hypothesis of Proposition~\ref{prop:partial} holds for $B$. Thus the partial $\tau$-assembly map $\mu_{\tau, B}^{\Gamma_{1}, \Gamma_{2}}$ on the free models is an isomorphism.  We identify
the domain of $\mu_{\tau,B}^{\Gamma_{1},\Gamma_{2}}$ by applying \cite[Theorem~5.4(2)]{AAS20} to $\Gamma_{1}\times\Gamma_{2}$, and the codomain by applying Lemma~\ref{lem:free}. Under these identifications, naturality of the partial $\tau$-assembly map gives the following isomorphism on the proper models:
\begin{equation}\label{vertical}
  \mu_{\tau,B}^{\Gamma_{1},\Gamma_{2}}\colon
  KK_{*,\R}^{\Gamma_{1}\times\Gamma_{2}}
    (\underline{E}\Gamma_{1}\times\underline{E}\Gamma_{2};B)_{\tau}
  \xrightarrow{\cong}
  KK_{*,\R}^{\Gamma_{2}}
    (\underline{E}\Gamma_{2};B\rtimesr\Gamma_{1})_{\tau^{*}}.
\end{equation}

Since $\Gamma_{2}$ satisfies the $\tau$-Baum--Connes conjecture with coefficients, $\mu_{\tau_{2},B\rtimesr\Gamma_{1}}^{\Gamma_{2}}$ is an isomorphism for $B\rtimesr\Gamma_{1}$ equipped with the residual $\Gamma_{2}$-action. Lemma~\ref{lem:comparison} therefore gives an isomorphism
\begin{equation}\label{horizontal}
  \mu_{\tau^{*},B\rtimesr\Gamma_{1}}^{\Gamma_{2}}\colon
  KK_{*,\R}^{\Gamma_{2}}
    (\underline{E}\Gamma_{2};B\rtimesr\Gamma_{1})_{\tau^{*}}
  \xrightarrow{\cong}
  K_{*,\R}\bigl((B\rtimesr\Gamma_{1})\rtimesr\Gamma_{2}\bigr)_{\tau}.
\end{equation}
Combining the identification \eqref{eq:crossed} with the commutativity of diagram~\eqref{eq:factorization} in Proposition~\ref{prop 3.3}, we see that $\mu_{\tau,B}^{\Gamma_{1}\times\Gamma_{2}}$ is the composition of the isomorphisms \eqref{vertical} and \eqref{horizontal}. Hence
\begin{equation}\label{times}
  \mu_{\tau,B}^{\Gamma_{1}\times\Gamma_{2}}\colon
  KK_{*,\R}^{\Gamma_{1}\times\Gamma_{2}}
    (\underline{E}\Gamma_{1}\times\underline{E}\Gamma_{2};B)_{\tau}
  \xrightarrow{\cong}
  K_{*,\R}\bigl(B\rtimesr(\Gamma_{1}\times\Gamma_{2})\bigr)_{\tau}.
\end{equation}

\step{3}{Passage to the stabilizer}
The final step is to apply Theorem~\ref{th 3.2} to the action of $\Gamma_1\times\Gamma_2$ on $\Gamma_2$ defined in Step~2 and deduce from \eqref{times} that $\mu_{\tau_1,A}^{\Gamma_1}$ is an isomorphism. This action is transitive. Since $(\gamma_1,\gamma_2)\cdot e_{\Gamma_2}=q(\gamma_1)\gamma_2^{-1}$, the stabilizer of $e_{\Gamma_2}$ is the graph of $q$:
\begin{equation*}
  \operatorname{Stab}_{\Gamma_1\times\Gamma_2}(e_{\Gamma_2})
  =\{(\gamma,q(\gamma))\mid \gamma\in\Gamma_1\}.
\end{equation*}
The first coordinate projection identifies this stabilizer with $\Gamma_1$. Under this identification, we have $\operatorname{Res}^{\Gamma_1\times\Gamma_2}_{\Gamma_1}[\tau]=[\tau_1]$. Since $\Gamma_1\times\Gamma_2$ acts on $A$ through the first projection, $(\gamma,q(\gamma))\cdot a=\gamma\cdot a$ for all $\gamma\in\Gamma_1$ and $a\in A$. We use $\underline{E}\Gamma_1\times\underline{E}\Gamma_2$, with the restricted $\Gamma_1$-action, as a model for $\underline{E}\Gamma_1$.

Applying Theorem~\ref{th 3.2} with $\Gamma=\Gamma_1\times\Gamma_2$, $Z=\Gamma_2$, and $S=\{e_{\Gamma_2}\}$, we obtain the commutative diagram
\begin{equation}\label{extension}
\begin{CD}
KK_{*,\R}^{\Gamma_1}(\underline{E}\Gamma_1\times\underline{E}\Gamma_2;A)_{\tau_1}
  @>{\lambda_{\Gamma_2,A}^{\tau}}>>
  KK_{*,\R}^{\Gamma_1\times\Gamma_2}(\underline{E}\Gamma_1\times\underline{E}\Gamma_2;B)_{\tau}\\
@V{\mu_{\tau_1,A}^{\Gamma_1}}VV
  @VV{\mu_{\tau,B}^{\Gamma_1\times\Gamma_2}}V\\
K_{*,\R}(A\rtimesr\Gamma_1)_{\tau_1}
  @>>{(V_{\Gamma_2,A})_*^{\tau}}>
  K_{*,\R}(B\rtimesr(\Gamma_1\times\Gamma_2))_{\tau},
\end{CD}
\end{equation}
in which both horizontal maps are isomorphisms. By \eqref{times}, the right vertical map is an isomorphism. Commutativity of \eqref{extension} therefore implies that $\mu_{\tau_1,A}^{\Gamma_1}$
is an isomorphism. Since $A$ is an arbitrary $\Gamma_1$-$C^{*}$-algebra, $\Gamma_1$ satisfies the $\tau$-Baum--Connes conjecture with coefficients.
\end{proof}

The proof of Theorem~\ref{th 3.1} also yields the following fixed-coefficient version, which we use in Section~\ref{s5} to construct examples and counterexamples.
\begin{corollary}\label{cor 3.12}
Let
\begin{equation}
1\rightarrow\Gamma_{0}\rightarrow\Gamma_{1}\rightarrow\Gamma_{2}\rightarrow 1
\end{equation}
be an exact sequence of countable discrete groups, and let $A$ be a $\Gamma_1$-$C^{*}$-algebra, regarded as a $\Gamma_{0}$-$C^{*}$-algebra by restriction. Equip $B=A\otimes C_0(\Gamma_2)$ with the diagonal $\Gamma_1\times\Gamma_2$-action defined in Step~2 of the proof of Theorem~\ref{th 3.1}, and equip $D=B\rtimesr\Gamma_1$ with the residual $\Gamma_2$-action.  Assume that $\Gamma_0$ satisfies the $\tau$-Baum--Connes conjecture with coefficients in $A$ and that $\Gamma_2$ satisfies the $\tau$-Baum--Connes conjecture with coefficients in $D$. Then $\Gamma_1$ satisfies the $\tau$-Baum--Connes conjecture with coefficients in $A$.
\end{corollary}

\begin{proof}
By Step~1 of the proof of Theorem~\ref{th 3.1}, the hypothesis on $\Gamma_0$ implies that $\mu_{\tau_1,B}^{\Gamma_1}$ is an isomorphism. As in Step~2, Proposition~\ref{prop:partial} applied to $B$ gives the isomorphism in \eqref{vertical} after passage to the proper models. The hypothesis on $\Gamma_2$ with coefficients in $D$ gives the isomorphism in \eqref{horizontal} by Lemma~\ref{lem:comparison}. By \eqref{eq:factorization}, their composition identifies with $\mu_{\tau,B}^{\Gamma_1\times\Gamma_2}$. Step~3 then gives the desired isomorphism $\mu_{\tau_1,A}^{\Gamma_1}$.
\end{proof}

\section{Permanence properties of the $\tau$-Baum--Connes conjecture}\label{s4}
In this section, we show that the class of countable discrete groups satisfying the $\tau$-Baum--Connes conjecture with coefficients is closed under taking subgroups, finite direct products, countable increasing unions, restricted wreath products, and countable free products. We also prove that if two groups are commensurable, then one satisfies the conjecture if and only if the other does.

Following \cite{NP25}, we recall the notion of a restricted wreath product, including the special case $G\wr F$ when $F$ is finite.
\begin{definition}[\cite{NP25}]
Let $G$ and $H$ be countable discrete groups, and let $\Omega$ be a countable $H$-set. The \emph{restricted wreath product} of $G$ by $H$ is defined as
\begin{equation*}
G\wr_{\Omega}H:=\left(\bigoplus_{\omega\in\Omega}G\right)\rtimes H,
\end{equation*}
where $\bigoplus_{\omega\in\Omega}G$ consists of the finitely supported tuples in $\prod_{\omega\in\Omega}G$, and $H$ permutes the coordinates according to its action on $\Omega$.
\end{definition}
In particular,  when a finite group $F$ acts on itself by left translation, the \emph{finite wreath product} of $G$ by $F$ is given by
\begin{equation*}
G\wr F:=G^{F}\rtimes F, \qquad G^{F}=\prod_{t\in F}G.
\end{equation*}

For use in later proofs, we record the compatibility of the $\tau$-Baum--Connes assembly map with induction.
\begin{lemma}[$\tau$-compatible induction]\label{lem:tau-induction}
Let $H$ be a subgroup of a countable discrete group $G$, and let $A$ be a separable $H$-$C^*$-algebra. Put $B=\Ind_H^G A$. Then the following diagram commutes, and both vertical maps are isomorphisms:
\begin{equation}\label{eq: tau-compatible}
\begin{CD}
KK_{*,\R}^{H}(\underline{E}H;A)_{\tau_H}@>{\mu^H_{\tau_H,A}}>>K_{*,\R}(A\rtimesr H)_{\tau_H}\\
@V{\lambda^\tau}V{\cong}V@V{\nu_*^\tau}V{\cong}V\\
KK_{*,\R}^{G}(\underline{E}G;B)_{\tau_G}@>{\mu^G_{\tau_G,B}}>>K_{*,\R}(B\rtimesr G)_{\tau_G}.
\end{CD}
\end{equation}
\end{lemma}

\begin{proof}
By \cite[Theorem~2.2 and Proposition~2.3]{CE01}, we have the following commutative diagram:
\begin{equation}\label{eq2}
\begin{CD}
KK_{*}^{H}(\underline{E}H;A)@>{\mu_{H,A}}>>K_{*}(A\rtimesr H)\\
@V{\Ind_{H}^{G}}V{\cong}V@V{\nu_*}V{\cong}V\\
KK_{*}^{G}(\underline{E}G;B)@>{\mu_{G,B}}>>K_{*}(B\rtimesr G).
\end{CD}
\end{equation}
Here the left vertical map is the induction isomorphism, and the right vertical map is induced by the canonical Morita equivalence between $B\rtimesr G$ and $A\rtimesr H$. By the separable reduction above, diagram \eqref{eq2} also holds with coefficients in $A\otimes\NN$ for each $\mathrm{II}_1$-factor $\NN$ with trivial action.  Using the natural identifications
\begin{equation*}
\Ind_H^G(A\otimes\NN)\cong B\otimes\NN,\qquad
(C\otimes\NN)\rtimes_r L\cong (C\rtimes_r L)\otimes\NN
\end{equation*}
for $(L,C)=(H,A)$ or $(G,B)$ in the second formula, we pass to the inductive limit over $\NN$ as in \cite[\S\S2.2 and 3.3.2]{AAS20} and obtain the following commutative diagram with real coefficients:
\begin{equation}\label{eq:real-induction}
\begin{CD}
KK^H_{*,\R}(\underline{E}H;A)@>{\mu^H_{\R,A}}>>K_{*,\R}(A\rtimesr H)\\
@V{\lambda}V{\cong}V@V{\nu_*}V{\cong}V\\
KK^G_{*,\R}(\underline{E}G;B)@>{\mu^G_{\R,B}}>>K_{*,\R}(B\rtimesr G).
\end{CD}
\end{equation}
We write $\lambda$ for the induction isomorphism with real coefficients, and retain the notation $\nu_*$ on the analytic side. It remains to show that these two isomorphisms are compatible with the respective $\tau$-projections.

On the topological side, since $\Res_H^G[\tau_G]=[\tau_H]$, the projection formula for induction \cite[\S3.2]{MN06} gives
\begin{equation*}
  \lambda(x\boxtimes[\tau_H])=\lambda\bigl(x\boxtimes\Res_H^G[\tau_G]\bigr)=\lambda(x)\boxtimes[\tau_G].
\end{equation*}

On the analytic side, by Green's imprimitivity theorem in the form of \cite[Theorem~5.4]{Kra21}, the canonical Morita equivalence is represented by the full corner embedding $j:A\rtimesr H\hookrightarrow B\rtimesr G$. Hence $\nu_*=j_*$.

We show that $j_{*}$ is compatible with the $\tau_{H}$-projection and the $\tau_{G}$-projection. Choose a trace-preserving embedding $\varphi: C_{r}^{*}G\to\mathcal N$ into a $\II_1$-factor, and put $U_{g}=\varphi(\lambda_g)$. By \cite[Definition~3.2 and the proof of Proposition~3.3]{AAS20}, the reduced descent class $J_r^G(1_B\boxtimes[\tau_G])$ is represented by $\Theta_G=(\mathrm{id}\otimes\varphi)\circ\Delta_r^B$. Since $\varphi_H:=\varphi|_{C_r^*H}$ preserves the canonical trace on $C_r^*H$, the same formula shows that $J_r^H(1_A\boxtimes[\tau_H])$ is represented by $\Theta_H=(\mathrm{id}\otimes\varphi_H)\circ\Delta_r^A$. Writing $v_g$ and $u_h$ for the canonical group unitaries in the respective multiplier algebras, we obtain
\begin{equation*}
\Theta_G(bv_g)=bv_g\otimes U_g,
\qquad
\Theta_H(au_h)=au_h\otimes U_h.
\end{equation*}
For $a\in A$ and $h\in H$, we have $j(au_h)\in Bv_h$. Hence
\begin{equation*}
\Theta_G(j(au_h))=j(au_h)\otimes U_h=(j\otimes\mathrm{id}_{\mathcal N})(\Theta_H(au_h)).
\end{equation*}
By density, $\Theta_G\circ j=(j\otimes\mathrm{id}_{\mathcal N})\circ\Theta_H$. Put $q_G=[\Theta_G]_{\mathbb R}$ and $q_H=[\Theta_H]_{\mathbb R}$. Taking classes in $KK_{\mathbb R}$ gives $[j]\otimes q_G=q_H\otimes[j]$. Thus, by associativity of the
Kasparov product,
\begin{equation*}
j_*(y\otimes q_H)=j_*(y)\otimes q_G, \qquad y\in K_{*,\mathbb R}(A\rtimes_r H).
\end{equation*}
Hence $\nu_*=j_*$ is compatible with the analytic $\tau$-projections.

Restricting \eqref{eq:real-induction} to the corresponding $\tau$-parts therefore gives \eqref{eq: tau-compatible}, with both vertical maps still isomorphisms.
\end{proof}

Inspired by \cite[Theorem~4.3]{NP25}, we establish the following permanence properties of the $\tau$-Baum--Connes conjecture with coefficients.
\begin{theorem}[Permanence properties of the $\tau$-Baum--Connes conjecture]\label{th:inherit}
Let $\BC_{\tau}$ be the class of countable discrete groups satisfying the $\tau$-Baum--Connes conjecture with coefficients. Then the following statements hold.
\begin{enumerate}
\item If $H$ is a subgroup of $G$ and $G\in\BC_{\tau}$, then $H\in\BC_{\tau}$.
\item $G\in\BC_{\tau}$ if and only if $G\wr F\in\BC_{\tau}$ for every finite group $F$.
\item If $H$ is a subgroup of $G$ of finite index, then $G\in\BC_{\tau}$ if and only if $H\in\BC_{\tau}$.
\item If $G_{0}$ and $G_{1}$ are commensurable, then $G_{0}\in\BC_{\tau}$ if and only if $G_{1}\in\BC_{\tau}$.
\item If $G_{0}, G_{1}\in\BC_{\tau}$, then $G_{0}\times G_{1}\in\BC_{\tau}$.
\item If $G=\bigcup_{n\geq 1}G_{n}$, where $G_{n}\leq G_{n+1}$ and $G_{n}\in\BC_{\tau}$ for each integer $n\geq 1$, then $G\in\BC_{\tau}$.
\item If $G, H\in\BC_{\tau}$, then the restricted wreath product $G\wr_{\Omega}H\in\BC_{\tau}$  for every countable $H$-set $\Omega$.
\item If $\{G_{i}\}_{i\in I}$ is a countable family of groups such that $G_{i}\in\BC_{\tau}$ for all $i\in I$, then the free product $\mathop{*}_{i\in I}G_{i}\in\BC_{\tau}$.
\end{enumerate}
\end{theorem}

\begin{proof}
\begin{enumerate}
\item  Let $A$ be a separable $H$-$C^{*}$-algebra, and let $B=\Ind _{H}^{G} A$. By Lemma~\ref{lem:tau-induction}, we have the following commutative diagram:
\begin{equation}\label{eq: induction}
\begin{CD}
KK_{*,\R}^{H}(\underline{E}H; A)_{\tau_{H}}@>{\mu^{H}_{\tau_{H}, A}}>> K_{*, \R}(A\rtimesr H)_{\tau_{H}}\\
@V{\cong}VV@VV{\cong}V\\
KK_{*,\R}^{G}(\underline{E}G; B)_{\tau_{G}}@>>{\mu_{\tau_{G}, B}^{G}}> K_{*, \R}(B\rtimesr G)_{\tau_{G}}.
\end{CD}
\end{equation}
Since $G\in\BC_{\tau}$, the bottom horizontal map is an isomorphism. Note that the vertical maps are isomorphisms, so commutativity of diagram~\eqref{eq: induction} implies that $\mu^{H}_{\tau_{H}, A}$ is an isomorphism. Since $A$ is arbitrary, the separable reduction above yields $H\in\BC_{\tau}$.

\item To prove necessity, we assume that $G\in\BC_{\tau}$. Applying Theorem~\ref{th 3.1} inductively to the short exact sequence
\begin{equation*}
1\rightarrow G^{n-1}\rightarrow G^{n}\rightarrow G\rightarrow 1,\qquad n\geq 2,
\end{equation*}
we obtain $G^{n}\in\BC_{\tau}$ for each integer $n\geq 1$. Thus $G^{F}\in\BC_{\tau}$ for every finite group $F$. Since the finite group $F$ satisfies the Baum--Connes conjecture with coefficients by the Green--Julg theorem \cite{Gre82, Jul81}, it follows that $F\in\BC_{\tau}$ by Theorem~\ref{th:bc-to-tau}. Applying Theorem~\ref{th 3.1} to the short exact sequence
\begin{equation*}
1\rightarrow G^{F}\rightarrow G\wr F\rightarrow F\rightarrow 1
\end{equation*}
yields $G\wr F\in\BC_{\tau}$. Conversely, if $G\wr F\in\BC_{\tau}$ for every finite group $F$, then taking $F=\{e\}$ gives $G\cong G\wr \{e\}\in\BC_{\tau}$.

\item The forward implication follows from item (1). Conversely, we suppose that $H\in\BC_{\tau}$. Let
$N:=\bigcap_{g\in G}gHg^{-1}$, and let $\rho: G\rightarrow S(G/H)$ be the homomorphism given by $\rho(x)(gH)=xgH$. Then $N=\ker\rho$, which implies that $N\triangleleft G$ and
\begin{equation*}
[G: N]=|\rho(G)|\leq |S(G/H)|=[G: H]!<\infty.
\end{equation*}
Thus the quotient $G/N$ is finite and hence $G/N\in\BC_{\tau}$. Moreover, taking $g=e$ in the definition of $N$ gives $N\leq H$. Since $H\in\BC_{\tau}$, item~(1) implies that $N\in\BC_{\tau}$. Finally, applying Theorem~\ref{th 3.1} to the short exact sequence
\begin{equation*}
1\longrightarrow N\longrightarrow G\longrightarrow G/N\longrightarrow 1
\end{equation*}
yields $G\in\BC_{\tau}$.

\item Since $G_{0}$ and $G_{1}$ are commensurable, there exist subgroups $H_{0}\leq G_{0}$ and $H_{1}\leq G_{1}$ of finite index such that $H_{0}\cong H_{1}$. The assertion follows from item~(3).

\item Since $G_{0}, G_{1}\in\BC_{\tau}$, applying Theorem~\ref{th 3.1} to the short exact sequence
\begin{equation*}
1\longrightarrow G_{0}\longrightarrow G_{0}\times G_{1}\longrightarrow G_{1}\longrightarrow 1
\end{equation*}
yields $G_{0}\times G_{1}\in\BC_{\tau}$.

\item Let $A$ be a $G$-$C^{*}$-algebra, regarded as a $G_n$-$C^{*}$-algebra by restriction for each $n$. Since each $G_n$ is open in $G$, it follows from \cite[Theorems~4.1 and~5.1 and Lemma~6.2]{BMP03} that $\mu_{G,A}=\ilim_n\mu_{G_n,A}$. We apply this identity to $A\otimes\NN$ for each $\II_1$-factor $\NN$ with trivial $G$-action. Interchanging the direct limits over $\NN$ and $n$, we obtain
\begin{equation}\label{eq:continuity}
\begin{aligned}
\ilim_{n}KK^{G_{n}}_{*, \R}(\underline{E}G_{n}; A)&\cong KK^{G}_{*, \R}(\underline{E}G; A), \\
\ilim_{n}K_{*, \R}(A\rtimesr G_{n})&\cong K_{*, \R}(A\rtimesr G).
\end{aligned}
\end{equation}
Under the above identifications, we have
\begin{equation*}
\mu_{\R, A}^{G}=\ilim_{n}\mu_{\R, A}^{G_{n}}.
\end{equation*}

It suffices to verify that these identifications preserve the $\tau$-parts. Let
\begin{equation*}
\alpha_{n}: KK^{G_{n}}_{*, \R}(\underline{E}G_{n}; A)\rightarrow KK^{G_{n+1}}_{*, \R}(\underline{E}G_{n+1}; A)
\end{equation*}
be the topological connecting map. By the construction of the connecting map in \cite[\S5 and the proof of Lemma~6.1]{BMP03}, $\alpha_n$ is compatible with right Kasparov products under restriction. Since $\Res_{G_n}^{G_{n+1}}[\tau_{G_{n+1}}]=[\tau_{G_n}]$, we obtain
\begin{equation*}
\alpha_{n}(x\boxtimes[\tau_{G_{n}}])=\alpha_{n}(x)\boxtimes[\tau_{G_{n+1}}].
\end{equation*}
On the analytic side of the Baum--Connes assembly map with real coefficients, let $\iota_{n}: A\rtimesr G_{n}\rightarrow A\rtimesr G_{n+1}$ be the canonical inclusion and put
\begin{equation*}
p_{n}=J_{r}^{G_{n}}(1_{A}\boxtimes [\tau_{G_{n}}])\in KK_{0, \R}(A\rtimesr G_{n}, A\rtimesr G_{n}).
\end{equation*}
Computing on generators as in the proof of Lemma~\ref{lem:tau-induction}, with $\iota_n$ in place of the corner inclusion $j$, we obtain
\begin{equation}\label{eq:rside}
p_{n}\otimes_{A\rtimesr G_{n}}[\iota_{n}]=[\iota_{n}]\otimes_{A\rtimesr G_{n+1}}p_{n+1}.
\end{equation}
The same arguments apply to the inclusions $G_{n}\hookrightarrow G$. Thus, under the identifications in \eqref{eq:continuity}, restricting the Baum--Connes assembly maps with real coefficients to their respective $\tau$-parts gives
\begin{equation*}
\mu_{\tau_{G}, A}^{G}=\ilim_{n}\mu_{\tau_{G_{n}}, A}^{G_{n}}.
\end{equation*}
Since $G_{n}\in\BC_{\tau}$, each map on the right-hand side is an isomorphism. Hence $\mu_{\tau_{G}, A}^{G}$ is an isomorphism. Since $A$ is arbitrary, we conclude that $G\in\BC_\tau$.

\item Let $(\Omega_{n})_{n\geq 1}$ be an increasing sequence of finite subsets of $\Omega$ such that $\Omega=\bigcup_{n\geq 1}\Omega_{n}$. Then
\begin{equation*}
\bigoplus_{\omega\in\Omega}G=\bigcup_{n\geq 1}\prod_{\omega\in\Omega_{n}}G,
\end{equation*}
where each tuple is extended by assigning the identity outside $\Omega_{n}$. By repeated application of item~(5), each finite product  $\prod_{\omega\in\Omega_{n}}G$ belongs to $\BC_{\tau}$. Since these subgroups form an increasing sequence, item~(6) implies that their union $\bigoplus_{\omega\in\Omega}G$ belongs to $\BC_{\tau}$. Since $H\in\BC_{\tau}$, applying Theorem~\ref{th 3.1} to the short exact sequence
\begin{equation*}
1\longrightarrow\bigoplus_{\omega\in\Omega}G\longrightarrow G\wr_{\Omega}H\longrightarrow H\rightarrow 1
\end{equation*}
yields $G\wr_{\Omega}H\in\BC_{\tau}$.

\item We first consider two groups $G_{0}, G_{1}\in\BC_{\tau}$. Let
\begin{equation*}
\rho: G_{0}\mathop{*}G_{1}\rightarrow G_{0}\times G_{1}
\end{equation*}
be the canonical surjection, and let $L=\ker\rho$. By \cite[proof of Lemma 3.21]{Ku09},  $L$ is free. Since $G_{0}\mathop{*}G_{1}$ is countable, so is $L$. As a countable free group, $L$ has the Haagerup property and hence satisfies the Baum--Connes conjecture with coefficients in every separable $L$-$C^{*}$-algebra by \cite[Theorem~9.1]{HK01}. By the separable reduction above, this holds for every $L$-$C^{*}$-algebra. Hence $L\in\BC_{\tau}$ by Theorem~\ref{th:bc-to-tau}. Since $G_{0}\times G_{1}\in\BC_{\tau}$ by item~(5), applying Theorem~\ref{th 3.1} to the short exact sequence
\begin{equation*}
1\longrightarrow L\longrightarrow G_{0}\mathop{*} G_{1}\longrightarrow G_{0}\times G_{1}\longrightarrow 1
\end{equation*}
yields $G_{0}\mathop{*}G_{1}\in\BC_{\tau}$.

If $I$ is finite, the assertion follows by induction on the number of factors. If  $I$ is countably infinite, say $I=\{i_{1}, i_{2},\ldots\}$, the assertion follows by applying item~(6) to the increasing union
\begin{equation*}
\mathop{*}_{i\in I}G_{i}=\bigcup_{n\geq 1}(G_{i_{1}}*\cdots*G_{i_{n}}).\qedhere
\end{equation*}
\end{enumerate}
\end{proof}

\begin{remark}
The class $\BC_{\tau}$ shares the following permanence properties with the classes of countable discrete groups satisfying the full Farrell--Jones conjecture, the Baum--Connes conjecture with coefficients, and the Baum--Connes conjecture with coefficients with finite wreath products: closure under subgroups, finite direct products, countable increasing unions, and countable free products (see \cite[Theorems~13.32 and~16.7(ii)]{Lu25}, \cite[Theorem~4.3]{NP25}, and Theorem~\ref{th:inherit}).
\end{remark}

\section{Examples and counterexamples for the $\tau$-Baum--Connes conjecture}\label{s5}
In this section, we present examples and counterexamples concerning the $\tau$-Baum--Connes conjecture. In Subsection~\ref{s5.1}, we apply Corollary~\ref{cor 3.12} and the induction isomorphism of
Lemma~\ref{lem:tau-induction} to construct examples that distinguish the $\tau$-Baum--Connes conjecture from the Baum--Connes conjecture for a fixed coefficient algebra. In Subsection~\ref{s5.2}, we use the noninjectivity result in \cite{OA26b} to obtain counterexamples to the $\tau$-Baum--Connes conjecture with trivial coefficients.

\subsection{Examples with fixed coefficients}\label{s5.1}
In this subsection, we give an affirmative answer to Question~\ref{q2} by constructing four families of examples in which the $\tau$-Baum--Connes conjecture holds for a fixed coefficient algebra while the Baum--Connes conjecture fails for the same coefficient algebra.

We first apply Corollary~\ref{cor 3.12} to show that the $\tau$-Baum--Connes conjecture holds for the group and the coefficient algebra in Meyer's counterexample \cite{Me25}.
\begin{example}\label{ex: meyer}
There exist a countable discrete group $G$, a separable $G$-$C^{*}$-algebra $A$, a prime $p$, and an action of $F=\mathbb Z/p\mathbb Z$ on $B=\mathcal O_2\otimes\mathcal K$ such that
the Baum--Connes assembly map $\mu_{G\times F, A\otimes B}$ is not an isomorphism, whereas the $\tau$-Baum--Connes assembly map $\mu_{\tau_{G\times F}, A\otimes B}^{G\times F}$ is an isomorphism. Here $G\times F$ acts on $A\otimes B$ by the product of the given actions. Moreover,
\begin{equation}\label{eq: zero}
KK^{G\times F}_{*, \R}(\underline{E}G\times\underline{E}F; A\otimes B)_{\tau_{G\times F}}=K_{*, \R}((A\otimes B)\rtimesr (G\times F))_{\tau_{G\times F}}=0.
\end{equation}
\end{example}

\begin{proof}
Let $G$, $F$, $A$, and the action of $F$ on $B$ be as in Meyer's construction \cite[p.~246]{Me25}. Meyer shows that the Baum--Connes assembly map $\mu_{G\times F, A\otimes B}$ is not an isomorphism. We now show that the $\tau$-Baum--Connes assembly map $\mu_{\tau_{G\times F}, A\otimes B}^{G\times F}$ is an isomorphism. Indeed, since $K_{*}(\mathcal O_2)=0$ and $\mathcal{O}_2$ satisfies the UCT, $\mathcal{O}_{2}$ is $KK$-contractible.  By stability of $KK$-theory, $B=\mathcal O_{2}\otimes\K$ is also $KK$-contractible. Restricting the product action to $G\times\{e_{F}\}$, we see that $G$ acts trivially on $B$. Equipping Kasparov cycles with the trivial $G$-action gives a homomorphism $KK(B,B)\to KK^G(B,B)$ that sends $1_B$ to $1_B$. Hence $1_B=0$ in $KK^G(B,B)$. Thus the exterior Kasparov product gives
\begin{equation*}
 1_{A\otimes B}=1_{A}\boxtimes 1_B=0 \quad\text{in }KK^{G}(A\otimes B, A\otimes B).
\end{equation*}
Therefore, $A\otimes B$ is $KK^G$-contractible, which implies that
\begin{equation*}
  KK_{*,\R}^{G}(\underline{E}G;A\otimes B)=0, \qquad K_{*,\R}((A\otimes B)\rtimesr G)=0.
\end{equation*}
In particular, the $\tau_{G}$-parts of the two groups above vanish, and thus $\mu_{\tau_{G}, A\otimes B}^{G}$ is an isomorphism. Since $F$ is finite, it satisfies the $\tau$-Baum--Connes conjecture with coefficients by the Green--Julg theorem \cite{Gre82, Jul81} and Theorem~\ref{th:bc-to-tau}. Therefore, applying Corollary~\ref{cor 3.12} to the exact sequence
\begin{equation*}
1\longrightarrow G\longrightarrow G\times F\longrightarrow F \longrightarrow 1,
\end{equation*}
we conclude that $\mu_{\tau_{G\times F}, A\otimes B}^{G\times F}$ is an isomorphism.

It remains to show that the domain and codomain of $\mu_{\tau_{G\times F}, A\otimes B}^{G\times F}$ both vanish. To this end, it suffices to show that
\begin{equation*}
1_{A\otimes B}\boxtimes [\tau_{G\times F}]=0\quad\text{in } KK_{0, \R}^{G\times F}(A\otimes B, A\otimes B).
\end{equation*}
Indeed, the topological and analytic $\tau_{G\times F}$-projections are given by right Kasparov product with this class and with its reduced descent class, respectively.

Identify $G$ with $G\times\{e_{F}\}$ and set $X=(G\times F)/G$. Then $X\cong F$, and thus $|X|=p$. We first claim that $C(X)\otimes (A\otimes B)$ is $KK^{G\times F}$-contractible. By \cite[Eq.~(17)]{MN06}, there is a $G\times F$-equivariant isomorphism
\begin{equation*}
C(X)\otimes (A\otimes B)\cong\Ind_{G}^{G\times F}\bigl(\Res_{G}^{G\times F}(A\otimes B)\bigr),
\end{equation*}
where the left-hand side is equipped with the diagonal $G\times F$-action. Since $\Res_{G}^{G\times F}(A\otimes B)$ is $KK^{G}$-contractible, functoriality of induction and the preceding isomorphism imply that $C(X)\otimes (A\otimes B)$ is $KK^{G\times F}$-contractible.

Let $\pi$ be the permutation representation of $G\times F$ on $\ell^2(X)$ induced by left translation, and denote its class by $[\pi]\in KK^{G\times F}_0(\C,\C)$. We next claim that $1_{A\otimes B}\boxtimes[\pi]=0$. To see this, let $\delta: A\otimes B\rightarrow C(X)\otimes (A\otimes B)$ be the inclusion given by $\delta(c)=1_{X}\otimes c$, and let $E=\ell^{2}(X)\otimes(A\otimes B)$ be the Hilbert $A\otimes B$-module equipped with the diagonal $G\times F$-action. Let $m$ denote the left action of $C(X)\otimes(A\otimes B)$ on $E$ given by pointwise multiplication:
\begin{equation*}
(m(f)\xi)(x)=f(x)\xi(x),\qquad f\in C(X, A\otimes B),\ \xi\in E,\ x\in X.
\end{equation*}
Since $|X|=p$, each $m(f)$ is a diagonal matrix in $M_{p}(A\otimes B)\cong\K(E)$. Thus $(E, m, 0)$ is an equivariant Kasparov cycle. For $c\in A\otimes B$, the function $\delta(c)$ is constant with value $c$, so
\begin{equation*}
 \bigl((m\circ\delta)(c)\xi\bigr)(x)=c\,\xi(x), \qquad \xi\in E,\ x\in X.
\end{equation*}
Thus $c$ acts by left multiplication on each coordinate, and the pullback cycle $(E, m\circ\delta, 0)$ represents $1_{A\otimes B}\boxtimes [\pi]$. Hence
\begin{equation}\label{eq:permutation-class}
\begin{aligned}
1_{A\otimes B}\boxtimes[\pi]&=[E, m\circ\delta, 0]\\
&=[\delta]\otimes_{C(X)\otimes(A\otimes B)}[E, m, 0]\\
&=[\delta]\otimes_{C(X)\otimes (A\otimes B)}(1_{C(X)\otimes (A\otimes B)}\otimes_{C(X)\otimes(A\otimes B)}[E, m, 0])\\
&=0,
\end{aligned}
\end{equation}
where the last equality follows from the first claim. In particular, $1_{A\otimes B}\boxtimes[\pi]$ also vanishes after passing to real coefficients.

Finally, we use trace absorption to deduce from the second claim that $1_{A\otimes B}\boxtimes[\tau_{G\times F}]=0$. Indeed, since $\dim\pi=p$, applying the trace absorption formula in \cite[Remark~2.5(iv)]{AAS20} to the normalized character of $\pi$ gives
 \begin{equation*}
[\pi]\otimes[\tau_{G\times F}]=p[\tau_{G\times F}].
\end{equation*}
Taking the exterior product with $1_{A\otimes B}$ and using equation~\eqref{eq:permutation-class}, we obtain
\begin{equation*}
p\bigl(1_{A\otimes B}\boxtimes[\tau_{G\times F}]\bigr)=0.
\end{equation*}
Dividing by $p$ yields $1_{A\otimes B}\boxtimes [\tau_{G\times F}]=0$, as required.
\end{proof}

Combining Example~\ref{ex: meyer} with the induction isomorphism of Lemma~\ref{lem:tau-induction}, we obtain the following examples.
\begin{corollary}\label{cor: families}
Let $G$, $F$, $A$, and $B$ be as in Example~\ref{ex: meyer}, and let $(L, D)$ be any of the following pairs. Then the $\tau$-Baum--Connes conjecture holds for $L$ with coefficients in $D$, while the Baum--Connes conjecture fails for $L$ with the same coefficients:
\begin{enumerate}
\item \emph{Direct products.} Let $S$ be a countable discrete group, and let
\begin{equation*}
L=G\times F\times S,\qquad D=C_{0}(S, A\otimes B),
\end{equation*}
where $G\times F$ acts pointwise through its product action on $A\otimes B$ and $S$ acts by left translation.
\item \emph{Group extensions.} Let
\begin{equation*}
1\longrightarrow G\times F\longrightarrow L\longrightarrow S\longrightarrow 1
\end{equation*}
be a short exact sequence of countable discrete groups. Put $D=\Ind_{G\times F}^{L}(A\otimes B)$.
\item \emph{Free products.} Let $S$ be a countable discrete group, and let
\begin{equation*}
L=(G\times F)*S,\qquad D=\Ind_{G\times F}^{L}(A\otimes B).
\end{equation*}
\item \emph{Finite wreath products.} Let $\iota:G\times F\hookrightarrow G\wr F$ be the embedding given by
\begin{equation*}
\iota(g,s)=\bigl((g)_{t\in F},s\bigr),\qquad g\in G,\ s\in F,
\end{equation*}
where $(g)_{t\in F}$ is the constant tuple with value $g$. Let
\begin{equation*}
L=G\wr F,\qquad D=\Ind_{G\times F}^{L}(A\otimes B),
\end{equation*}
where the action of $\iota(G\times F)$ on $A\otimes B$ is given by $\iota(g,s)\cdot(a\otimes b)=(g\cdot a)\otimes(s\cdot b)$ for $a\in A$ and $b\in B$.
\end{enumerate}
\end{corollary}

\begin{proof}
\begin{enumerate}
\item We first identify $G\times F$ with $G\times F\times\{e_S\}$ in $L$. By the definition of the induced algebra \cite[p.~135]{CE01}, restriction to $\{(e_G,e_F)\}\times S$ gives an $L$-equivariant
isomorphism
\begin{equation*}
\Ind_{G\times F}^{L}(A\otimes B)\cong C_0(S,A\otimes B)=D.
\end{equation*}
By \cite[Theorem~2.2 and Proposition~2.3]{CE01}, we have the following commutative diagram:
\begin{equation}\label{eq:ordinary-induction}
\begin{CD}
KK_{*}^{G\times F}(\underline{E}(G\times F); A\otimes B)@>{\mu_{G\times F, A\otimes B}}>>K_{*}((A\otimes B)\rtimesr (G\times F))\\
@V{\cong}VV@VV{\cong}V\\
KK_{*}^{L}(\underline{E}L; D)@>{\mu_{L, D}}>>K_{*}(D\rtimesr L).
\end{CD}
\end{equation}
By Example~\ref{ex: meyer}, $\mu_{G\times F, A\otimes B}$ is not an isomorphism. Since \eqref{eq:ordinary-induction} commutes and both vertical maps are isomorphisms, $\mu_{L,D}$ is not an isomorphism. By Lemma~\ref{lem:tau-induction}, we have the commutative diagram:
\begin{equation}
\makebox[\linewidth][r]{%
\adjustbox{max width=0.96\linewidth}{%
  $\displaystyle
  \begin{CD}
  KK_{*,\R}^{G\times F}(\underline{E}(G\times F);A\otimes B)_{\tau_{G\times F}}
    @>{\mu^{G\times F}_{\tau_{G\times F},A\otimes B}}>>
  K_{*,\R}((A\otimes B)\rtimesr(G\times F))_{\tau_{G\times F}}\\
  @VV{\cong}V @VV{\cong}V\\
  KK_{*,\R}^{L}(\underline{E}L;D)_{\tau_L}
    @>{\mu^L_{\tau_L,D}}>>
  K_{*,\R}(D\rtimesr L)_{\tau_L}.
  \end{CD}$%
}%
}
\end{equation}
By Example~\ref{ex: meyer}, $\mu^{G\times F}_{\tau_{G\times F}, A\otimes B}$ is an isomorphism, and thus $\mu^{L}_{\tau_{L}, D}$ is an isomorphism.

\item Let $i: G\times F\hookrightarrow L$ denote the embedding in the given short exact sequence. We identify $G\times F$ with the subgroup $i(G\times F)$ of $L$. By \cite[Theorem~2.2 and Proposition~2.3]{CE01} and Example~\ref{ex: meyer}, we deduce that $\mu_{L,D}$ is not an isomorphism. Moreover, Lemma~\ref{lem:tau-induction} and Example~\ref{ex: meyer} imply that $\mu^{L}_{\tau_{L},D}$ is an isomorphism.

\item Let $i_{1}: G\times F\hookrightarrow L$ be the canonical inclusion of the first free factor. We identify $G\times F$ with the subgroup $i_{1}(G\times F)$ of $L$. The assertion then follows as in the proof
of item~(2).
\item Since $F$ fixes every constant tuple in $G^F$, we have
\begin{equation*}
  \iota(g,s)\iota(g',s')=\bigl((gg')_{t\in F},ss'\bigr)=\iota(gg',ss').
\end{equation*}
Thus $\iota$ is a homomorphism. If $\iota(g,s)$ is the identity in $G\wr F$, then $s=e_F$ and $(g)_{t\in F}=(e_G)_{t\in F}$, so $g=e_G$. Hence $\iota$ is injective. We identify $G\times F$ with the subgroup $\iota(G\times F)$ of $L=G\wr F$. The assertion then follows as in the proof of item~(2).
\end{enumerate}
\end{proof}

We next show that the distinction between the two conjectures exhibited in Example~\ref{ex: meyer} can also occur for a pointwise outer action on a stable Kirchberg algebra, even when the $\tau$-Baum--Connes assembly map has nonzero codomain.
\begin{proposition}
Let $G$, $F$, $A$, and $B$ be as in Example~\ref{ex: meyer}, with $A$ chosen to be a separable commutative $G$-algebra for which the Baum--Connes conjecture with coefficients in $A$ fails, as in \cite[Section~7]{HLS02}. Then there exist a stable Kirchberg algebra $D$ and a pointwise outer action of $G\times F$ on $D$ such that $\mu_{\tau_{G\times F}, D}^{G\times F}$ is an isomorphism and $\mu_{G\times F, D}$ is not an isomorphism. Moreover,
\begin{equation}\label{eq: K}
K_{0, \R}(D\rtimesr (G\times F))_{\tau_{G\times F}}\cong\R,\qquad K_{1, \R}(D\rtimesr (G\times F))_{\tau_{G\times F}}=0.
\end{equation}
\end{proposition}

\begin{proof}
Let $E=(A\otimes B)\oplus C_{0}(G\times F)$, where $G\times F$ acts on $C_{0}(G\times F)$ by left translation. By additivity, $\mu_{G\times F, E}$ is not an isomorphism, since $\mu_{G\times F,A\otimes B}$ is not an isomorphism. By \eqref{eq: zero}, both the domain and the codomain of $\mu^{G\times F}_{\tau_{G\times F},A\otimes B}$ are zero. For the second summand, we apply Lemma~\ref{lem:tau-induction} to the inclusion $\{e\}\hookrightarrow G\times F$ with coefficient algebra $\C$. Since $\Ind_{\{e\}}^{G\times F}\C=C_0(G\times F)$ and $[\tau_{\{e\}}]=1$, we obtain the following commutative diagram:
\begin{equation*}
  \adjustbox{max width=\linewidth}{$\displaystyle
  \begin{CD}
  K_{*,\R}(\C)
    @>{\mathrm{id}}>>K_{*,\R}(\C)\\
  @V{\cong}VV @VV{\cong}V\\
  KK_{*,\R}^{G\times F}(\underline{E}(G\times F);C_0(G\times F))_{\tau_{G\times F}}
    @>{\mu^{G\times F}_{\tau_{G\times F},C_0(G\times F)}}>>
  K_{*,\R}\bigl(C_0(G\times F)\rtimesr(G\times F)\bigr)_{\tau_{G\times F}}.
  \end{CD}
  $}
\end{equation*}
Thus the bottom horizontal arrow is an isomorphism. Since $K_{0,\R}(\C)\cong\R$ and $K_{1,\R}(\C)=0$, it follows by additivity that $\mu^{G\times F}_{\tau_{G\times F},E}$ is an isomorphism and
\begin{equation*}
  K_{0,\R}(E\rtimesr(G\times F))_{\tau_{G\times F}}\cong\R,
  \qquad
  K_{1,\R}(E\rtimesr(G\times F))_{\tau_{G\times F}}=0.
\end{equation*}

Both $A$ and $B$ are separable and nuclear, since $A$ is separable and commutative and $B=\mathcal O_2\otimes\K$. The algebra $C_0(G\times F)$ is commutative and separable, so $E$ is also separable and nuclear. By \cite[Theorem~2.1]{Me21}, there exists a stable Kirchberg algebra $D$ with a pointwise outer action of $G\times F$ such that $D$ is
$KK^{G\times F}$-equivalent to $E$.

Let $x\in KK^{G\times F}(E,D)$ be an invertible class implementing this equivalence. By naturality of the Baum--Connes assembly map with respect to Kasparov products, the following diagram commutes:
\begin{equation*}
\begin{CD}
  KK_*^{G\times F}(\underline{E}(G\times F);E)
    @>{\mu_{G\times F,E}}>>
  K_*(E\rtimesr(G\times F))\\
  @V{-\otimes_E x}VV
    @VV{-\otimes J_r^{G\times F}(x)}V\\
  KK_*^{G\times F}(\underline{E}(G\times F);D)
    @>{\mu_{G\times F,D}}>>
  K_*(D\rtimesr(G\times F)).
\end{CD}
\end{equation*}
Both vertical maps are isomorphisms, since $x$ is invertible and the reduced descent map preserves Kasparov products. Hence $\mu_{G\times F,D}$ is not an isomorphism, since $\mu_{G\times F,E}$ is not an isomorphism.

After passage to real coefficients, the vertical isomorphisms commute with the action of $[\tau_{G\times F}]$. Restricting the diagram to the $\tau_{G\times F}$-parts therefore shows that $\mu^{G\times F}_{\tau_{G\times F},D}$ is an isomorphism and gives \eqref{eq: K}.
\end{proof}

We use Meyer's construction \cite{Me25} to show that a failure of rational surjectivity for $G$ with trivial coefficients gives rise to a failure of surjectivity for $G\times(\Z/2\Z)$ with coefficients in the stabilized Cuntz algebra $\mathcal O_2\otimes\K$.
\begin{proposition}\label{prop:rational-nonsurjectivity}
Let $G$ be a countable discrete group such that
\begin{equation*}
\mu_{G, \C}\otimes\mathrm{id}_{\Q}\colon KK_{*}^{G}(\underline{E}G; \C)\otimes\Q\rightarrow K_{*}(C_{r}^{*}(G))\otimes\Q
\end{equation*}
is not surjective. Then there is an action of $F=\Z/2\Z$ on $B=\mathcal O_{2}\otimes\K$ with the following property: for the action of $G\times F$ on $B$ through the second coordinate, the $\tau$-Baum--Connes assembly map $\mu_{\tau_{G\times F}, B}^{G\times F}$ is an isomorphism with zero domain and codomain, whereas the Baum--Connes assembly map $\mu_{G\times F, B}$ is not surjective.
\end{proposition}

\begin{proof}
By \cite[Theorem~7.23]{Me21} with $p=2$, we may choose an action of $F=\Z/2\Z$ on $B=\mathcal O_2\otimes\K$ such that $B\rtimesr F$ belongs to the bootstrap class and
\begin{equation}\label{eq:K-BF}
  K_0(B\rtimesr F)\cong\Z[1/2],\qquad K_1(B\rtimesr F)=0.
\end{equation}
The proof of \eqref{eq: zero} in Example~\ref{ex: meyer} uses only the $KK^G$-contractibility of the restricted coefficient algebra and the finiteness of $F$. Here $G$ acts trivially on the $KK$-contractible algebra $B$, so the same argument shows that $\mu^{G\times F}_{\tau_{G\times F},B}$ has zero domain and codomain. In particular, it is an isomorphism.

It remains to show that $\mu_{G\times F, B}$ is not surjective. Suppose for contradiction that it is surjective. Taking $X$ to be a point in \cite[Proposition~4.6]{MN06}, we obtain a Dirac morphism $D\in KK^{G}(P,\C)$ for $G$. Since $F$ is finite, the identity class $1_{\C}\in KK^{F}(\C,\C)$ is a Dirac morphism for $F$. By \cite[Section~10.4, p.~251]{MN06}, the exterior product $D\boxtimes 1_{\C}\in KK^{G\times F}(P,\C)$ is a Dirac morphism for $G\times F$, where $F$ acts trivially on $P$. Since $G$ acts trivially on $B$, it follows from \cite[Theorem~5.2 and Section~10.4]{MN06} that $\mu_{G\times F,B}$ is identified with the map
\begin{equation*}
  K_*\bigl((P\rtimesr G)\otimes(B\rtimesr F)\bigr)
\xrightarrow{\,(J_r^G(D)\boxtimes 1_{B\rtimesr F})_*\,}
  K_*\bigl(C_r^*(G)\otimes(B\rtimesr F)\bigr).
\end{equation*}
Since $B\rtimesr F$ belongs to the bootstrap class and $\Z[1/2]$ is flat over $\Z$, the K\"unneth formula and \eqref{eq:K-BF} give natural isomorphisms
\begin{align*}
  K_*(P\rtimesr G)\otimes_{\Z}\Z[1/2]
  &\cong K_*\bigl((P\rtimesr G)\otimes(B\rtimesr F)\bigr),\\
  K_*(C_r^*(G))\otimes_{\Z}\Z[1/2]
  &\cong K_*\bigl(C_r^*(G)\otimes(B\rtimesr F)\bigr).
\end{align*}
Under these isomorphisms, the Baum--Connes assembly map $\mu_{G\times F,B}$ corresponds to $\mu_{G,\C}\otimes\id_{\Z[1/2]}$, which is therefore surjective. Since $\Z[1/2]\otimes_{\Z}\Q\cong\Q$, tensoring with $\Q$ shows that $\mu_{G,\C}\otimes\Q$ is surjective, contrary to the assumption on $G$.
\end{proof}

The irrational-trace construction in \cite[Theorems~1.1 and~1.2]{OA26a} gives a group for which the Baum--Connes assembly map with trivial coefficients is not rationally surjective. Proposition~\ref{prop:rational-nonsurjectivity} therefore gives the following example.
\begin{example}\label{ex:irrational-trace}
Let $G_{\mathrm{sur}}$ be the group in \cite[Theorem~1.1]{OA26a}, and let $F=\Z/2\Z$. There is an action of $F$ on $B=\mathcal O_2\otimes\K$ with the following property: for the action of $G_{\mathrm{sur}}\times F$ on $B$ through the second coordinate, the $\tau$-Baum--Connes assembly map $\mu_{\tau_{G_{\mathrm{sur}}\times F}, B}^{G_{\mathrm{sur}}\times F}$ is an isomorphism with zero domain and codomain, whereas the Baum--Connes assembly map $\mu_{G_{\mathrm{sur}}\times F, B}$ is not surjective.
\end{example}

\begin{remark}
Example~\ref{ex:irrational-trace} refines Example~\ref{ex: meyer} by showing that the Baum--Connes assembly map for $G_{\mathrm{sur}}\times\Z/2\Z$ with coefficients in $\mathcal O_2\otimes\K$ itself is not surjective.
\end{remark}

\subsection{Counterexamples with trivial coefficients}\label{s5.2}
In this subsection, we provide counterexamples to the $\tau$-Baum--Connes conjecture with trivial coefficients. We first show that the $\tau$-Baum--Connes assembly map with trivial coefficients is not injective for the finitely generated torsion-free group $G_{\mathrm{inj}}$ constructed in \cite[Theorem~1.1]{OA26b}. We then apply Corollary~\ref{cor 3.12} to deduce that the conjecture
also fails for each term of the derived series of $G_{\mathrm{inj}}$.

By \cite[Theorem~1.1]{OA26b}, the reduced Mishchenko--Kasparov assembly map for $G_{\mathrm{inj}}$ is not rationally injective. Applying Theorem~\ref{th:Mishchenko}, we obtain our first counterexample to the $\tau$-Baum--Connes conjecture with trivial coefficients.
\begin{proposition}\label{prop:counterexample}
Let $G_{\mathrm{inj}}$ be as in \cite[Theorem~1.1]{OA26b}. Then the $\tau$-Baum--Connes assembly map $\mu^{G_{\mathrm{inj}}}_{\tau_{G_{\mathrm{inj}}},\C}$ is not injective in degree zero.
\end{proposition}

\begin{proof}
By \cite[Theorem~1.1]{OA26b}, there exists a class $h\in K_0(BG_{\mathrm{inj}})$ of infinite order such that $\mu_{G_{\mathrm{inj}},\C}(h)=0$. Since $G_{\mathrm{inj}}$ is torsion-free, $\mu_{G_{\mathrm{inj}},\C}$ coincides with the reduced Mishchenko--Kasparov assembly map $\mutilde^{G_{\mathrm{inj}}}$. Hence
\begin{equation*}
h\otimes 1\neq 0\quad\text{in } K_0(BG_{\mathrm{inj}})\otimes_{\Z}\Q \text{ and } \bigl(\mutilde^{G_{\mathrm{inj}}}\otimes\mathrm{id}_{\Q}\bigr)(h\otimes 1)=0.
\end{equation*}
Thus $\mutilde^{G_{\mathrm{inj}}}$ is not rationally injective in degree zero. By the contrapositive of Theorem~\ref{th:Mishchenko} in degree zero, we conclude that the $\tau$-Baum--Connes assembly map $\mu^{G_{\mathrm{inj}}}_{\tau_{G_{\mathrm{inj}}},\C}$ is not injective in degree zero.
\end{proof}

To obtain the counterexamples from the derived series of $G_{\mathrm{inj}}$, we first use Corollary~\ref{cor 3.12} to prove the following proposition.
\begin{proposition}\label{prop:counterexample2}
Let
\begin{equation*}
 1\longrightarrow N\longrightarrow \Gamma\longrightarrow H\longrightarrow 1
\end{equation*}
be a short exact sequence of countable discrete groups, and let $D=C_0(H)\rtimesr\Gamma$ with the residual $H$-action as in Corollary~\ref{cor 3.12}. Suppose that $H$ satisfies the $\tau$-Baum--Connes conjecture with coefficients in $D$. If $\Gamma$ does not satisfy the $\tau$-Baum--Connes conjecture
with trivial coefficients, then neither does $N$.
\end{proposition}

\begin{proof}
Suppose for contradiction that $N$ satisfies the $\tau$-Baum--Connes conjecture with trivial coefficients. Since $H$ satisfies the conjecture with coefficients in $D$, Corollary~\ref{cor 3.12} implies that $\Gamma$ satisfies the conjecture with trivial coefficients, a contradiction.
\end{proof}

We conclude this subsection by showing that the $\tau$-Baum--Connes conjecture with trivial coefficients fails for every term of the derived series of $G_{\mathrm{inj}}$.
\begin{corollary}\label{cor:derived-series}
Let $G_{\mathrm{inj}}$ be as in \cite[Theorem~1.1]{OA26b}, and define
its derived series by
\begin{equation*}
  G_{\mathrm{inj}}^{(0)}=G_{\mathrm{inj}}, \qquad G_{\mathrm{inj}}^{(n+1)} =[G_{\mathrm{inj}}^{(n)},G_{\mathrm{inj}}^{(n)}]\quad (n\geq 0).
\end{equation*}
Then for every integer $n\geq 0$, the countable discrete torsion-free group $G_{\mathrm{inj}}^{(n)}$ does not satisfy the $\tau$-Baum--Connes conjecture with trivial coefficients.
\end{corollary}

\begin{proof}
Each term of the derived series is countable, discrete, and torsion-free, since it is a subgroup of $G_{\mathrm{inj}}$. For $n=0$, the assertion follows from Proposition~\ref{prop:counterexample}. Suppose inductively that the assertion holds for $n$. The quotient $G_{\mathrm{inj}}^{(n)}/G_{\mathrm{inj}}^{(n+1)}$ is a discrete abelian group and hence is amenable. It satisfies the $\tau$-Baum--Connes conjecture with coefficients by \cite[Corollary~9.2]{HK01} and Theorem~\ref{th:bc-to-tau}. Applying Proposition~\ref{prop:counterexample2} to the exact sequence
\begin{equation*}
1\longrightarrow G_{\mathrm{inj}}^{(n+1)}\longrightarrow G_{\mathrm{inj}}^{(n)}\longrightarrow G_{\mathrm{inj}}^{(n)}/G_{\mathrm{inj}}^{(n+1)}\longrightarrow 1
\end{equation*}
gives the assertion for $n+1$.
\end{proof}

\begin{remark}
For $n\geq 1$, the proof of Corollary~\ref{cor:derived-series} does not determine whether the $\tau$-Baum--Connes assembly map for $G_{\mathrm{inj}}^{(n)}$ with trivial coefficients fails to be injective, surjective, or both. Nevertheless, each of these derived subgroups satisfies the classical Novikov conjecture, since every subgroup of $G_{\mathrm{inj}}$ does by \cite[Theorem~6.5(ii) and Remark~6.6]{LS26}.
\end{remark}

\section{An application to the Novikov conjecture}\label{s6}
In this section, we study a countable discrete group $G$ that is hyperbolic relative to a finite family of residually finite subgroups. We show that if each peripheral subgroup satisfies the $\tau$-Baum--Connes
conjecture with coefficients, then so does $G$. It then follows from Theorem~\ref{th:Mishchenko} that $G$ satisfies the Novikov conjecture. Recall that the Novikov conjecture for $G$ asserts that the higher signatures associated with classes in $H^*(BG;\Q)$ are invariant under orientation-preserving homotopy equivalences of closed oriented manifolds over $BG$.

Applying Theorem~\ref{th 3.1} to the extension arising from a sufficiently deep Dehn filling yields the following result.
\begin{theorem}\label{th 6.1}
Let $G$ be a countable discrete group that is hyperbolic relative to a finite family of subgroups $\{H_i\}_{i=1}^{m}$. Suppose that each $H_{i}$ is residually finite and satisfies the $\tau$-Baum--Connes conjecture with coefficients. Then $G$ satisfies the $\tau$-Baum--Connes conjecture with coefficients and hence satisfies the Novikov conjecture.
\end{theorem}

\begin{proof}
\step{1}{Choice of the filling subgroups} 
The first step is to choose finite-index normal subgroups $N_i\triangleleft H_i$ so that both Dehn filling theorems apply. Since $G$ is hyperbolic relative to $\{H_{i}\}_{i=1}^{m}$, \cite[Proposition~4.28(a)]{DGO17} implies that the family $\{H_{i}\}_{i=1}^{m}$ is hyperbolically embedded in $(G, X)$ for some finite symmetric relative generating set $X$ of $G$. By \cite[Theorem~7.19]{DGO17}, there exist finite subsets $\mathcal D_{i}\subseteq H_{i}\setminus\{e\}$ for $i=1,\ldots,m$ such that conclusions (a), (b), and (e) of that theorem hold whenever $N_{i}\triangleleft H_i$ and $N_{i}\cap\mathcal{D}_{i}=\varnothing$ for all $i$.  Let $\mathcal E\subseteq G\setminus\{e\}$ be a finite subset provided by \cite[Theorem~1.1]{Osi07} such that conclusions (1) and (2) of that theorem hold whenever $N_{i}\triangleleft H_i$ and $N_{i}\cap\mathcal E=\varnothing$ for all $i$. Let
\begin{equation*}
\mathcal F_i:=\mathcal D_i\cup(\mathcal E\cap H_i).
\end{equation*}
Then each $\mathcal F_{i}$ is finite. Since each $H_i$ is residually finite, there exist finite-index normal subgroups $N_i\triangleleft H_i$ such that $N_i\cap\mathcal F_i=\varnothing$ for all $i$. Since $N_i\subseteq H_i$, the definition of $\mathcal F_i$ gives $N_{i}\cap\mathcal D_{i}=\varnothing$ and $N_{i}\cap\mathcal E=\varnothing$ for all $i$, and thus both filling theorems apply.

\step{2}{The filling quotient belongs to $\BC_{\tau}$}
The second step is to show that the filling quotient is hyperbolic and hence belongs to $\BC_{\tau}$.
Let
\begin{equation*}
K=\left\langle\!\left\langle\bigcup_{i=1}^{m}N_{i}\right\rangle\!\right\rangle_{G},\qquad \overline{G}=G/K,
\end{equation*}
where the double brackets denote the normal closure in $G$, and let $q: G\rightarrow\overline{G}$ be the quotient homomorphism. Then \cite[Theorem~1.1(1)--(2)]{Osi07} implies that for each $i\in\{1,\ldots, m\}$, the natural map $H_{i}/N_{i}\rightarrow\overline{G}$ is injective and that $\overline{G}$ is hyperbolic relative to the collection $\{H_{i}/N_{i}\}_{i=1}^{m}$. Furthermore, since $X$ is finite and symmetric and each $q(H_{i})\cong H_{i}/N_{i}$ is a finite subgroup of $\overline G$, the set
\begin{equation*}
S:=\left(q(X)\cup\bigcup_{i=1}^{m}q(H_{i})\right)\setminus\{e\}
\end{equation*}
is a finite symmetric generating set for $\overline{G}$. It follows from \cite[Lemma~2.5]{Osi07} that the Cayley graph $\operatorname{Cay}(\overline{G}, S)$ is hyperbolic. Hence $\overline G$ is hyperbolic by definition. Consequently, \cite[Theorem~0.4]{Laf12} and Theorem~\ref{th:bc-to-tau} imply that $\overline G\in\BC_{\tau}$.

\step{3}{The filling kernel belongs to $\BC_{\tau}$}
The third step is to use the free product decomposition of the filling kernel $K$ to show that $K\in\BC_{\tau}$. According to \cite[Theorem~7.19(e)]{DGO17}, there exists a free product decomposition
\begin{equation}\label{eq:free-product}
K=\mathop{*}_{i=1}^{m}\mathop{*}_{t\in T_i}tN_{i}t^{-1}
\end{equation}
for some subsets $T_{i}\subseteq G$. Since $N_{i}\leq H_{i}$ and $H_{i}\in\BC_{\tau}$,  Theorem~\ref{th:inherit}(1) implies that $N_{i}\in\BC_{\tau}$. Each free factor $tN_{i}t^{-1}$ is isomorphic to $N_{i}$ and therefore $tN_{i}t^{-1}\in\BC_{\tau}$. As $G$ is countable and $m$ is finite, the decomposition \eqref{eq:free-product} has at most countably many factors. Hence Theorem~\ref{th:inherit}(8) implies that $K\in\BC_{\tau}$.

\step{4}{Extension permanence and the Novikov conjecture}
The final step is to use the extension theorem to show that $G\in\BC_{\tau}$ and hence that $G$ satisfies the Novikov conjecture. Since $K, \overline{G}\in\BC_{\tau}$, we may apply Theorem~\ref{th 3.1} to the short exact sequence
\begin{equation*}
1\rightarrow K\rightarrow G\xrightarrow{\,q\,}\overline{G}\rightarrow 1
\end{equation*}
and conclude that $G\in\BC_{\tau}$. In particular, the $\tau$-Baum--Connes assembly map for $G$ with trivial coefficients is injective. By Theorem~\ref{th:Mishchenko}, the reduced Mishchenko--Kasparov assembly map
\begin{equation*}
\mutilde_{G,r}\colon K_{*}(BG)\longrightarrow K_{*}(C_{r}^{*}(G))
\end{equation*}
is rationally injective. Hence $G$ satisfies the Novikov conjecture.
\end{proof}

\begin{remark}\label{rem:rh}
We compare Theorem~\ref{th 6.1} with two related results.
\begin{enumerate}
\item Nishikawa and Petrosyan \cite[Theorem~B]{NP25} assume that each $H_{i}$ is residually finite and that $H_{i}\wr F$ satisfies the Baum--Connes conjecture with coefficients for every finite group $F$. They prove that $G\wr F$ satisfies the same conjecture for every finite group $F$. We retain residual finiteness and weaken the assembly hypothesis by requiring only that each $H_i$ satisfy the $\tau$-Baum--Connes conjecture with coefficients. The resulting conclusion that $G\in\BC_{\tau}$ is weaker, but it still implies the Novikov conjecture for $G$.

\item Fukaya and Oguni \cite[Theorem~1.1]{FO12} consider a finitely generated group $G$ hyperbolic relative to a finite family of infinite subgroups $H_i$. They assume that each $H_{i}$ satisfies the coarse Baum--Connes conjecture and admits a finite model for $\underline{E}H_{i}$. They prove the coarse Baum--Connes conjecture for $G$. When $G$ is torsion-free, they deduce that the reduced Mishchenko--Kasparov assembly map is injective and hence that $G$ satisfies the Novikov conjecture. Under our assumptions on the peripheral subgroups, we obtain the Novikov conjecture for $G$ without requiring finite models for $\underline{E}H_{i}$.
\end{enumerate}
\end{remark}

In the following two examples, the peripheral subgroups are residually finite and amenable. By \cite[Corollary~9.2]{HK01} and Theorem~\ref{th:bc-to-tau}, their amenability implies that they belong to $\BC_{\tau}$. The second example exhibits a peripheral subgroup for which the finite-model hypothesis in Remark~\ref{rem:rh}(2) fails.

\begin{example}\label{ex:6.3}
Let $K\subseteq S^{3}$ be the figure-eight knot, and let $G=\pi_{1}(S^{3}\setminus K)$. The complement is a complete finite-volume hyperbolic three-manifold with one torus cusp, so $G$ is hyperbolic relative to its cusp subgroup $\Z^{2}$ by \cite[Section~1]{Osi07}. Thus $G\in\BC_{\tau}$ by Theorem~\ref{th 6.1}.
\end{example}

\begin{example}\label{ex:6.4}
Let $H=\Z\wr\Z=(\bigoplus_{k\in\Z}\Z)\rtimes\Z$, where $\Z$ acts by shifting the summands, and let $G=H*\Z$. Then $G$ is hyperbolic relative to $\{H,\Z\}$ by \cite[Section~1]{Osi07}. Since both $H$ and $\Z$ are residually finite and amenable, Theorem~\ref{th 6.1} gives $G\in\BC_{\tau}$. Hence $G$ satisfies the Novikov conjecture.

The base group of $H$ contains a copy of $\Z^{n}$ for every $n\geq 1$. Since $\Z^{n}$ has cohomological dimension $n$, it follows that $H$ has infinite cohomological dimension. As $H$ is torsion-free, it admits no finite-dimensional model for $\underline{E}H$. In particular, the finite-model hypothesis of \cite[Theorem~1.1]{FO12} fails for $H$.
\end{example}

\section{An application to the nonvanishing of higher indices}\label{s7}
In this section, we adapt the proof of Theorem~\ref{th 3.1} to study the nonvanishing of higher indices for extensions $1\longrightarrow N\longrightarrow \Gamma\longrightarrow H\longrightarrow 1$ of countable discrete groups. Assume that $N$ satisfies the $\tau$-Baum--Connes conjecture with trivial coefficients and that the $\tau$-Baum--Connes assembly map for $H$ is injective for all coefficients. We show that if $x\in K_j(B\Gamma)$ satisfies $\langle c,\ch(x)\rangle\neq 0$ for some $c\in H^*(B\Gamma;\Q)$, then the higher index of $x$ has infinite order in $K_j(C_\nu^*(\Gamma))$ for every $C^*$-norm $\|\cdot\|_\nu$ on $\C[\Gamma]$ between the reduced and maximal norms. Under our assumptions on $N$ and $H$, we extend the nonvanishing theorem of Antonini, Buss, Engel, and Siebenand~\cite[Theorem~3.6]{ABES21} by removing the requirement that $c$ lie in the subring generated by cohomology classes of degree at most two.

Let $\ch$ denote the homological Chern character, and let  $\|\cdot\|_\nu$ be a $C^{*}$-norm on $\C[\Gamma]$ between the reduced and maximal norms. We denote the canonical quotient maps by
\begin{equation*}
C_{\max}^{*}(\Gamma)\xrightarrow{q_{\max,\nu}} C_{\nu}^{*}(\Gamma)\xrightarrow{q_{\nu,r}}C_{r}^{*}(\Gamma).
\end{equation*}
We define the higher index map associated with $\|\cdot\|_\nu$ by
\begin{equation*}
\mutilde_{\Gamma,\nu}:=(q_{\max,\nu})_{*}\circ\mutilde_{\Gamma,\max}\colon K_{*}(B\Gamma)\rightarrow K_{*}(C_{\nu}^{*}(\Gamma)),
\end{equation*}
where $\mutilde_{\Gamma,\max}$ is the maximal Mishchenko--Kasparov assembly map.

The following theorem gives a cohomological condition on $x\in K_j(B\Gamma)$ ensuring that $\mutilde_{\Gamma,\nu}(x)$ has infinite order for every such $\nu$.
\begin{theorem}\label{th:index}
Let $1\longrightarrow N\longrightarrow\Gamma\longrightarrow H \longrightarrow 1$ be a short exact sequence of countable discrete groups. Assume that $N$ satisfies the $\tau$-Baum--Connes conjecture
with trivial coefficients and that the $\tau$-Baum--Connes assembly map for $H$ is injective for all coefficients. Then $\mutilde_{\Gamma,\nu}$ is rationally injective for every completion $C_\nu^*(\Gamma)$ as above. In particular, if $x\in K_j(B\Gamma)$ satisfies
\begin{equation*}
  \langle c,\ch(x)\rangle\neq 0\qquad\text{for some } c\in H^*(B\Gamma;\Q),
\end{equation*}
then $\mutilde_{\Gamma,\nu}(x)$ has infinite order in $K_j(C_\nu^*(\Gamma))$ for every such $\nu$.
\end{theorem}

\begin{proof}
We first claim that the $\tau$-Baum--Connes assembly map for $\Gamma$ with trivial coefficients is injective. We follow the proof of Theorem~\ref{th 3.1} with $A=\C$. Set $B=C_0(H)$ and $D=B\rtimesr\Gamma$, equipped with the $\Gamma\times H$-action defined in Step~2 of that proof and the residual $H$-action, respectively. By Step~1 of that proof, the hypothesis on $N$ implies that $\mu^\Gamma_{\tau_\Gamma,B}$ is an isomorphism. As in Step~2, applying Proposition~\ref{prop:partial} together with \cite[Theorem~5.4(2)]{AAS20} and Lemma~\ref{lem:free}, we obtain the isomorphism in \eqref{vertical}. 

Since $\mu^H_{\tau_H,D}$ is injective, the map $\mu^H_{\tau^*,D}$ in \eqref{horizontal} is injective by the proof of Lemma~\ref{lem:comparison}. The commutativity of diagram~\eqref{eq:factorization} gives
\begin{equation*}
\mu^{\Gamma\times H}_{\tau,B}=\mu^H_{\tau^*,D}\circ\mu^{\Gamma,H}_{\tau,B}.
\end{equation*}
Hence $\mu^{\Gamma\times H}_{\tau,B}$ is injective. Finally, as in Step~3, both horizontal maps in
diagram~\eqref{extension} are isomorphisms. The commutativity of this diagram therefore implies that the $\tau$-Baum--Connes assembly map for $\Gamma$ with trivial coefficients is injective, as claimed.

By Theorem~\ref{th:Mishchenko}, the map
\begin{equation*}
\mutilde_{\Gamma, r}\otimes\mathrm{id}_{\Q}\colon K_{j}(B\Gamma)\otimes_{\Z}\Q\rightarrow K_{j}(C_{r}^{*}(\Gamma))\otimes_{\Z}\Q
\end{equation*}
is injective. Since $q_{\max,r}=q_{\nu,r}\circ q_{\max,\nu}$, the definition of the higher index maps gives
\begin{equation*}
\mutilde_{\Gamma,r}=(q_{\nu,r})_{*}\circ\mutilde_{\Gamma,\nu}.
\end{equation*}
Tensoring this identity with $\Q$, we obtain
\begin{equation*}
\ker(\mutilde_{\Gamma,\nu}\otimes\mathrm{id}_{\Q})\subseteq\ker(\mutilde_{\Gamma,r}\otimes\mathrm{id}_{\Q})=\{0\}.
\end{equation*}
Thus $\mutilde_{\Gamma,\nu}$ is rationally injective.

Now suppose that $\langle c,\ch(x)\rangle\neq 0$ for some $c\in H^*(B\Gamma;\Q)$. Then $\ch(x)\neq 0$, for otherwise $\langle c,\ch(x)\rangle=\langle c,0\rangle=0$. Since the homological Chern character vanishes on torsion, $x\otimes 1\neq 0$ in $K_j(B\Gamma)\otimes_{\Z}\Q$.  Rational injectivity then gives
\begin{equation*}
(\mutilde_{\Gamma,\nu}\otimes\mathrm{id}_{\Q})(x\otimes 1)=\mutilde_{\Gamma,\nu}(x)\otimes 1\neq 0.
\end{equation*}
Hence $\mutilde_{\Gamma,\nu}(x)$ has infinite order.
\end{proof}

\begin{remark}
The pairing $\langle c,\ch(x)\rangle$ in Theorem~\ref{th:index} is the Kronecker pairing between rational cohomology and homology of $B\Gamma$. For a related geometric formula involving the pairing of $KK_*^{\Gamma}(\underline{E}\Gamma)$ with the periodic cyclic cohomology of $\C[\Gamma]$, see Carrillo Rouse, Wang, and Wang \cite{CWW23}.
\end{remark}

For an elliptic operator on a closed manifold, the following corollary expresses the nonvanishing result of Theorem~\ref{th:index} in terms of a cohomological pairing on the manifold.
\begin{corollary}\label{cor:geometric-index}
Let $\Gamma$ be as in Theorem~\ref{th:index}. Let $D$ be an elliptic operator on a closed smooth manifold $M$ with $K$-homology class $[D]\in K_j(M)$, and let $f\colon M\to B\Gamma$ be a continuous map. If $\langle f^*c,\ch([D])\rangle\neq 0$ for some $c\in H^*(B\Gamma;\Q)$, then the higher index
\begin{equation*}
  \Ind_{\Gamma,\nu}(D,f):=\mutilde_{\Gamma,\nu}(f_*[D])\in K_j(C_\nu^*(\Gamma))
\end{equation*}
has infinite order for every such $\nu$.
\end{corollary}

\begin{proof}
By naturality of the homological Chern character and the Kronecker pairing, we have
\begin{equation*}
  \langle c,\ch(f_*[D])\rangle=\langle c,f_*\ch([D])\rangle=\langle f^*c,\ch([D])\rangle\neq 0.
\end{equation*}
Applying Theorem~\ref{th:index} to $x=f_*[D]$, we conclude that $\Ind_{\Gamma,\nu}(D,f)$ has infinite order for every such $\nu$.
\end{proof}

\begin{remark}\label{rem:abes}
The hypotheses and conclusions of Theorem~\ref{th:index} differ in the following respects from those of Antonini, Buss, Engel, and Siebenand \cite[Theorem~B and Remark~3.7]{ABES21}.
\begin{enumerate}
\item \emph{Hypotheses on the group.} Theorem~B assumes finite presentability but imposes no assembly hypothesis on the group. Theorem~\ref{th:index} imposes hypotheses on the $\tau$-Baum--Connes assembly maps for $N$ and $H$ but does not require $\Gamma$ to be finitely presented.

\item \emph{Detecting classes.} Theorem~B requires the detecting class $c$ to lie in the subring of $H^*(B\Gamma;\Q)$ generated by classes of degree at most two, while Theorem~\ref{th:index} allows $c$ to be any element of $H^*(B\Gamma;\Q)$.

\item \emph{Group $C^*$-completions.}
Let $\|\cdot\|_\varepsilon$ denote the norm on $\C[\Gamma]$ associated with the minimal exact correspondence crossed product. By \cite[Remark~3.7]{ABES21}, the nonvanishing result of Theorem~B holds for every completion with
$\|\cdot\|_\varepsilon\leq\|\cdot\|_\nu\leq\|\cdot\|_{\max}$, while Theorem~\ref{th:index} gives the nonvanishing result for every completion with $\|\cdot\|_r\leq\|\cdot\|_\nu\leq\|\cdot\|_{\max}$.\end{enumerate}
\end{remark}

The following example illustrates the difference in the range of detecting classes discussed in Remark~\ref{rem:abes}(2).
\begin{example}\label{ex:weeks}
Let $W$ be the Weeks manifold with fundamental group $\Pi$, and let $D_{W}$ be its spin Dirac operator. Let $\omega\in H^{3}(W;\Q)$ be the normalized orientation class. Since $\ch([D_W])=[W]\in H_3(W;\Q)$,
we have
\begin{equation*}
\langle\omega,\ch([D_W])\rangle=1,\qquad \langle q\cdot 1,\ch([D_W])\rangle=0\quad(q\in\Q).
\end{equation*}
Thus $[D_W]$ is detected by the degree-three class $\omega$, but not by any element of the subring $\Q\cdot 1$ generated by classes of degree at most two.  Moreover, the higher index of $D_{W}$ has infinite order in $K_{1}(C_{\nu}^{*}(\Pi))$ for every $C^{*}$-norm $\|\cdot\|_{\nu}$ on $\C[\Pi]$ between the reduced and maximal norms.
\end{example}

\begin{proof}
By \cite[Section~5.4, p.~698]{BMRS20}, we have $H_{1}(W;\Z)\cong(\Z/5\Z)^{2}$. Composing the abelianization map $\Pi\to H_{1}(W;\Z)$ with projection onto the first factor gives a surjection $u\colon\Pi\to\Z/5\Z$. The resulting extension
\begin{equation*}
1\longrightarrow\ker u\longrightarrow\Pi\xrightarrow{u}\Z/5\Z\longrightarrow 1
\end{equation*}
is nonsplit because $\Pi$ is torsion-free. Since $W$ is a closed hyperbolic manifold, $\Pi$ is hyperbolic,
and so is its finite-index subgroup $\ker u$. The groups $\ker u$ and $\Z/5\Z$ satisfy the Baum--Connes conjecture with coefficients by \cite[Theorem~0.4]{Laf12} and the Green--Julg theorem \cite{Gre82,Jul81}, respectively. Hence both groups belong to $\BC_{\tau}$ by Theorem~\ref{th:bc-to-tau}.

Since $H_{1}(W;\Z)$ is finite, the universal coefficient theorem and Poincar\'e duality give
$H^{1}(W;\Q)=H^{2}(W;\Q)=0$.  As $W$ is connected, $H^{0}(W;\Q)=\Q\cdot 1$. Thus the subring of $H^{*}(W;\Q)$ generated by classes of degree at most two is $\Q\cdot 1$. Since $\dim W=3$, we have $\widehat A(TW)=1$, and the spin Dirac class $[D_{W}]\in K_{1}(W)$ satisfies $\ch([D_{W}])=\widehat A(TW)\cap[W]=[W]$. Hence
\begin{equation*}
\langle\omega,\ch([D_{W}])\rangle=\langle\omega,[W]\rangle=1,\qquad\langle 1,\ch([D_{W}])\rangle=0.
\end{equation*}
As $W$ is a model for $B\Pi$, we apply Corollary~\ref{cor:geometric-index} with $f=\mathrm{id}_{W}$ and $c=\omega$ to conclude that the higher index $\Ind_{\Pi,\nu}(D_{W},\mathrm{id}_{W})$ has infinite order in $K_{1}(C_{\nu}^{*}(\Pi))$ for every such $\nu$.
\end{proof}

The following example shows that the quotient $H$ in Theorem~\ref{th:index} need not belong to $\BC_\tau$.
\begin{example}\label{ex:AF}
Let $\Gamma=V\rtimes H$ be the group obtained in \cite[Remark~5.23]{AF26} using the construction in \cite{OA26a}. Then the hypotheses of Theorem~\ref{th:index} hold, although neither $H$ nor $\Gamma$ belongs to $\BC_\tau$. Moreover, $\mutilde_{\Gamma,\nu}$ is rationally injective for every $\nu$ as in Theorem~\ref{th:index}, whereas $\mu_{\Gamma,\C}$ is not surjective.
\end{example}

\begin{proof}
Since $V$ is abelian, it belongs to $\BC_\tau$. The group $H$ is lacunary hyperbolic by \cite[Theorem~5.22(iii) and Remark~5.23]{AF26}. Hence the Baum--Connes assembly map for $H$ is injective for every separable coefficient algebra by \cite[Theorem~5.6]{AF26}. By the reduction to separable coefficients in Section~\ref{s2} and Theorem~\ref{th:bc-to-tau}, the $\tau$-Baum--Connes assembly map for $H$ is injective for all coefficients. Thus $\mutilde_{\Gamma,\nu}$ is rationally injective for every such $\nu$ by Theorem~\ref{th:index}.

By \cite[Theorem~5.22(i) and Remark~5.23]{AF26}, the Cayley graph of $H$ contains isometrically embedded expanders. Let $A=\ell^\infty(\N;c_0(H))$ and $I=c_0(\N\times H)$. Since $\mu^H_{\tau_H,A/I}$ is injective, \cite[Proposition~7.5]{AAS20} implies that $\mu^H_{\tau_H,A}$ is not surjective. Hence $H\notin\BC_\tau$. As $H$ is a subgroup of $\Gamma$, we have $\Gamma\notin\BC_\tau$ by Theorem~\ref{th:inherit}(1).

Finally, $C_r^*(\Gamma)$ contains a projection with irrational canonical trace, so $\mu_{\Gamma,\C}$ is not surjective (see \cite[Remark~5.23]{AF26}).
\end{proof}

\section*{Acknowledgements}
HW is supported by NSFC (Grant No. 12271165) and in part by the Science and Technology Commission of Shanghai Municipality (Grant Nos. 22DZ2229014 and 23JC1401900). YW is supported by the Science and Technology Commission of Shanghai Municipality (Grant No. 23JC1401900). JZ is supported by NSFC (Grant Nos. 12271165 and 12301154). DZ is supported by NSFC (Grant No. 12271165).

The authors thank Rudy Rodsphon and Shintaro Nishikawa for helpful discussions. Yanru Wang is also grateful to Xiaojun Chen and Rudy Rodsphon for helping arrange funding for her travel to several conferences.

\section*{Declaration of generative AI and AI-assisted technologies in the manuscript preparation process}
During the preparation of this work, the authors used ChatGPT (OpenAI, models GPT-6.2 and GPT-6.3) to help identify examples and to assist with specific steps in several proofs. In the proofs of Theorem~\ref{th 3.2}, Lemma~\ref{lem:tau-induction}, and Proposition~\ref{prop:partial}, the authors used ChatGPT to help establish compatibility with the relevant $\tau$-idempotents. For Proposition~\ref{prop:partial}, the authors also used it to work through the induction over the skeleta of the CW complex. In the proof of Proposition~\ref{prop:tau2}, the authors used ChatGPT to clarify the argument by working explicitly with Kasparov cycles. ChatGPT was also used to improve the language and organization of the manuscript and to proofread the final draft. After using this tool, the authors reviewed and edited the content as needed and take full responsibility for the content of the published article.

\end{document}